\documentclass[11pt]{amsart}

\usepackage{embedfile}
\newcommand{\certpdf}[2]{\href{https://github.com/ManuelManas/mixed-chebyshev-jacobi-markov-verification/releases/download/v23/Certificados_Jacobi_Mixed_PBF_2026-12-01_v23.pdf\#page=#1}{#2}}
\usepackage[foot]{amsaddr}
\usepackage[a4paper,margin=2.65cm]{geometry}
\usepackage[english]{babel}
\usepackage[T1]{fontenc}
\usepackage[utf8]{inputenc}
\usepackage{textcomp}
\usepackage[dvipsnames]{xcolor}
\usepackage{amsmath,amssymb,amsthm,mathtools,mathrsfs}
\usepackage{newtxtext}
\usepackage{newtxmath}
\usepackage[bb=boondox,cal=boondoxo,scr=boondoxo]{mathalfa}
\usepackage{csquotes}
\usepackage{microtype}
\usepackage{enumitem}
\mathtoolsset{showonlyrefs}
\NewEnvironmentCopy{standardbmatrix}{bmatrix}
\usepackage[renew-dots,renew-matrix]{nicematrix}

\usepackage[
  backend=biber,
  style=numeric,
  sorting=nyt,
  giveninits=true,
  maxnames=99,
  doi=true,
  url=false,
  isbn=false
]{biblatex}

\DeclareFieldFormat[article]{title}{\mkbibemph{#1}}
\DeclareFieldFormat[article]{journaltitle}{#1}
\DeclareFieldFormat[article]{volume}{\textbf{#1}}
\DeclareFieldFormat{pages}{#1}
\renewbibmacro{in:}{%
  \ifentrytype{article}
  {}
  {\printtext{\bibstring{in}\intitlepunct}}%
}
\renewbibmacro*{journal+issuetitle}{%
  \usebibmacro{journal}%
  \setunit*{\addspace}%
  \printfield{volume}%
  \iffieldundef{number}{}{\printtext{\mkbibparens{\printfield{number}}}}%
  \setunit{\addspace}%
  \printtext[parens]{\printfield{year}}%
  \setunit{\addspace}%
  \iffieldundef{eid}{\printfield{pages}}{\printfield{eid}}%
  \newunit
}
\renewbibmacro*{note+pages}{%
  \ifentrytype{article}
  {}
  {\printfield{note}%
   \setunit{\bibpagespunct}%
   \printfield{pages}}%
}
\usepackage[hidelinks]{hyperref}
\usepackage{orcidlink}
\hypersetup{
  pdftitle={Markov Chains for Mixed-Type Chebyshev and Jacobi Systems},
  pdfauthor={Manuel Ma\~nas},
  pdfsubject={Transition and return probabilities for Markov chains associated with mixed-type Chebyshev and Jacobi systems},
  pdfkeywords={Chebyshev systems, Toeplitz walks, Jacobi-like weights, mixed-type multiple orthogonality, positive bidiagonal factorization, banded total positivity, Markov chains}
}

\let\JacobiOriginalProduct\prod
\renewcommand{\prod}{%
  \DOTSB\mathop{\mathchoice
    {\textstyle\JacobiOriginalProduct}{\textstyle\JacobiOriginalProduct}%
    {\scriptstyle\JacobiOriginalProduct}{\scriptscriptstyle\JacobiOriginalProduct}}\nolimits}

\allowdisplaybreaks
\theoremstyle{plain}
\newtheorem{theorem}{Theorem}[section]
\newtheorem{proposition}[theorem]{Proposition}
\newtheorem{lemma}[theorem]{Lemma}
\newtheorem{corollary}[theorem]{Corollary}

\newtheoremstyle{definitionstyle}
{6pt}
{12pt}
{\normalfont}
{}
{\bfseries}
{.}
{0.5em}
{}

\theoremstyle{definitionstyle}

\newtheorem{example}[theorem]{Example}

\newtheoremstyle{remarkstyle}
{6pt}
{12pt}
{\normalfont}
{}
{\itshape}
{.}
{0.5em}
{}

\theoremstyle{remarkstyle}
\newtheorem{remark}[theorem]{Remark}

\newcommand{\N}{\mathbb{N}}
\newcommand{\Nzero}{\mathbb{N}_0}
\newcommand{\R}{\mathbb{R}}
\newcommand{\one}{\mathbf{1}}
\newcommand{\diag}{\mathrm{diag}}
\newcommand{\e}{\mathrm{e}}
\newcommand{\dd}{\,\mathrm{d}}

\title[Markov chains for mixed-type Chebyshev and Jacobi systems]
{Markov Chains for Mixed-Type Chebyshev and Jacobi Systems}
\author{Manuel Ma\~nas\,\orcidlink{0000-0003-3764-5737}}
\address{Department of Theoretical Physics, Faculty of Physical Sciences,
Complutense University of Madrid, 28040 Madrid, Spain}
\email{manuel.manas@ucm.es}
\date{December 1, 2026. Version v24.}

\begin{document}
\embedfile[filespec=positividad\string_certificados.py,desc={Three-weight polynomial certificate verifier}]{\jobname-three-weights.py}
\embedfile[filespec=references.bib,desc={Bibliography for this article}]{References_Jacobi_Mixed_PBF_2026-12-01_v24.bib}

\begin{abstract}
Mixed-type Chebyshev and Jacobi orthogonality give two spectral representations of finite-band Markov chains on the nonnegative integers. For each \(r\ge1\), an explicit Jacobi system with \(r\) row weights and one column weight has Lima's binomial polynomials as its monic dual family. Normalization at the right endpoint identifies its Markov chain with the conservative transform of the centered binomial Toeplitz walk of bandwidth \((1,r)\). The common transition matrix has a positive bidiagonal factorization into elementary stochastic steps. Its prescribed Jacobi factors are positive exactly for \(r\in\{1,2\}\).

For Toeplitz symbol polynomials with negative real zeros, the behavior of the mixed Chebyshev density at its upper endpoint gives the asymptotic return constant. The first-return constant also involves the expected number of visits to the origin before absorption for the centered walk started there, counting the initial visit. For rectangular Jacobi systems with increasing row parameters satisfying \(a_h\le b_h\), integrable weights and nonzero leading moment determinants, each nonnegative recurrence admits a conservative endpoint normalization. The endpoint exponent determines the first-return decay, with a logarithmic correction at the recurrent boundary. Banded total positivity holds exactly when \(a_q<b_1+1\) and the column exponents span less than one. In this region a full positive bidiagonal factorization exists exactly for increasing column exponents. For that order, the prescribed Christoffel factors are positive if and only if every minor of the finite matrix expressing the moment functions in a rational Newton basis is nonnegative.

\end{abstract}



\maketitle

\setcounter{tocdepth}{2}
\begingroup
\small
\tableofcontents
\endgroup

\section{Introduction}

In a birth--death chain, a particle at state \(i\) can stay there or move to a neighbouring state. In a chain of bandwidth \((p,q)\) on the nonnegative integers, a step can move down by at most \(p\) states or up by at most \(q\). The entry in row \(i\), column \(j\) of its transition matrix is the probability of moving from \(i\) to \(j\). When do Chebyshev and Jacobi orthogonality give the same one-step probabilities, including those at the boundary \(i=0\)?

For ordinary orthogonal polynomials, multiplication by \(x\) is described by a three-term recurrence. In mixed orthogonality each index carries a vector of polynomials. Two such families are dual when the integral \(\int \boldsymbol B_i(x)\,\mathrm{d}\boldsymbol\mu(x)\,\boldsymbol A_j(x)^{\mathsf T}\) equals one for \(i=j\) and zero otherwise. Here both vectors are written as rows, and the matrix of measures pairs their components. If \(T\) represents multiplication by \(x\) on the row family, inserting \(x^n\) in this integral gives \((T^n)_{i,j}\). A nonnegative \(T\) with a positive eigenvector \(h\) and eigenvalue \(c>0\) gives one-step probabilities \(T_{i,j}h_j/(ch_i)\), since the eigenvector equation makes each row sum to one. The same rescaling of the moments gives the probabilities after \(n\) steps, with factor \(h_j/(c^n h_i)\).

On the Chebyshev side the Toeplitz recurrence has constant diagonals. Their entries give the jump weights. The walk is killed if it jumps below zero. Choosing the jump probabilities to give mean increment zero and conditioning on survival up to time \(N\) gives, as \(N\to\infty\), a conservative law on every fixed time interval. On the Jacobi side, summing the components of each row polynomial at the right endpoint \(x=1\) gives the vector used in the stochastic normalization. For the binomial symbol polynomial \(P(z)=(1+z)^{r+1}\), the right polynomials of the Toeplitz recurrence of bandwidth \((r,1)\), rescaled to \([0,1]\) and given leading coefficient one, are Lima's monic polynomials \cite[Example~4.58]{ManasBTPChebyshev2026}. Transposing the Toeplitz recurrence puts those scalar polynomials on the dual side in bandwidth \((1,r)\). For an explicit Jacobi system of this bandwidth, the dual family has one component at each degree. Theorem~\ref{thm:common-binomial} identifies its monic polynomials with Lima's and proves that endpoint normalization gives the conservative Toeplitz chain. In the reverse bandwidth \((r,1)\), the Jacobi--Pi\~neiro recurrence coefficients converge to those of Lima's binomial recurrence. For \(r>1\) the two monic polynomial sequences are distinct for every admissible choice of Jacobi--Pi\~neiro parameters.

A positive bidiagonal factorization (PBF) expresses a banded matrix as an ordered product of bidiagonal matrices with positive entries on their permitted diagonals. After stochastic normalization a lower factor gives a down-or-stay move and an upper factor gives an up-or-stay move. Sampling these moves in order realizes a full transition. The binomial chain admits such a factorization for every \(r\). The weights also prescribe a sequence of factors. At each step the first weight in the chosen row or column list is multiplied by \(x\) and moved to the end of that list. These are the cyclic Christoffel transformations. These factors are positive exactly for \(r\in\{1,2\}\). Section~\ref{sec:positivity-regions} therefore determines when a positive factorization exists and when the factors prescribed by the weights give one.

Lima~\cite[Theorem~8.5]{Lima2023Hypergeometric} obtained the constant binomial recurrence for multiple orthogonal polynomials of arbitrary order. Branquinho, D\'iaz, Foulqui\'e-Moreno and Ma\~nas~\cite[Section~4.3]{BDFMUniformMarkov} gave the stochastic factors for the two-weight case. For general negative-root symbols, Ma\~nas~\cite{ManasBTPChebyshev2026} obtained the mixed Chebyshev measures and Toeplitz factorization. \href{https://arxiv.org/html/2610.08568v1\#S4}{Propositions~4.2--4.4 of the original preprint} gave the absorbed transition formula, the centering parameter and the conservative transform. Conditioning the centered walk to stay nonnegative uses the renewal construction of Bertoin and Doney~\cite{BertoinDoney1994} and Caravenna and Chaumont~\cite{CaravennaChaumont2008}. Banderier and Flajolet~\cite[Theorems~3 and~5]{BanderierFlajolet2002} derived the excursion and first-return asymptotic constants for weighted finite-step walks. Proposition~\ref{prop:walk-return-asymptotics} expresses these constants through the upper endpoint density of the mixed Chebyshev measure and the expected number of visits to zero before absorption for the centered walk started at zero, including the initial visit.

The Jacobi system has \(q\) row weights and \(p\) column powers. On
\(0<x<1\) its matrix of measures is
\(\dd\boldsymbol\mu(x)=[w_j(x)x^{\alpha_i}]_{j,i}\dd x\), with
\(j\in\{1,\ldots,q\}\) and \(i\in\{1,\ldots,p\}\).
The row weights are determined by
\begin{equation}
 \int_0^1x^{s-1}w_j(x)\dd x
 =\frac{1}{s+b_j}\prod_{h=1}^q\frac{\Gamma(s+a_h)}{\Gamma(s+b_h)}.
\end{equation}
The Mellin identity holds for \(\operatorname{Re}s+a_1>0\). The choice
\(p=1\), \(q=r\), \(\alpha_1=0\), \(a_j=j/(r+1)\) and \(b_j=j/r\)
gives the Jacobi system of Theorem~\ref{thm:common-binomial}.
For \(p=1\) this is Wolfs's Jacobi-like family \cite{Wolfs2024};
for \(q=1\) it is Jacobi--Pi\~neiro, and for \(p=q=1\) ordinary
Jacobi orthogonality is recovered. Complete cancellation with
\(\boldsymbol a=\boldsymbol b=\boldsymbol\beta\) gives
\(w_j(x)=x^{\beta_j}\), hence the mixed Pi\~neiro system.
Ma\~nas~\cite{JacobiLaguerreMixed} obtained the mixed Jacobi weights,
normalized forms and Christoffel transformations. For mixed Pi\~neiro,
Branquinho, D\'iaz, Foulqui\'e-Moreno and Ma\~nas~\cite[Corollaries~4.4 and~5.19]{PineiroMixed2026}
computed the factor coefficients. Ma\~nas~\cite[Theorem~7.9]{ManasMarkov2026}
characterized positivity of the ordered cyclic factors in that specialization.

On each side, the degree bounds increase one component at a time in cyclic
order. This ordering, called the step line, gives a recurrence matrix
\(T\) with \(p\) subdiagonals and \(q\) superdiagonals.
The cyclic Christoffel construction \cite{BFM_Bidiagonal_2026} gives the
prescribed factorization
\begin{equation}
 T=L_1\cdots L_pU_q\cdots U_1,
 \label{eq:introduction-Jacobi-PBF}
\end{equation}
whenever its required shifted moment determinants are nonzero.
The lower factors have unit diagonal and the upper factors have unit
superdiagonal. Their remaining band entries determine whether the
prescribed factorization is positive. Banded total positivity (BTP)
requires strict positivity of each minor allowed by the band. If the
prescribed factors are positive, they give a full PBF. Every full PBF
implies BTP, which in turn gives positivity of each entry on the band.

Spectral theory for banded matrices with positive bidiagonal factorizations
was developed in \cite{BFM1}, and the connection between banded total
positivity and mixed normality in \cite{BFM4}.
Explicit tetradiagonal factorizations appear in
\cite{BFMTetradiagonal2023}. The Gauss--Borel formulation of mixed
orthogonality is described in \cite{afm}, while Jacobi--Pi\~neiro
random walks were studied in \cite{JP}.
Branquinho, D\'iaz, Foulqui\'e-Moreno and Ma\~nas~\cite{BDFMFiniteMarkov2025}
constructed finite Markov chains by normalizing each truncated recurrence
matrix at its largest eigenvalue, the largest zero of the corresponding
multiple orthogonal polynomial. For the nonnegative Jacobi recurrences
studied here, evaluation at \(x=1\) gives the normalization on the full half-line.
The spectral Favard theorem reconstructs mixed orthogonal polynomial
families and a matrix whose entries are positive measures. The bounded
version \cite{BFM1} requires a bounded recurrence matrix, a PBF for a
shift \(T+sI\) with \(s\ge0\), and compatible triangular initial
matrices for the two polynomial families. Thus positivity of a factorization
does not by itself identify the measures of an arbitrarily prescribed
initial normalization. Here the Jacobi measures are
already explicit, so the transition formulas follow directly by iterating
the recurrence and applying biorthogonality. They extend the classical
Karlin--McGregor representation for discrete-time birth--death chains
\cite{KarlinMcGregor1959} to a finite-band
chain with two dual mixed families and give classical transition
probabilities.
Ma\~nas~\cite{ManasMarkov2026} developed the general stochastic normalization of
prescribed positive bidiagonal factors. The Jacobi criteria in
\href{https://arxiv.org/pdf/2608.00788v2\#page=70}{v2, Section~9, Remark~9.10}
gave sufficient conditions for arbitrary \(q\) and classified
the open parameter regions for generic data in increasing order when \(q\in\{2,3,4\}\).
For a fixed column order the moment system is ordinarily normal when
each leading square block of its moment matrix has nonzero determinant.
The classification below covers arbitrary \(q\), all such column orders
and allows common Gamma factors to cancel when \(a_h\le b_h\) for every \(h\).

Let both row-parameter lists be strictly increasing, with \(a_h\le b_h\), \(a_1>-1\) and \(\alpha_i+a_h>-1\) for all \(i,h\), and suppose that every leading moment determinant is nonzero. By Theorem~\ref{thm:Jacobi-exact-regions}, \(T\) is BTP
if and only if \(a_q<b_1+1\) and \(\max_i\alpha_i-\min_i\alpha_i<1\).
Within this region a full PBF exists if and only if the column exponents occur in increasing order. Proposition~\ref{prop:Jacobi-labelled-limits} detects a descent in the column exponents by evaluating ratios of minors of triangular inverses in the criterion of Ma\~nas~\cite{ManasBTPChebyshev2026}. Minors of triangular inverses show that BTP requires \(a_q<b_1+1\). The proof also identifies which coincidences of parameters make a leading moment determinant vanish.

For increasing column exponents in this region, the lower Christoffel factors can be completed to a full PBF. To obtain the upper bidiagonal factors, the proof expresses the Jacobi moment functions in a rational Newton basis and factors the matrices obtained by successively deleting its first rows. The matrices relating consecutive upper triangular factors are bidiagonal. After diagonal rescaling they give the required upper factors (Theorem~\ref{thm:Jacobi-Newton-PBF}). The finite change-of-basis matrix \(C\) answers a different question about the factors prescribed by the weights. These are positive if and only if every minor of \(C\) is nonnegative (Theorem~\ref{thm:Jacobi-like-PBF-region}).

Entrywise positivity is examined independently because, together with a
positive fixed vector, it permits stochastic normalization even when the
prescribed factors are not positive.
Theorem~\ref{thm:Jacobi-like-entrywise-finite-test} reduces
it to a parity condition and finitely many initial-row inequalities
under the stated row-parameter condition. On the Jacobi--Pi\~neiro
boundary, finite criteria hold for arbitrary \(p\), with an exact
classification with finite polynomial certificates for three weights and an explicit
finite criterion for four. Complete Gamma cancellation recovers the
mixed Pi\~neiro factorization region.

For the resulting nonnegative matrices, a positive fixed vector \(h\)
obtained at \(x=1\) gives the bounded finite-range Markov transition
matrix \(P=H^{-1}TH\), where \(H\coloneq\diag(h)\) and \(P\one=\one\). Jacobi
biorthogonality supplies integral formulas for its transition and return
probabilities. In the PBF region, the positive factors give an ordered
sequence of \(p+q\) elementary transitions and corresponding path sums.
For \(q\ge2\), Theorem~\ref{thm:Jacobi-ordinary-boundedness}
characterizes boundedness of the original recurrence \(T\) throughout
the ordinarily normal domain~\eqref{eq:Jacobi-exact-domain}. The row parameters must satisfy \(b_j=b_1+(j-1)/q\), for every admissible
column order and also when Gamma factors cancel.

The classification uses the initial-minor characterization of BTP
and the Metelmann factorization from Branquinho, Foulqui\'e-Moreno and
Ma\~nas~\cite[Theorems~2.15 and~2.16]{BFM4}. Ratios of determinants of consecutive rows and columns in the Newton basis give the subdiagonal entries of the lower factors. Limits of inverse minors then exclude
a full PBF wherever a column exponent exceeds the next one. The mixed weights
and forms are those of Ma\~nas~\cite{JacobiLaguerreMixed}.

The two families share a spectral formula for transition probabilities.
For the conservative Chebyshev chain the return probability at the
origin is of order \(n^{-3/2}\). For Jacobi it is of order
\(n^{-1-\delta}\), where \(\delta=\sum_h(b_h-a_h)\). For the common binomial family, \(\delta=\sum_{k=1}^r(k/r-k/(r+1))=1/2\), giving the same exponent \(3/2\). In an
irreducible Jacobi chain the same exponent governs every pair of fixed
states, with leading coefficient \(h_jA_j(1)\) at the arrival state
\(j\). For the first positive return to the origin the decay depends
on the sign of \(\delta\). At \(\delta=0\) its probability at time \(n\)
is of order \(1/(n(\log n)^2)\). The range \(-1<\delta<0\) occurs
in the one-row extension.

Subsection~\ref{subsec:common-probability} gives the normalization and
renewal identities used for both families. Section~\ref{sec:probability}
applies them to the Toeplitz walk and its conservative transform.
Section~\ref{sec:preliminaries} introduces the Jacobi weights and
mixed forms. Section~\ref{sec:positivity-regions} classifies the
positivity regions and characterizes boundedness of the recurrence.
Section~\ref{sec:Markov-applications} gives the resulting transition
and return laws and the stochastic bidiagonal factorization.

\subsection{Stochastic normalization and first returns}
\label{subsec:common-probability}

Diagonal normalization gives the transition kernel, and the renewal
identity recovers first returns from the probabilities of visits to a
state \cite{ManasMarkov2026,BFM6}.

Both families have state space
\(\Nzero=\{0,1,2,\dots\}\). A nonnegative matrix is
\emph{substochastic} when its row sums are at most one. The missing
mass is assigned to an absorbing state, from which there is no return.
If every row sum equals one, the matrix is stochastic and there is no
loss of mass. The recurrence matrices and the one-step kernels considered
here have finite bandwidth, so each entry of a finite power is a finite path sum.

The spectral representation for
birth--death processes was given by Karlin and McGregor in continuous time~\cite{KarlinMcGregor1955} and for discrete-time walks~\cite{KarlinMcGregor1959}.
For a recurrence with several lower and upper diagonals, the two mixed
forms supply the moment measure for each pair of states.

\begin{proposition}[Normalization, moments, and first returns]
\label{prop:common-Markov-formulas}
Let \(T\) be a nonnegative banded matrix, let \(c>0\), and let
\(h_i>0\) satisfy \(Th\le ch\) entrywise. Set
\(D_h=\diag(h_i)_{i\in\Nzero}\). Then
\begin{equation}\label{eq:common-normalization}
 \mathsf P\coloneq c^{-1}D_h^{-1}TD_h,
 \qquad
 (\mathsf P^n)_{i,j}
 =\frac{h_j}{c^n h_i}(T^n)_{i,j}
 \quad(i,j,n\in\Nzero)
\end{equation}
is substochastic, and it is stochastic when \(Th=ch\).

Suppose in addition that finite signed measures \(\nu_{i,j}\),
supported in \([0,c]\), satisfy
\begin{equation}\label{eq:common-moment-measures}
 (T^n)_{i,j}=\int_0^c x^n\,\mathrm d\nu_{i,j}(x)
 \quad(i,j,n\in\Nzero).
\end{equation}
The transition probabilities are then
\begin{equation}\label{eq:common-spectral-transitions}
 (\mathsf P^n)_{i,j}
 =\frac{h_j}{h_i}\int_0^c (x/c)^n\,\mathrm d\nu_{i,j}(x).
\end{equation}
The diagonal Green function \(G_i(z)\) is the generating function for visits to state \(i\) by a chain started there. Its value at \(z=1\), taken as the limit from below, is the expected total number of visits before absorption, counting the initial visit and allowing an infinite expectation. Let \(\tau_i^+\) be the first positive
return time and \(\sigma_{\rm abs}\) the absorption time. For \(|z|<1\),
\begin{equation}\label{eq:common-return-functions}
 \begin{aligned}
 G_i(z)&\coloneq\sum_{n\ge0}(\mathsf P^n)_{i,i}z^n
       =\int_0^c\frac{\mathrm d\nu_{i,i}(x)}{1-zx/c},\\
 F_i(z)&\coloneq\mathbb E_i[z^{\tau_i^+};\,
                        \tau_i^+<\sigma_{\rm abs}]
       =1-\frac1{G_i(z)}.
 \end{aligned}
\end{equation}
For a stochastic matrix, take \(\sigma_{\rm abs}=\infty\).
Running the chain at independent Poisson times of rate \(\varrho>0\) gives
\begin{equation}\label{eq:common-Poisson-transitions}
 [\mathrm e^{\varrho t(\mathsf P-I)}]_{i,j}
 =\frac{h_j}{h_i}\int_0^c
       \mathrm e^{-\varrho t(1-x/c)}\,\mathrm d\nu_{i,j}(x),
 \qquad t\ge0.
\end{equation}
\end{proposition}
\begin{proof}
The sum of row \(i\) in \eqref{eq:common-normalization} is
\((Th)_i/(ch_i)\), which lies in \([0,1]\). Along a path
\(i=i_0,i_1,\dots,i_n=j\), the factors \(h_{i_{s+1}}/h_{i_s}\)
multiply to \(h_j/h_i\). Summing over paths proves the power formula
and hence \eqref{eq:common-spectral-transitions}. This is an entrywise
calculation; no boundedness of \(D_h\) or \(D_h^{-1}\) is needed.

Since \(0\le x/c\le1\), the geometric series converges uniformly
on the support for \(|z|<1\). Integration against the finite signed
measure gives the formula for \(G_i\). Put
\(u_n=(\mathsf P^n)_{i,i}\) and
\(f_k=\mathbb P_i[\tau_i^+=k<\sigma_{\rm abs}]\).
Decomposing a return at its first positive return gives
\(u_0=1\) and \(u_n=\sum_{k=1}^n f_k u_{n-k}\).
The series are absolutely convergent in the unit disk, so
\(G_i=1+F_iG_i\). In particular \(G_i\) cannot vanish there,
which proves \eqref{eq:common-return-functions}.
Finally, expand the Poisson mixture
\(\mathrm e^{-\varrho t}\sum_{n\ge0}(\varrho t)^n\mathsf P^n/n!\).
Uniform convergence on \([0,c]\) allows termwise integration and
gives \eqref{eq:common-Poisson-transitions}.
\end{proof}

The moment measures in \eqref{eq:common-moment-measures} come from
biorthogonality. If \(TB=xB\) and
\(\int B_i(x)\,\mathrm d\Psi(x)\,A_j(x)=\delta_{i,j}\), then
\(x^nB_i=\sum_k(T^n)_{i,k}B_k\). The sum is finite. Multiplication
by \(\mathrm d\Psi A_j\) and integration leave only the term
\(k=j\), giving
\(\mathrm d\nu_{i,j}=B_i\,\mathrm d\Psi\,A_j\).
The same argument applies to scalar mixed forms paired against
\(\mathrm{d}x\) in Section~\ref{sec:Markov-applications}.

A positive bidiagonal factorization gives an additional description
of each transition. Here positive means that the entries on the
diagonal and the permitted adjacent diagonal are strictly positive.
A separate positive diagonal factor may be absorbed into one of its
neighbors.

\begin{lemma}[Normalization of the individual factors]
\label{lem:common-stochastic-factors}
Suppose \(T=F_1\cdots F_s\), where each \(F_j\) is nonnegative
and bidiagonal with positive diagonal, and \(Th=ch\) with \(h>0\).
Put \(h^{[s]}=h\), and, successively for decreasing \(j\), put
\(h^{[j-1]}=F_jh^{[j]}\). Then
\begin{equation}\label{eq:common-factor-normalization}
 S_j\coloneq\diag(h^{[j-1]})^{-1}F_j\diag(h^{[j]}),
 \qquad j\in\{1,\dots,s\},
\end{equation}
is stochastic and bidiagonal, and
\(c^{-1}D_h^{-1}TD_h=S_1\cdots S_s\).
Thus a row transition is performed in the displayed order: a lower
factor moves down by one or stays, and an upper factor moves up by
one or stays.
\end{lemma}
\begin{proof}
All the intermediate vectors are strictly positive, and
\(h^{[0]}=ch\). The definition gives \(S_j\one=\one\).
In the product of the \(S_j\), consecutive diagonal matrices cancel,
leaving \(\diag(ch)^{-1}T\diag(h)\). The entry \((i,j)\) of this
product is the sum of the probabilities of all intermediate-state
paths from \(i\) to \(j\), in the order of the factors.
\end{proof}

\section{Toeplitz walks and their mixed Chebyshev representation}
\label{sec:probability}

At each step the particle starts at a state \(i\) and makes \(p+q\) independent trials, each with two outcomes, success or failure. If \(s\) trials succeed, the new state is \(i+q-s\). A negative destination kills the walk. Thus the jump ranges from \(-p\) to \(q\), and the success probabilities may differ from trial to trial.

The mixed Chebyshev measure gives the transition probabilities of this walk. Its upper spectral endpoint determines the choice of probabilities for which the mean jump is zero. For this centered walk, the density near the endpoint determines the return constant. The first-return constant also depends on the expected number of visits to zero before absorption, counting the initial visit at zero. For the binomial symbol of bandwidth \((1,r)\), conditioning the centered walk to stay nonnegative gives the Jacobi chain in Theorem~\ref{thm:common-binomial}.

\subsection{The Toeplitz symbol and its spectral measure}
\label{subsec:walk-spectral-data}

The Toeplitz symbol determines the support of the mixed Chebyshev measure.
At the upper endpoint two roots of the spectral equation meet, giving the
square-root behavior of the density used to calculate returns to zero.

Fix \(p,q\in\N\), put \(m=p+q\), and let \(\omega>0\) and
\(\beta_\nu>0\), \(\nu\in\{1,\dots,m\}\). Write
\begin{equation}\label{eq:walk-symbol}
 P(z)\coloneq\omega\prod_{\nu=1}^{m}(1+\beta_\nu z)
       =\sum_{\ell=-q}^{p}t_\ell z^{q+\ell},
 \qquad a(z)\coloneq z^{-q}P(z),
 \qquad T_{i,j}\coloneq t_{i-j}.
\end{equation}
Here \(i,j\in\Nzero\), and \(t_\ell=0\) outside
\(\{-q,\dots,p\}\). The results of
\cite{ManasBTPChebyshev2026} give a bounded ordered PBF for \(T\)
and associated polynomial rows \(B_i\) of length \(q\), polynomial
columns \(A_j\) of length \(p\), and a \(q\times p\) matrix of
positive measures \(\Psi\), such that
\begin{equation}\label{eq:walk-biorthogonality}
 TB=xB,\qquad
 \int B_i(x)\,\mathrm d\Psi(x)\,A_j(x)=\delta_{i,j}.
\end{equation}
These are the mixed-type Chebyshev families associated with the ordered
factorization. For \(p=q=1\) and \(P(z)=(1+z)^2\), both families
reduce to \(U_n((x-2)/2)\). The normalization fixes
\(B_0=(1,0,\dots,0)\) and \(A_0=(1,0,\dots,0)^{\mathsf T}\).

The measure has support \([\lambda_-,\lambda_+]\subset[0,\infty)\).
To specify its endpoints, order the parameters as
\(\beta_1\ge\cdots\ge\beta_m\) and put
\begin{equation}\label{eq:walk-F-critical}
 \mathcal F(z)\coloneq\sum_{\nu=1}^{m}
                     \frac{\beta_\nu z}{1+\beta_\nu z}.
\end{equation}
There is exactly one \(z_+>0\) with \(\mathcal F(z_+)=q\), and
\(\lambda_+=a(z_+)=\min_{r>0}a(r)\). Indeed,
\begin{equation}\label{eq:walk-symbol-derivative}
 \frac{a'(r)}{a(r)}=\frac{\mathcal F(r)-q}{r},\qquad r>0,
\end{equation}
and \(\mathcal F\) is strictly increasing from \(0\) to \(m\).
If \(\beta_q>\beta_{q+1}\), the equation \(\mathcal F(z)=q\) has
one solution \(z_-\in(-\beta_{q+1}^{-1},-\beta_q^{-1})\), and
\(\lambda_-=a(z_-)\). Otherwise \(\lambda_-=0\).

Only the scalar measure \(\mathrm d\Psi_{1,1}(x)=\rho(x)\,\mathrm{d}x\)
is needed for returns to zero. It has total mass one. Let \(S(\lambda)\)
be the group of \(q\) roots of \(P(z)-\lambda z^q\) that tend to zero
as \(\lambda\to\infty\). Its product determines the Stieltjes transform:
\begin{equation}\label{eq:walk-root-resolvent}
 \Gamma(\lambda)\coloneq
 \int_{\lambda_-}^{\lambda_+}\frac{\rho(x)}{\lambda-x}\,\mathrm{d}x
 =\frac{(-1)^{q+1}}{\omega}\prod_{u\in S(\lambda)}u.
\end{equation}
The root expression is continued from large \(|\lambda|\), where
\(\Gamma(\lambda)=[(\lambda I-T)^{-1}]_{0,0}\).
The interval of the measure need not be the full spectrum of \(T\)
as a semi-infinite operator.

At \(\lambda_+\), two roots meet at \(z_+\). Let
\(\mathcal S_{0,+}\) be the remaining \(q-1\) roots of modulus
strictly smaller than \(z_+\), counted with multiplicity. The scalar
density satisfies
\begin{equation}\label{eq:walk-upper-density}
 \rho(x)\sim C_+\sqrt{\lambda_+-x},\qquad
 C_+\coloneq\frac{\prod_{u\in\mathcal S_{0,+}}|u|}{\pi\omega}
                 \sqrt{\frac{2}{a''(z_+)}},
 \qquad x\uparrow\lambda_+.
\end{equation}
Ma\~nas~\cite{ManasBTPChebyshev2026} obtained the support, the root
formula and the endpoint density estimate, including the case of
repeated symbol roots.
An empty root product equals one.

\subsection{Bernoulli sums and absorption}\label{subsec:walk-kernels}

For a given tilt \(r>0\), the symbol specifies independent Bernoulli trials
whose success count has a Poisson-binomial distribution, binomial when their
success probabilities coincide. Absorption is tested after all \(p+q\) trials,
so the mass missing from a transition row is the probability that the complete
jump takes the walk below zero.

\begin{proposition}[Killed Poisson-binomial walks]
\label{prop:poisson-binomial-walk}
Fix positive integers \(p,q\), put \(m=p+q\), and take \(\omega>0\) and \(\beta_1,\ldots,\beta_m>0\). Let \(P(z)=\omega\prod_{\nu=1}^m(1+\beta_\nu z)\) and let \(T\) be the banded Toeplitz matrix of its coefficients in \eqref{eq:walk-symbol}.
For $r>0$, define
\begin{equation}\label{eq:tilted-kernel}
 \mathsf P^{(r)}_{i,j}
 =\frac{r^{i-j}t_{i-j}}{a(r)},\qquad i,j\in\Nzero,
 \qquad \pi_\nu(r)=\frac{\beta_\nu r}{1+\beta_\nu r}.
\end{equation}
Let $\mathsf X_{n,\nu}$ be independent Bernoulli variables with success
probabilities $\pi_\nu(r)$ and set
\begin{equation}\label{eq:Bernoulli-walk}
 Y_{n+1}=Y_n+J_n,\qquad
 J_n=q-\sum_{\nu=1}^{m}\mathsf X_{n,\nu},\qquad
 \sigma_{\rm abs}=\inf\{n\in\Nzero:Y_n<0\}.
\end{equation}
Starting from $i\in\Nzero$, $\mathsf P^{(r)}$ is the transition matrix
of this walk killed at $\sigma_{\rm abs}$. Its jumps range from $-p$ to $q$.
Its row sums equal one for $i\ge p$, while for $i\in\{0,\dots,p-1\}$ the
missing mass is
\begin{equation}\label{eq:absorption-deficit}
 1-\sum_{j\in\Nzero}\mathsf P^{(r)}_{i,j}
 =\mathbb P\!\left[\sum_{\nu=1}^{m}\mathsf X_{n,\nu}>q+i\right]>0.
\end{equation}
Adding an absorbing state with these transition probabilities gives a
stochastic matrix. Before absorption, the increment moments are
\begin{equation}\label{eq:walk-drift-variance}
 \mathbb E[J_n]=q-\mathcal F(r),\qquad
 \operatorname{Var}(J_n)
 =\sum_{\nu=1}^{m}\frac{\beta_\nu r}{(1+\beta_\nu r)^2}.
\end{equation}
\end{proposition}
\begin{proof}
For \(X_n=\sum_\nu\mathsf X_{n,\nu}\), multiplying the Bernoulli
generating functions \((1+\beta_\nu rs)/(1+\beta_\nu r)\) gives
\(\mathbb E[s^{X_n}]=P(rs)/P(r)\).
The coefficient of \(s^{q+i-j}\) yields
\(\mathbb P[J_n=j-i]=t_{i-j}r^{q+i-j}/P(r)=\mathsf P^{(r)}_{i,j}\).
Restricting the endpoint to $j\in\Nzero$ proves the transition and deficit
formulas. Independence gives \eqref{eq:walk-drift-variance}.
\end{proof}

For the binomial family $P(z)=(1+z)^m$, $r=1$ gives fair coins and
\begin{equation}\label{eq:fair-binomial-walk}
 \mathsf P^{(1)}=2^{-m}T,\qquad
 J_n=q-X_n,\qquad X_n\sim\operatorname{Bin}(m,1/2).
\end{equation}
For the family with geometrically spaced roots, the individual success
probabilities are $\alpha\tau^\nu r/(1+\alpha\tau^\nu r)$,
$\nu\in\{0,\dots,m-1\}$. Thus equal root parameters mean identically distributed
coins, and unequal root parameters mean independent coins with
different probabilities. Absorption is determined by the position
reached after all Bernoulli trials in each step.

\subsection{Spectral transition and first-return laws}\label{subsec:walk-spectral}

The mixed Chebyshev integral gives each transition probability of the killed
walk. At the origin, the renewal identity converts its return probabilities
into the generating function of the first positive return before absorption.

\begin{proposition}[Spectral transition and first-return formulas]
\label{prop:walk-spectral}
Let \(p,q\) be positive integers, let \(P(z)=\omega\prod_{\nu=1}^{p+q}(1+\beta_\nu z)\) with \(\omega,\beta_\nu>0\), and take \(r>0\). Choose an ordered positive bidiagonal factorization of its banded Toeplitz recurrence and let \(A,B,\Psi\) be the corresponding biorthogonal polynomial families and matrix of measures. For all $i,j,n\in\Nzero$,
\begin{equation}\label{eq:walk-KM}
 \mathbb P_i[Y_n=j,\ \sigma_{\rm abs}>n]
 =[\mathsf P^{(r)n}]_{i,j}
 =r^{i-j}\int_{\lambda_-}^{\lambda_+}
 \left(\frac{x}{a(r)}\right)^n B_i(x)\,\dd\Psi(x)\,A_j(x).
\end{equation}
In particular, $\Psi_{1,1}$ has total mass one and
\begin{equation}\label{eq:walk-return-moments}
 \mathbb P_0[Y_n=0,\ \sigma_{\rm abs}>n]
 =\int_{\R}\left(\frac{x}{a(r)}\right)^n\dd\Psi_{1,1}(x).
\end{equation}
For $|z|<1$, the generating functions for returns and for the first
return before absorption are
\begin{align}
 G_r(z)&=\int_{\R}\frac{\dd\Psi_{1,1}(x)}{1-zx/a(r)},
 \label{eq:walk-return-Green}\\
 F_r(z)&=\mathbb E_0[z^{\sigma_0^+};\ \sigma_0^+<\sigma_{\rm abs}]
 =1-\frac1{G_r(z)},\qquad
 \sigma_0^+=\inf\{n\in\mathbb N:Y_n=0\}.
 \label{eq:walk-first-return}
\end{align}
\end{proposition}
\begin{proof}
Use \(h_i=r^{-i}\), \(c=a(r)\), and
\(\mathrm d\nu_{i,j}=B_i\,\mathrm d\Psi\,A_j\) in
Proposition~\ref{prop:common-Markov-formulas}.
The previous proposition proves substochasticity, and
\(\lambda_+\le a(r)\) gives the required support bound.
At the origin the initial vectors select
\(\mathrm d\nu_{0,0}=\mathrm d\Psi_{1,1}=\rho\,\mathrm{d}x\),
which has total mass one. The three identities follow from
\eqref{eq:common-spectral-transitions} and
\eqref{eq:common-return-functions}.
\end{proof}

\subsection{Centering and return asymptotics}\label{subsec:walk-asymptotics}

Among the choices $r>0$ in \eqref{eq:tilted-kernel}, the upper
spectral endpoint selects the unique walk with zero mean increment.
The density there gives the return constant.

For the centered walk the series \(G_{z_+}(z)\) has radius of convergence one. Its value \(G_*\coloneq G_{z_+}(1)\) is the expected number of visits to zero before absorption, starting at zero. This value enters the first-return constant in Proposition~\ref{prop:walk-return-asymptotics}.

\begin{proposition}[Centering and the upper spectral endpoint]
\label{prop:walk-centering}
For positive integers \(p,q\) and symbol \(P(z)=\omega\prod_{\nu=1}^{p+q}(1+\beta_\nu z)\) with \(\omega,\beta_\nu>0\), the unique value of \(r>0\) for which the mean increment is zero is $r=z_+$ of \eqref{eq:walk-F-critical}. Its normalizing constant is
$a(z_+)=\lambda_+$. In the binomial case,
\begin{equation}\label{eq:centered-binomial}
 r_*=\frac qp,\qquad a(r_*)=c=\frac{m^m}{p^p q^q},\qquad
 X_n\sim\operatorname{Bin}(m,q/m),\qquad
 \operatorname{Var}(J_n)=\frac{pq}{m}.
\end{equation}
\end{proposition}
\begin{proof}
The mean increment in \eqref{eq:walk-drift-variance} is
$q-\mathcal F(r)$, so it vanishes exactly when $\mathcal F(r)=q$.
The function $\mathcal F$ is strictly increasing from $0$ to $m$;
there is therefore exactly one such $r$, namely $z_+$.
Equation~\eqref{eq:walk-symbol-derivative} shows that $a'(r)<0$ below $z_+$
and $a'(r)>0$ above it. Thus $a(z_+)$ is its unique minimum,
which is $\lambda_+$ by the spectral data above.

When $P(z)=(1+z)^m$, the equation $mr/(1+r)=q$ reduces to $pr=q$.
Hence $r_*=q/p$ and each Bernoulli probability is
$r_*/(1+r_*)=q/m$. There are $m$ independent trials, so
$X_n$ has distribution $\operatorname{Bin}(m,q/m)$ and
$\operatorname{Var}(J_n)=\operatorname{Var}(X_n)=m(q/m)(p/m)=pq/m$.
Finally, substitution in $a(r)=(1+r)^m/r^q$ gives
$a(r_*)=m^m/(p^p q^q)$.
\end{proof}

For the walk in \eqref{eq:tilted-kernel}, the Laurent polynomial of the
jump probabilities is \(Q_r(u)\coloneq a(r/u)/a(r)\). With these weights,
the excursions of Banderier and Flajolet are precisely the paths from
zero to zero that stay in \(\Nzero\). Their arches are the excursions
of positive length with no intermediate visit to zero. Theorems~3 and~5
of \cite{BanderierFlajolet2002} give the respective asymptotic constants
for these two classes of paths. For the negative-root Toeplitz class,
the spectral calculation below identifies both constants from the upper
endpoint behavior of the mixed Chebyshev measure and its Green function,
including repeated symbol roots.

For \(n\in\mathbb N\), write
\(u_n(r)\coloneq\mathbb P_0^{(r)}[Y_n=0,\ \sigma_{\rm abs}>n]\)
for the probability of a visit to zero and
\(f_n(r)\coloneq\mathbb P_0^{(r)}[\sigma_0^+=n<\sigma_{\rm abs}]\)
for the probability of a first positive return. Set \(u_0(r)=1\).

\begin{proposition}[Algebraic return laws and their asymptotic constants]
\label{prop:walk-return-asymptotics}
Let \(p,q\) be positive integers, let \(P(z)=\omega\prod_{\nu=1}^{p+q}(1+\beta_\nu z)\) with \(\omega,\beta_\nu>0\), and kill the Toeplitz walk when it first enters a negative state. For every \(r>0\), the return and first-return functions \(G_r\) and \(F_r\) in
\eqref{eq:walk-return-Green}--\eqref{eq:walk-first-return} are
algebraic functions of their argument. Put
$R_r\coloneq a(r)/\lambda_+\ge1$. Their coefficients satisfy
\begin{equation}\label{eq:walk-return-asymptotics}
 u_n(r)\sim C_{\rm ret}R_r^{-n}n^{-3/2},\qquad
 f_n(r)\sim\frac{C_{\rm ret}}{G_*^2}R_r^{-n}n^{-3/2},
 \qquad n\to\infty.
\end{equation}
Here the expected number of visits to zero before absorption for
the centered walk, counting the initial visit, is
\begin{equation}\label{eq:walk-critical-Green}
 G_*\coloneq G_{z_+}(1)=\int_{\lambda_-}^{\lambda_+}
 \frac{\lambda_+\rho(x)}{\lambda_+-x}\,\dd x
 =\frac{\lambda_+z_+}{\omega}\prod_{u\in\mathcal S_{0,+}}|u|\in(1,\infty),
\end{equation}
and the positive constant in \eqref{eq:walk-return-asymptotics} is
\begin{equation}\label{eq:walk-return-constant}
 C_{\rm ret}\coloneq\frac{\sqrt\pi}{2}C_+\lambda_+^{3/2}
 =\frac{G_*}{\sqrt{2\pi\sigma_*^2}},\qquad
 \sigma_*^2\coloneq\sum_{\nu=1}^{m}
             \frac{\beta_\nu z_+}{(1+\beta_\nu z_+)^2}.
\end{equation}
The root set $\mathcal S_{0,+}$ and the density constant $C_+$
are defined in \eqref{eq:walk-upper-density}; an empty product is one. The quantity $\sigma_*^2$ is the increment variance of the
centered walk. One has $R_r=1$ exactly when $r=z_+$; every other
choice gives an additional exponential decrease.
\end{proposition}
\begin{proof}
\emph{Algebraicity and the value at the endpoint.}
The Stieltjes transform of $\rho$ is $\Gamma$ in
\eqref{eq:walk-root-resolvent}. Consequently, for
$z$ sufficiently close to zero and then by analytic continuation,
\begin{equation}\label{eq:walk-algebraic-Green}
 G_r(z)=\frac{a(r)}{z}\Gamma\!\left(\frac{a(r)}{z}\right),
 \qquad F_r(z)=1-\frac1{G_r(z)}.
\end{equation}
The apparent singularity at zero is removable and $G_r(0)=1$.
Each root of $P(w)-\lambda w^q$ is algebraic in $\lambda$.
Their finite product $\Gamma$, and hence both functions in
\eqref{eq:walk-algebraic-Green}, are algebraic.

For the centered walk, the moment formula and monotone convergence
give the integral in \eqref{eq:walk-critical-Green}.
The estimate $\rho(x)\sim C_+\sqrt{\lambda_+-x}$ makes its
integrand integrable at $\lambda_+$. There is no singularity
elsewhere in the support, so $G_*<\infty$.
Also $G_*>1$, since $u_0(z_+)=1$ and the probability of a zero
increment, $u_1(z_+)$, is positive.
As $\lambda\downarrow\lambda_+$ from above, the $q$ roots in
the product defining $\Gamma$ tend to $\mathcal S_{0,+}$ and
$z_+$. The value of $\Gamma$ is positive on this real interval.
Its limiting value is therefore
$z_+\prod_{u\in\mathcal S_{0,+}}|u|/\omega$.
Taking the limit in \eqref{eq:walk-algebraic-Green} proves the
root expression in \eqref{eq:walk-critical-Green}.

\emph{Reduction to the centered walk.}
For a path of length $n$ from zero to zero, the powers of $r$ in
\eqref{eq:tilted-kernel} cancel. Its probability is its Toeplitz
path weight divided by $a(r)^n$. The same cancellation holds if
earlier visits to zero are forbidden. Comparing with $r=z_+$ gives
the exact identities
\begin{equation}\label{eq:walk-return-rescaling}
 u_n(r)=R_r^{-n}u_n(z_+),\qquad
 f_n(r)=R_r^{-n}f_n(z_+).
\end{equation}
It therefore suffices to determine the two centered asymptotics.

\emph{Return probabilities.}
In \eqref{eq:walk-return-moments}, the part of the integral a
fixed distance below $\lambda_+$ decreases exponentially.
In the remaining part make the change $x=\lambda_+(1-y/n)$.
The moment factor tends to $\mathrm e^{-y}$, while the density
and the differential contribute
$C_+\lambda_+^{3/2}n^{-3/2}y^{1/2}\,\dd y$.
For a sufficiently small fixed endpoint interval, the density is
bounded by a constant times $\sqrt{\lambda_+-x}$ and
$(1-y/n)^n\le\mathrm e^{-y}$.
Dominated convergence therefore yields
\[
 u_n(z_+)\sim C_+\lambda_+^{3/2}n^{-3/2}
       \int_0^\infty \mathrm e^{-y}y^{1/2}\,\dd y
 =\frac{\sqrt\pi}{2}C_+\lambda_+^{3/2}n^{-3/2},
 \qquad n\to\infty.
\]
This proves the first equivalent and the first expression for
$C_{\rm ret}$. Differentiation at the critical point gives
\(a''(z_+)=\lambda_+\sigma_*^2/z_+^2\).
Substitution into \eqref{eq:walk-upper-density}, together with
\eqref{eq:walk-critical-Green}, gives the second expression in
\eqref{eq:walk-return-constant}.

\emph{First-return probabilities.}
The integral representation makes $G_{z_+}$ analytic on
$\mathbb C\setminus[1,\infty)$. It has no zeros there: for nonreal
$z$, the imaginary part of each integrand has the sign of
$\operatorname{Im} z$, and their integral has that sign strictly; for real
$z<1$, the integrand is positive. Hence $F_{z_+}=1-G_{z_+}^{-1}$
is analytic on the same domain. In particular, there are no other
singularities on the unit circle.

The root tending to $z_+$ has the expansion
\[
 z_{\rm s}(\lambda)=z_+
 -\sqrt{\frac{2}{a''(z_+)}}\sqrt{\lambda-\lambda_+}
 +\mathrm O(\lambda-\lambda_+),\qquad \lambda\to\lambda_+.
\]
The product of the other $q-1$ roots is analytic at $\lambda_+$,
because that group remains separated from the colliding pair.
Using \eqref{eq:walk-algebraic-Green} with $r=z_+$ therefore gives
\[
 \begin{aligned}
 G_{z_+}(z)&=G_*-2\sqrt\pi C_{\rm ret}\sqrt{1-z}
                  +\mathrm O(1-z),\\
 F_{z_+}(z)&=1-\frac1{G_*}
       -\frac{2\sqrt\pi C_{\rm ret}}{G_*^2}\sqrt{1-z}
                  +\mathrm O(1-z),
 \end{aligned}
 \qquad z\to1\text{ in }\mathbb C\setminus[1,\infty).
\]
These are convergent local expansions in powers of $\sqrt{1-z}$.
The integer powers are analytic at $1$, and the next noninteger
power has order $3/2$. The estimate \([z^n]\sqrt{1-z}\sim-n^{-3/2}/(2\sqrt\pi)\)
as \(n\to\infty\), together with the coefficient theorem of
\cite{FlajoletOdlyzko1990}, gives
$f_n(z_+)\sim C_{\rm ret}G_*^{-2}n^{-3/2}$.
Equation~\eqref{eq:walk-return-rescaling} proves the result for
every $r>0$.
\end{proof}

In particular, the probability of a first return before absorption
for the centered walk is $F_{z_+}(1)=1-G_*^{-1}<1$.
The exponent $3/2$ is unchanged by the lower endpoint behavior,
including coincident root parameters.

For a nonsymmetric example with distinct roots take \(p=1\), \(q=2\)
and \(P(z)=(1+z)(1+2z)(1+5z)\). Since
\(P(z)-36z^2=(z-1)^2(10z+1)\), the critical point is \(z_+=1\),
with \(\lambda_+=36\) and \(\mathcal S_{0,+}=\{-1/10\}\).
Equations~\eqref{eq:walk-critical-Green} and~\eqref{eq:walk-return-constant}
give \(G_*=18/5\) and \(\sigma_*^2=11/18\). The respective constants for
returns and first returns are \(54/(5\sqrt{11\pi})\) and \(5/(6\sqrt{11\pi})\).
The probability of staying at zero is \(t_0/\lambda_+=17/36\).
The harmonic ratio in a diagonal entry equals one, so this value persists
under the conservative transform. The binomial symbol of the same bandwidth
has \(t_0=3\) and \(\lambda_+=27/4\), giving \(4/9\).

\subsection{A conservative transform and its transience}
\label{subsec:walk-transform}

The centered walk is eventually absorbed, but rescaling each transition by
the ratio of a positive harmonic function at the arrival and departure states
gives its conservative Doob transform. The return estimates show that this
transformed chain is transient.

\begin{proposition}[A conservative positive harmonic transform]
\label{prop:walk-Doob}
For positive integers \(p,q\), take a Toeplitz symbol \(P(z)=\omega\prod_{\nu=1}^{p+q}(1+\beta_\nu z)\) with \(\omega,\beta_\nu>0\). Choose the parameter \(z_+>0\) that makes the mean jump zero and kill the walk at its first negative position. Denote its transition matrix on the nonnegative states by \(\widehat{\mathsf P}=\mathsf P^{(z_+)}\).
The bounded-jump centered walk has $\sigma_{\rm abs}<\infty$ almost surely.
Define
\begin{equation}\label{eq:overshoot-harmonic}
 \mathfrak h_i=i-\mathbb E_i[Y_{\sigma_{\rm abs}}],\qquad i\in\Nzero.
\end{equation}
Then
\begin{equation}\label{eq:harmonic-bounds}
 i+1\le\mathfrak h_i\le i+p,\qquad
 \widehat{\mathsf P}\mathfrak h=\mathfrak h.
\end{equation}
Consequently
\begin{equation}\label{eq:conservative-transform}
 \mathsf P^\uparrow_{i,j}
 =\widehat{\mathsf P}_{i,j}\frac{\mathfrak h_j}{\mathfrak h_i}
\end{equation}
is a stochastic matrix on $\Nzero$. Its $n$-step probabilities are
\eqref{eq:walk-KM}, with $r=z_+$, multiplied by
$\mathfrak h_j/\mathfrak h_i$.
\end{proposition}
\begin{proof}
To prove almost sure absorption, fix an integer $N>i$ and stop when the walk first
leaves $\{0,\dots,N-1\}$; call this time $\sigma_N$. The increment
$-p$ has positive probability. A sufficiently long block of such
increments forces exit from this finite interval, from any of its
states. Independence bounds the probability of surviving successive
blocks by a geometric sequence, so $\sigma_N<\infty$ almost surely.
The centered walk is a martingale and its stopped values are bounded
between $-p$ and $N+q-1$. Optional stopping, first at
$\min(n,\sigma_N)$ and then by bounded convergence, gives
$\mathbb E_i[Y_{\sigma_N}]=i$.

Let $u_N$ be the probability of exit through the upper endpoint.
The exit value is at least $N$ on that event and at least $-p$
otherwise, so \(i\ge Nu_N-p(1-u_N)\) and hence \(u_N\le(i+p)/(N+p)\).
If the walk never enters the negative half-line, it must exit each
finite interval through its upper endpoint. Hence
$\mathbb P_i[\sigma_{\rm abs}=\infty]\le u_N$ for every $N>i$, and letting
$N\to\infty$ proves $\sigma_{\rm abs}<\infty$ almost surely.

At absorption, $-p\le Y_{\sigma_{\rm abs}}\le-1$, because the preceding state
was nonnegative and each downward jump is at most $p$. This proves
finiteness and the bounds $i+1\le\mathfrak h_i\le i+p$. Put
$u(i)=\mathbb E_i[Y_{\sigma_{\rm abs}}]$ for $i\in\Nzero$ and $u(j)=j$ for $j<0$.
The first-step decomposition gives $u(i)=\mathbb E_i[u(Y_1)]$,
while centering gives $i=\mathbb E_i[Y_1]$. Their difference, with
$\mathfrak h_j=0$ for $j<0$, proves
$\widehat{\mathsf P}\mathfrak h=\mathfrak h$.
As \(\mathfrak h_i>0\), the transformed entries are nonnegative.
The sum of row \(i\) is \((\widehat{\mathsf P}\mathfrak h)_i/\mathfrak h_i=1\).
Along a finite path, the factors $\mathfrak h_{i_{h+1}}/\mathfrak h_{i_h}$
multiply to $\mathfrak h_j/\mathfrak h_i$. Summing the path weights
therefore gives
$[(\mathsf P^\uparrow)^n]_{i,j}
 =\mathfrak h_j[\widehat{\mathsf P}^{\,n}]_{i,j}/\mathfrak h_i$,
which is the asserted formula for its transition probabilities.
\end{proof}

The function $\mathfrak h$ also gives the usual conditioning of the
centered walk to remain nonnegative. To identify it, let
$\mathcal H_0=0$ and let $\mathcal H_k$ be the depths of its
successive strict minima when started at zero. Set
$N_i\coloneq\inf\{k:\mathcal H_k>i\}$ and
$V(i)\coloneq\sum_{k\in\Nzero}\mathbb P[\mathcal H_k\le i]$.
The increments of $\mathcal H_k$ are independent, identically
distributed, and belong to $\{1,\dots,p\}$; also $N_i\le i+1$.
The position at absorption gives \(\mathfrak h_i=\mathbb E[\mathcal H_{N_i}]\).
By Wald's identity this is \(\mathbb E[\mathcal H_1]\mathbb E[N_i]
=\mathbb E[\mathcal H_1]V(i)\).
The constant cancels in the ratios defining
$\mathsf P^\uparrow$. The renewal-function conditioning theorem
\cite{BertoinDoney1994,CaravennaChaumont2008} therefore identifies
this transform with the limit of conditioning on
$\sigma_{\rm abs}>N$ as $N\to\infty$, for each fixed finite-time
event. Conditioning on eternal survival itself would divide by
zero. The hypotheses hold because the increments have mean zero,
bounded support, positive variance, and positive probabilities
of jumps $-1$, $0$, and $1$.

The return asymptotics identify a further property of this
conservative process. Conservation means that every row sum is
one; it does not mean that the process returns to its starting state.

\begin{corollary}[Transience of the conservative transform]
\label{cor:walk-transform-transience}
Let \(p,q\) be positive integers and take the centered Toeplitz walk with symbol \(P(z)=\omega\prod_{\nu=1}^{p+q}(1+\beta_\nu z)\), \(\omega,\beta_\nu>0\), killed on entering a negative state. Its conservative transform by \(\mathfrak h_i=i-\mathbb E_i[Y_{\sigma_{\rm abs}}]\) has transition matrix \(\mathsf P^\uparrow\). This chain is irreducible and transient, so it visits each state only finitely many times almost surely. Starting from zero,
\begin{equation}\label{eq:walk-transform-returns}
 [ (\mathsf P^\uparrow)^n]_{0,0}
 =u_n(z_+)\sim C_{\rm ret}n^{-3/2},\qquad n\to\infty.
\end{equation}
Its expected total number of visits to zero, including time zero,
is $G_*$, and its probability of ever returning to zero at a
positive time is $1-G_*^{-1}$.
\end{corollary}
\begin{proof}
Both nearest-neighbor jumps have positive probability wherever
their endpoints are nonnegative. Multiplication by positive
harmonic ratios preserves this property, so the chain is
irreducible. Along a path from zero to zero the harmonic ratios
multiply to one. Thus its return probabilities are $u_n(z_+)$,
and the same argument with earlier returns forbidden gives
the first-return probabilities $f_n(z_+)$.
Proposition~\ref{prop:walk-return-asymptotics} and
\eqref{eq:walk-critical-Green} now give
\eqref{eq:walk-transform-returns} and the two asserted sums.
The finite sum of return probabilities makes zero transient;
irreducibility gives the same conclusion for every state.
\end{proof}

The harmonic function remains linked to the polynomial families
of Subsection~\ref{subsec:walk-spectral-data}. Put
$\psi_i\coloneq z_+^{-i}\mathfrak h_i$. Substitution of
$\widehat{\mathsf P}_{i,j}=z_+^{i-j}T_{i,j}/\lambda_+$ in
the harmonic equation gives $T\psi=\lambda_+\psi$.
The first $q$ entries determine this recurrence uniquely. Let
$\mathcal B_{\rm in}$ be the $q\times q$ matrix whose rows are
$B_0(\lambda_+),\dots,B_{q-1}(\lambda_+)$. It is invertible by the
triangular initial normalization. Thus \(\psi=B(\lambda_+)\boldsymbol c\),
where \(\boldsymbol c=\mathcal B_{\rm in}^{-1}
[z_+^{-i}\mathfrak h_i]_{i\in\{0,\ldots,q-1\}}\).
This choice gives exactly the required first $q$ values. For $p=1$ the absorbing
position is exactly $-1$, and $\mathfrak h_i=i+1$.

The same positive vector \(\psi\) normalizes the Toeplitz PBF through
\(\mathsf P^\uparrow=\lambda_+^{-1}\diag(\psi)^{-1}T\diag(\psi)\).
Absorb the positive diagonal into the first upper factor and apply
Lemma~\ref{lem:common-stochastic-factors}. Each transition of this
conservative process is a sequence of \(p\) down-or-stay and \(q\)
up-or-stay moves. The probabilities of these elementary moves depend
on the state. The independent Bernoulli description in
Proposition~\ref{prop:poisson-binomial-walk} describes the original
killed walk, with absorption tested after the whole increment; the
normalized bidiagonal factors describe the conservative transform.

\section{Jacobi systems and notions of positivity}
\label{sec:preliminaries}

For the Toeplitz walks of Section~\ref{sec:probability}, the roots of the symbol polynomial determine the recurrence and its positive bidiagonal factors. On the Jacobi side the data are the row weights and the ordered column exponents. Their moment matrix determines the recurrence, and evaluation at \(x=1\) supplies the fixed vector used in the Markov normalization. Theorem~\ref{thm:common-binomial} identifies the two normalized matrices for the binomial family. The prescribed Christoffel factors of that same family lose positivity at \(q=3\). Section~\ref{sec:positivity-regions} gives tests for entrywise positivity and determines the exact regions for a full PBF and for positivity of the prescribed factors.

\subsection{Notation}

Rising factorials and Mellin transforms describe the moments of the Jacobi weights,
while ordered row and column sets specify the minors used to test positivity.

For \(z\in\mathbb C\) put \((z)_0\coloneq1\) and
\((z)_n\coloneq\prod_{k=0}^{n-1}(z+k)\) for \(n\ge1\).
For tuples \(\boldsymbol c=(c_1,\ldots,c_d)\) and
\(\boldsymbol m=(m_1,\ldots,m_d)\), put
\((\boldsymbol c)_n\coloneq\prod_{i=1}^d(c_i)_n\) and
\((\boldsymbol c)_{\boldsymbol m}\coloneq\prod_{i=1}^d(c_i)_{m_i}\).
For a polynomial \(f\), \([x^k]f\) denotes the coefficient of \(x^k\).
The Mellin--Barnes convention is
\begin{equation}
\label{eq:Markov-Meijer-G-definition}
G_{r,s}^{m,n}
\left(
z\,\middle|\,
\begin{matrix}
a_1,\ldots,a_r\\
b_1,\ldots,b_s
\end{matrix}
\right)
\coloneq
\frac{1}{2\pi\mathrm i}
\int_{\mathcal L}
\frac{
\prod_{j=1}^{m}\Gamma(b_j+u)
\prod_{j=1}^{n}\Gamma(1-a_j-u)
}{
\prod_{j=m+1}^{s}\Gamma(1-b_j-u)
\prod_{j=n+1}^{r}\Gamma(a_j+u)
}
z^{-u}\,\dd u ,
\end{equation}
where \(\mathcal L\) is an upward-oriented separating contour for the
two numerator pole families, in a domain where the integral converges;
elsewhere the function is continued analytically when possible. This fixes
the order of the upper and lower parameters used below.  See
\cite{slater}.  For a matrix \(M\), the notation \(M[I,J]\) denotes the
submatrix with ordered row set \(I\) and column set \(J\), and
\(\boldsymbol e_j^{(d)}\), \(1\le j\le d\), is the \(j\)-th coordinate
vector in \(\mathbb R^d\); the superscript is omitted when the dimension is
clear.  Thus Markov state \(n\) corresponds to \(\boldsymbol e_{n+1}\).

The principal symbols are listed below. A calligraphic moment matrix,
a scalar form, and its vector of polynomial components have different roles.
\begin{center}
\small
\begin{tabular}{p{3.7cm}p{10.5cm}}
\hline
Symbol & Meaning \\ \hline
\(p,q;\ \boldsymbol\alpha,\boldsymbol a,\boldsymbol b\)
 & Column and row counts; column exponents and two row-parameter lists.\\
\(\mathscr M=\mathcal L\mathcal U\)
 & Moment matrix and its unit-lower/upper triangular factorization.\\
\(T=LDU\)
 & Recurrence matrix and its normalized unit LDU decomposition;
 the triangular factors \(L,U\) have unit diagonal.\\
\(C,\mathcal C;\ D_0,d_N\)
 & Coefficients of the moment functions in the rational Newton basis, and the block diagonal matrix repeating these coefficients.
 Its periodic diagonal \(D_0\) has entries \(d_N=c_{N\bmod q,N\bmod q}\).\\
\(A_h,B_h;\ \zeta_n\)
 & Newton zero and pole parameters; labelled column nodes.\\
\(B_n,A_n;\ B_n^{(j)},A_n^{(i)}\)
 & Mixed scalar forms and their polynomial components. Newton
 \(A_h,B_h\) above occur only in parameter products.\\
\(L_k,U_s;\ V_s,\widetilde U_s,\mathsf N_s\)
 & Prescribed Christoffel factors, followed by upper bidiagonal factors from the Newton basis and their normalizations to unit superdiagonal or unit diagonal.\\
\(\mathcal Q^-,\mathcal Q^+;\ \kappa^\pm_{k,n}\)
 & Signed triangular inverses and their initial-column minor ratios.\\
\(h,H,P\)
 & Positive fixed vector, \(H=\diag(h)\), and \(P=H^{-1}TH\).\\
\hline
\end{tabular}
\end{center}

\subsection{Jacobi weights and the moment matrix}
\label{subsec:Jacobi-like-moments}

The Mellin transforms make the parameter dependence of every moment
explicit. Common Gamma factors are removed before Mellin inversion,
so the same definitions include exact parameter cancellations.

For real \(u<v\) and \(0<x<1\), put
\(\mathcal B_{u,v}(x)\coloneq x^u(1-x)^{v-u-1}/\Gamma(v-u)\).
The beta integral gives its Mellin transform
\(\int_0^1x^{s-1}\mathcal B_{u,v}(x)\,\dd x=\Gamma(s+u)/\Gamma(s+v)\).
The Mellin convolution
\((f*g)(x)\coloneq\int_x^1f(t)g(x/t)\,\dd t/t\)
gives a positive weight on \((0,1)\) whose Mellin transform is the
product of the corresponding Gamma quotients.

Fix \(p,q\ge1\) and write \(\boldsymbol\alpha=(\alpha_1,\ldots,\alpha_p)\),
\(\boldsymbol a=(a_1,\ldots,a_q)\) and \(\boldsymbol b=(b_1,\ldots,b_q)\).
Assume \(a_1<\cdots<a_q\) and \(b_1<\cdots<b_q\). Every common value
has a unique occurrence in each list. Put
\begin{equation}
\label{eq:Jacobi-like-full-reduction}
\mathcal Z(\boldsymbol a,\boldsymbol b)
\coloneq\{a_1,\ldots,a_q\}\cap\{b_1,\ldots,b_q\},
\qquad
(\boldsymbol a^\circ,\boldsymbol b^\circ)
\coloneq\operatorname{red}(\boldsymbol a,\boldsymbol b),
\end{equation}
where \(\operatorname{red}\) deletes from both lists every value in
\(\mathcal Z(\boldsymbol a,\boldsymbol b)\), retaining the inherited order.
These are the \emph{fully reduced lists}. The first chain of inequalities
below gives the \emph{cyclic column order}. The remaining inequalities
order the two row lists and compare their entries in pairs.
\begin{equation}
\label{eq:Jacobi-like-basic-order}
\alpha_1<\cdots<\alpha_p<\alpha_1+1,\qquad
a_1<\cdots<a_q,\qquad
b_1<\cdots<b_q,\qquad
a_h\le b_h.
\end{equation}
\noeqref{eq:Jacobi-like-basic-order}%
The integrability assumptions are \(a_1>-1\) and \(\alpha_i+a_h>-1\)
for every \(i,h\). Under these assumptions the \(q\) row weights are
defined by their Mellin transforms
\begin{equation}
\label{eq:Jacobi-like-weight-Mellin}
\int_0^1x^{s-1}w_j(x)\,\dd x
=
\frac{1}{s+b_j}
\prod_{h=1}^{q}
\frac{\Gamma(s+a_h)}{\Gamma(s+b_h)},
\qquad 1\le j\le q.
\end{equation}
When \(a_h<b_h\) for every \(h\), \(w_j\) is the Mellin convolution of
the \(q\) factors \(\mathcal B_{a_h,b_h+\delta_{j,h}}\).
Equivalently, the Mellin--Barnes definition
\eqref{eq:Markov-Meijer-G-definition} gives the single-function
representation
\begin{equation}
w_j(x)
=
G_{q,q}^{q,0}
\left(
x\,\middle|\,
\begin{matrix}
\boldsymbol b+\boldsymbol e_j\\
\boldsymbol a
\end{matrix}
\right),
\qquad 0<x<1.
\end{equation}
Indeed, its Mellin transform is
\(\prod_{h=1}^{q}\frac{\Gamma(s+a_h)}{\Gamma(s+b_h+\delta_{j,h})}\).
The identity \(\Gamma(s+b_j+1)=(s+b_j)\Gamma(s+b_j)\) gives
\eqref{eq:Jacobi-like-weight-Mellin}.
With the notation in \eqref{eq:Jacobi-like-full-reduction}, the common
Gamma quotient has the exact reduced form
\begin{equation}
\prod_{h=1}^{q}\frac{\Gamma(s+a_h)}{\Gamma(s+b_h)}
=
\frac{\prod_{a\in\boldsymbol a^\circ}\Gamma(s+a)}
{\prod_{b\in\boldsymbol b^\circ}\Gamma(s+b)}.
\end{equation}
Thus cross-cancellations \(a_u=b_v\), including \(u\ne v\), are performed
before Mellin inversion. The additional factor \((s+b_j)^{-1}\) in the
\(j\)-th row is retained. At an equality \(a_h=b_h\), the corresponding Gamma factor
equals one and is represented by the unit point mass \(\delta_1\):
indeed, \(\mathcal B_{u,b_h}(x)\dd x\) converges weakly to
\(\delta_1\) as \(u\uparrow b_h\). Mellin convolution with
\(\delta_1\) is the identity. Cross-cancellation leaves the Mellin
product unchanged. In each row the factor \((s+b_j)^{-1}\), which is
the Mellin transform of \(x^{b_j}\) on \((0,1)\), remains. Thus even
when the common Gamma quotient is one, the row is a density rather
than a point mass.

The \((j,i)\) entry of the Jacobi matrix of measures is
\(w_j(x)x^{\alpha_i}\dd x\) for \(j\in\{1,\ldots,q\}\) and
\(i\in\{1,\ldots,p\}\). Write a row index as \(N=qu+j-1\) and a column index as
\(M=pv+i-1\). With
\(s=u+v+\alpha_i+1\), the associated scalar step-line moment matrix is
\begin{equation}
\label{eq:Jacobi-like-step-line-moment}
\mathscr M_{N,M}
=
\int_0^1x^{u+v+\alpha_i}w_j(x)\,\dd x
=
\frac{1}{s+b_j}
\prod_{h=1}^{q}
\frac{\Gamma(s+a_h)}{\Gamma(s+b_h)}.
\end{equation}

\paragraph{Scope of the parameter assumptions.}
The pairwise inequalities \(a_h\le b_h\) specify the domain in which
the row measures are supplied by the positive beta convolutions above.
The exact classification concerns this domain. The lower-factor lemma
and the entrywise criteria allow the nonresonant column exponents to
occur in any order. On the parameter domain \eqref{eq:Jacobi-exact-domain},
the exact classification likewise allows every column order for which
the moment matrix is ordinarily normal.

The condition \(a_1>-1\) is a normalization of the separate row
weights. Indeed, for any real \(c\), replacing
\((\boldsymbol a,\boldsymbol b,\boldsymbol\alpha)\) by
\((\boldsymbol a+c,\boldsymbol b+c,\boldsymbol\alpha-c)\) leaves
every moment in \eqref{eq:Jacobi-like-step-line-moment} unchanged:
all its Gamma arguments and its linear denominator contain only the
sums of a row parameter and a column parameter. Thus it leaves the
recurrence and all its factors unchanged. Choosing \(c>-1-a_1\)
enforces this normalization without changing any pairwise difference
or any mixed integrability condition.

\subsection{Mixed forms and the recurrence matrix}

The scalar ordering of the moments fixes both the degree bounds and
the normalization of the two polynomial vectors. Their biorthogonality
will later give the integral representations of transition probabilities.

The row and column multi-indices generated by the step-line order
have components differing by at
most one, and the cyclic Christoffel shifts preserve this property.
Normality on the algebraic-Chebyshev (AT) subdomain follows from
\cite[Proposition~3.6 and Corollary~3.9]{JacobiLaguerreMixed}.
For \(q\ge2\), take \(a_1<\cdots<a_q\), \(b_1<\cdots<b_q\), \(a_h\le b_h\), \(a_q<b_1+1\), \(\alpha_1<\cdots<\alpha_p<\alpha_1+1\), \(a_1>-1\) and \(\alpha_1+a_1>-1\). Theorem~\ref{thm:Jacobi-like-BTP-region} gives positivity of every leading principal moment minor for these parameters.

More generally, whenever the leading principal moment determinants are nonzero, write \(\mathscr M=\mathcal L\mathcal U\) with \(\mathcal L\) unit lower triangular and \(\mathcal U\) upper triangular. Introduce the two ordered basis vectors
\begin{align*}
\boldsymbol\chi_w
&=
\begin{bNiceMatrix}[margin=5pt]
w_1&\Cdots&w_q&
xw_1&\Cdots&xw_q&\Cdots
\end{bNiceMatrix}^{\mathsf T},
\\
\boldsymbol\chi_\alpha
&=
\begin{bNiceMatrix}[margin=7pt]
x^{\alpha_1}&\Cdots&x^{\alpha_p}&
x^{\alpha_1+1}&\Cdots&x^{\alpha_p+1}&\Cdots
\end{bNiceMatrix}^{\mathsf T}.
\end{align*}
For \(N=qu+j-1\) and \(M=pv+i-1\), with \(j\in\{1,\ldots,q\}\) and
\(i\in\{1,\ldots,p\}\), put
\[
n_{N,r}^{\mathrm B}
=
\begin{cases}
u+1,&1\le r\le j,\\
u,&j<r\le q,
\end{cases}
\qquad
n_{M,\ell}^{\mathrm A}
=
\begin{cases}
v+1,&1\le\ell\le i,\\
v,&i<\ell\le p.
\end{cases}
\]
The component polynomials are
\begin{align}
\label{eq:Jacobi-like-explicit-components}
B_N^{(r)}(x)
&=
\sum_{k=0}^{n_{N,r}^{\mathrm B}-1}
(\mathcal L^{-1})_{N,qk+r-1}x^k,
&&1\le r\le q,
\\
A_M^{(\ell)}(x)
&=
\sum_{k=0}^{n_{M,\ell}^{\mathrm A}-1}
(\mathcal U^{-\mathsf T})_{M,pk+\ell-1}x^k,
&&1\le\ell\le p.
\nonumber
\end{align}
A sum whose upper limit is \(-1\) is understood to be zero.
They are obtained directly from finite truncations of the moment matrix. Let
\(\mathscr M^{[N]}\) denote the leading
\((N+1)\)-square block of the explicit Gamma-quotient matrix
\eqref{eq:Jacobi-like-step-line-moment}, and let
\(\boldsymbol e_{N+1}^{(N+1)}\) be the last coordinate vector in
\(\mathbb R^{N+1}\). In the scalar basis orders
\(\boldsymbol\chi_w,\boldsymbol\chi_\alpha\), the complete coefficient
rows are
\begin{equation}
\label{eq:Jacobi-like-finite-coefficient-formulas}
\boldsymbol b_N
=
\frac{
(\boldsymbol e_{N+1}^{(N+1)})^{\mathsf T}
(\mathscr M^{[N]})^{-1}
}{
(\boldsymbol e_{N+1}^{(N+1)})^{\mathsf T}
(\mathscr M^{[N]})^{-1}\boldsymbol e_{N+1}^{(N+1)}
},
\qquad
\boldsymbol a_M^{\mathsf T}
=
(\mathscr M^{[M]})^{-1}\boldsymbol e_{M+1}^{(M+1)}.
\end{equation}
Splitting these finite vectors into residue classes modulo \(q\) and
\(p\), respectively, gives exactly the component polynomials in
\eqref{eq:Jacobi-like-explicit-components}. Thus every coefficient is,
by Cramer's rule, a quotient of finite determinants whose entries are
given explicitly in \eqref{eq:Jacobi-like-step-line-moment}.

The degree bounds are \(\deg B_N^{(r)}\le n_{N,r}^{\mathrm B}-1\) and
\(\deg A_M^{(\ell)}\le n_{M,\ell}^{\mathrm A}-1\).
If \(N=qu+j-1\), then the \(j\)-th component contains the highest
allowed power and is monic because
\((\mathcal L^{-1})_{N,N}=1\). Likewise, if \(M=pv+i-1\), the
coefficient of the highest allowed power in the \(i\)-th component is
\(\mathcal U_{M,M}^{-1}\). The polynomial vectors are therefore
\[
\boldsymbol B_N
=
\begin{bNiceMatrix}
B_N^{(1)}&\Cdots&B_N^{(q)}
\end{bNiceMatrix},
\qquad
\boldsymbol A_M
=
\begin{bNiceMatrix}
A_M^{(1)}&\Cdots&A_M^{(p)}
\end{bNiceMatrix}.
\]
The corresponding scalar forms are
\(B_N(x)=\sum_{r=1}^{q}B_N^{(r)}(x)w_r(x)\) and
\(A_M(x)=\sum_{\ell=1}^{p}A_M^{(\ell)}(x)x^{\alpha_\ell}\).
Thus \(\mathbf B=\mathcal L^{-1}\boldsymbol\chi_w\) and
\(\mathbf A=\mathcal U^{-\mathsf T}\boldsymbol\chi_\alpha\).
The defining step-line orthogonality is
\begin{align}
\int_0^1B_N(x)x^{k+\alpha_\ell}\,\dd x
&=0,
&&0\le pk+\ell-1<N,
\\
\int_0^1x^kw_r(x)A_M(x)\,\dd x
&=\delta_{qk+r-1,M},
&&0\le qk+r-1\le M.
\nonumber
\end{align}
With these leading-coefficient normalizations, the two sequences are
biorthonormal:
\begin{equation}
\label{eq:Jacobi-like-biorthogonality}
\int_0^1B_N(x)A_M(x)\,\dd x
=\delta_{N,M}.
\end{equation}

\begin{remark}[Explicit special-function forms]
The step-line components also admit terminating generalized
hypergeometric and Kamp\'e de F\'eriet representations.  Those formulas,
including their limiting forms when parameters coalesce, are given in
\cite[Theorem~3.10 and Corollary~3.11]{JacobiLaguerreMixed}.  The finite
determinant formulas
\eqref{eq:Jacobi-like-finite-coefficient-formulas} are used here because
they remain well defined after every exact Gamma cancellation.
\end{remark}
If \((\Lambda_d)_{N,M}=\delta_{M,N+d}\), multiplication by \(x\)
gives the \((p,q)\)-band recurrence matrix
\begin{equation}
\label{eq:Jacobi-like-recurrence}
T
=\mathcal L^{-1}\Lambda_q \mathcal L
=\mathcal U\Lambda_p^{\mathsf T} \mathcal U^{-1}.
\end{equation}
In particular, \(T_{N,N+q}=1\): in the product
\(\mathcal L^{-1}\Lambda_q \mathcal L\), lower triangularity leaves only the term
\((\mathcal L^{-1})_{N,N}\mathcal L_{N+q,N+q}=1\) at that position. This extreme
superdiagonal therefore requires no positivity test.

\subsection{Positive bidiagonal factorizations}

The ordered Jacobi weights prescribe one sequence of bidiagonal factors.
The recurrence may also admit a full positive factorization obtained by
rational Newton interpolation.

Following \cite[Definition~2.20]{BFM4}, a positive bidiagonal
factorization (PBF) has the form \(T=L_1\cdots L_pD U_q\cdots U_1\),
where \(D\) is positive diagonal and the \(L_i\) and \(U_j\) are full
positive lower and upper unitriangular bidiagonal matrices, respectively.
In the cyclic Christoffel normalization used below, the positive diagonal
factor is distributed among the upper factors. The resulting
factorization is called full when none of its active bidiagonal entries vanishes.

A matrix is totally nonnegative if all its minors are nonnegative. A
banded matrix is banded totally positive (BTP) when every nontrivial minor
allowed by its band is strictly positive \cite{BFM4}. For increasing row indices \(i_1<\cdots<i_k\) and column indices \(j_1<\cdots<j_k\), the minor is allowed in bandwidth \((p,q)\) exactly when \(-p\le j_s-i_s\le q\) for every \(s\). A full PBF implies BTP
\cite[Proposition~2.21]{BFM4}. A BTP matrix instead admits Metelmann's
factorization into nonnegative, hence totally nonnegative, bidiagonal
matrices \cite[Theorem~2.16]{BFM4}. Some factors act as the identity on
their first few states; these states form an initial identity block. This factorization
need not be a full PBF and is not identified with the cyclic Christoffel
factorization. A collocation
matrix is strictly totally positive when every minor allowed by its ordered
rows and columns is positive.

For the prescribed cyclic Christoffel factorization, the
general construction in \cite{BFM_Bidiagonal_2026} has the following
consequence.  If the original moment matrix and the \(p+q\) cyclic
Christoffel transforms required by the construction have nonzero leading
minors, then the Jacobi mixed recurrence matrix has the factorization
\eqref{eq:introduction-Jacobi-PBF}; the nontrivial entries of its factors are
adjacent quotients of those leading and shifted minors. Positivity of the
required minors therefore makes the prescribed factorization a PBF. The
prescribed-factor problem below determines when this happens in the
ordered parameter component. Existence of any full PBF is classified
separately in Theorem~\ref{thm:Jacobi-exact-regions}.

Ma\~nas~\cite{ManasMarkov2026} gives the stochastic normalization of a
full PBF from a positive fixed vector \(h\). For the Jacobi recurrence
this construction applies to the prescribed Christoffel factors and to
the Newton factors. The mixed weights and forms then give the transition
probabilities in Section~\ref{sec:Markov-applications}.

\section{Positivity regions and their exact classification}
\label{sec:positivity-regions}

The first two theorems treat the cyclic column order. Section~\ref{subsec:Jacobi-exact-regions} classifies banded total positivity and the existence of a full positive bidiagonal factorization for every labelled column order in the ordinarily normal pairwise domain. Section~\ref{sec:JP-entrywise-positivity} gives tests for strict positivity of the active entries that certify the Markov normalization of Section~\ref{subsec:Jacobi-stochastic-normalization}. For the elementary transitions of Section~\ref{subsec:Jacobi-stochastic-factors}, Section~\ref{subsec:Jacobi-Newton-PBF} constructs positive Newton factors in the cyclic BTP region and Section~\ref{subsec:prescribed-positivity} determines when the prescribed Christoffel factors can be used. Section~\ref{subsec:recurrence-boundedness} treats boundedness of the canonical recurrence before normalization, a distinction illustrated by the example in Section~\ref{subsec:Jacobi-rational-example}.

Two reductions of the Gamma parameters have different roles. The full
reduction in \eqref{eq:Jacobi-like-full-reduction} defines the weights.
For the prescribed factorization criterion, the following initial-block
reduction of the parameter lists is used.
Let \(r\) be the largest integer for
which each of \({b_1,\ldots,b_r}\) occurs in the \(a\)-list. Define the \emph{initial-parameter reduction}
\begin{equation}
\label{eq:Jacobi-like-prefix-reduction}
(\widehat{\boldsymbol a},\widehat{\boldsymbol b})
\coloneq\operatorname{red}_r(\boldsymbol a,\boldsymbol b)
=
\bigl(\boldsymbol a\setminus\{b_1,\ldots,b_r\},
(b_{r+1},\ldots,b_q)\bigr),
\end{equation}
where deletion preserves the inherited order. Denote its \(a\)-list by \({\widehat a_1<\cdots<\widehat a_m}\), where \({m=q-r}\).
The list is empty when \(m=0\).

\begin{theorem}[Banded total positivity in the cyclic Newton region]
\label{thm:Jacobi-like-BTP-region}
Let \(p\ge1\) and \(q\ge2\), with \(-1<a_1<\cdots<a_q\), \(b_1<\cdots<b_q\), and \(a_h\le b_h\) for each \(h\).
Assume \(\alpha_1<\cdots<\alpha_p<\alpha_1+1\) and \(\alpha_1+a_1>-1\).
If \(a_q<b_1+1\), every leading principal minor of the Jacobi moment
matrix \(\mathscr M\) is positive and the associated recurrence matrix
\(T\) is banded totally positive.
\end{theorem}

\begin{proof}
In the Newton representation \(\mathscr M=\mathcal C\mathcal G\)
of \eqref{eq:Jacobi-like-collocation-factorization}, the connection
matrix \(\mathcal C\) is block diagonal with lower triangular blocks
and positive diagonal by \eqref{eq:Jacobi-like-C-positive-diagonal}.
The collocation matrix \(\mathcal G\) is strictly totally positive by
Lemma~\ref{lem:Jacobi-like-cyclic-Newton}. On a leading block the
determinant of \(\mathscr M\) is therefore the product of two positive
leading determinants. This gives the Gauss--Borel factorization defining \(T\).

Identities \eqref{eq:Jacobi-like-upper-initial-minor} and
\eqref{eq:Jacobi-like-lower-initial-minor} express the nontrivial initial
minors of \(T\) as quotients of moment minors with positive denominators.
In each numerator the selected rows form a prefix of each block they meet.
Triangularity then leaves just one term in the Cauchy--Binet expansion,
a product of positive diagonal entries of \(\mathcal C\) and a positive
minor of \(\mathcal G\). The initial-minor criterion
\cite[Theorem~2.15]{BFM4} gives banded total positivity.
\end{proof}

\begin{theorem}[Positivity of the prescribed cyclic Christoffel factorization]
\label{thm:Jacobi-like-PBF-region}
Let \(p\ge1\) and \(q\ge1\), with \(-1<a_1<\cdots<a_q\), \(b_1<\cdots<b_q\), and \(a_h\le b_h\) for each \(h\).
Assume \(\alpha_1<\cdots<\alpha_p<\alpha_1+1\) and \(\alpha_1+a_1>-1\).
The prescribed cyclic Christoffel chain exists and gives a full PBF
if and only if \(a_q<b_1+1\) and the finite Newton connection matrix \(C\)
in \eqref{eq:Jacobi-like-F-G-connection} is totally nonnegative.
Equivalently, the parameter conditions are
\begin{equation}
\label{eq:Jacobi-like-PBF-region}
a_q<b_1+1,\qquad
\widehat a_{m-1}<b_{r+1}\quad\hbox{when }m\ge2.
\end{equation}
In this region all the shifted moment matrices in the chain admit
Gauss--Borel factorizations, and
\begin{equation}
\label{eq:Jacobi-like-PBF}
T=L_1\cdots L_p U_q\cdots U_1,
\end{equation}
where the \(L_i\) are unit lower bidiagonal and the \(U_j\) are upper
bidiagonal with unit superdiagonal.
\end{theorem}

\begin{proof}
For \(q=1\), one has \(C=[1]\) and \(a_1\le b_1<b_1+1\).
The shifted-pivot formulas in the proof of
Corollary~\ref{cor:Jacobi-q1-negative-gamma} give positive lower factors.
The single prescribed upper factor equals the positive Newton factor
because the row connection is the identity. This proves the assertion for one row.

For \(q\ge2\), assume \eqref{eq:Jacobi-like-PBF-region}. The connection block \(C\)
is totally nonnegative by Proposition~\ref{prop:Jacobi-like-C-classification},
including when Gamma parameters coincide. In the Cauchy--Binet expansion
of \(\det\mathscr M[I,J]\) through \(\mathcal C\mathcal G\), every term
is nonnegative. The term with intermediate set \(I\) is positive because
\(\mathcal C[I,I]\) has positive diagonal and \(\det\mathcal G[I,J]>0\)
by Lemma~\ref{lem:Jacobi-like-cyclic-Newton}. In particular the upper
shifted leading minors are positive. Each cyclic shift of the column
exponents preserves their increasing order, their span less than one,
and integrability. The same argument gives positive leading minors for
every lower shift. All required Gauss--Borel factorizations thus exist.
The upper diagonal entries are the positive cross-ratios in
\eqref{eq:Jacobi-like-upper-factor-minor-cross-ratio}. For the lower
subdiagonals, the cyclic column order makes every affine difference
in \eqref{eq:Jacobi-like-entrywise-lower-sign} positive.
The Christoffel construction \cite{BFM_Bidiagonal_2026} now gives
\eqref{eq:Jacobi-like-PBF} with all active entries positive.

Conversely, suppose the prescribed chain gives a full PBF. Its
construction includes the ordinary moment factorization, and its
positive factors make \(T\) banded totally positive
\cite[Proposition~2.21]{BFM4}. The necessity of the row
inequality in Theorem~\ref{thm:Jacobi-exact-regions} gives \(a_q<b_1+1\).
The Newton factors of Theorem~\ref{thm:Jacobi-Newton-PBF} and the
prescribed upper factors then give two positive factorizations of the
same normalized block.
Proposition~\ref{prop:prescribed-transition} shows that the change-of-basis matrix relating the two factorizations is totally nonnegative. By \eqref{eq:prescribed-transition-C} this
matrix is a positive diagonal rescaling of \(C^{\mathsf T}\), so \(C\)
is totally nonnegative. Proposition~\ref{prop:Jacobi-like-C-classification}
then gives \(\widehat a_{m-1}<b_{r+1}\) when \(m\ge2\).
\end{proof}

When \(q\ge2\) and the two Gamma parameter lists are disjoint, the second inequality in
\eqref{eq:Jacobi-like-PBF-region} reduces to \(a_{q-1}<b_1\).
The next two subsections derive the moment-minor identities, the
Metelmann factors, and the signs of the Christoffel entries.
Subsection~\ref{subsec:Jacobi-Newton-PBF} constructs the upper factors from the rational Newton basis and evaluates the inverse-minor limits. Subsection~\ref{subsec:Jacobi-exact-regions}
then determines the exact BTP and PBF domains for every labelled column
order. The remaining subsections treat entrywise positivity, the
prescribed-chain criterion, and boundedness of \(T\).

\subsection{Rational Newton determinants and banded total positivity}

In each block of the rational Newton basis, consecutive functions differ
by a quotient of two linear factors. A triangular change of basis transfers
the positivity of the resulting ordered determinants to the principal and
initial Jacobi minors needed for banded total positivity.

Put
\begin{equation}
R(s)=\prod_{h=1}^{q}\frac{\Gamma(s+a_h)}{\Gamma(s+b_h)}
=\frac{\prod_{a\in\boldsymbol a^\circ}\Gamma(s+a)}
{\prod_{b\in\boldsymbol b^\circ}\Gamma(s+b)},
\qquad
F_{d,j}(z)=\frac{R(z+d)}{z+d+b_j}.
\end{equation}
Put
\({\delta \coloneq \sum_{h=1}^{q}(b_h-a_h)}\).
The moment entries satisfy
\({\mathscr M_{qu+j-1,M} =F_{u,j}(\zeta_M)}\).
Thus the moment matrix \eqref{eq:Jacobi-like-step-line-moment} is the
collocation matrix, denoted below by
\(\mathcal F=\mathscr M\), of the ordered functions
\({F_{0,1},\ldots,F_{0,q},F_{1,1},\ldots,F_{1,q},\ldots}\)
at the increasing nodes
\begin{equation}
\label{eq:Jacobi-like-nodes}
\zeta_{pv+i}=v+\alpha_{i+1}+1,
\qquad v\ge0,\quad 0\le i<p.
\end{equation}
For \(N\ge1\) and \(0\le s\le q\), set
\begin{equation}
\label{eq:Jacobi-like-shifted-leading-minor-definition}
D_N^{(s)}
\coloneq
\det\mathcal F[
\{s,s+1,\ldots,s+N-1\},
\{0,1,\ldots,N-1\}],
\qquad D_0^{(s)}\coloneq1.
\end{equation}
These are exactly the leading minors of the successive upper
Christoffel transforms. Their upper bidiagonal factors have the
exact cross-ratios
\begin{equation}
\label{eq:Jacobi-like-upper-factor-minor-cross-ratio}
(U_s)_{N,N}
=
\frac{D_N^{(s-1)}D_{N+1}^{(s)}}
{D_{N+1}^{(s-1)}D_N^{(s)}},
\qquad 1\le s\le q.
\end{equation}
Indeed, write \(\Lambda_s\mathcal F=\mathcal L^{(s)}\mathcal U^{(s)}\).
Whenever the consecutive factorizations exist, the identities
\({U_s=(\mathcal L^{(s)})^{-1}\Lambda_1\mathcal L^{(s-1)} =\mathcal U^{(s)}(\mathcal U^{(s-1)})^{-1}}\)
make \(U_s\) upper bidiagonal with unit superdiagonal. Its diagonal
is the ratio of the pivots
\(\mathcal U^{(s)}_{N,N}=D_{N+1}^{(s)}/D_N^{(s)}\), which proves
the formula. This construction compares successive triangular factorizations as in
\cite{BFM_Bidiagonal_2026}, derived here in the required normalization.
The lower
Christoffel transforms are the cyclic alpha shifts written explicitly in
\eqref{eq:Jacobi-like-left-normalizer}--%
\eqref{eq:Jacobi-like-lower-factor-explicit}.
Put \(b_{q+1}=b_1+1\) and introduce
\begin{equation}
\label{eq:Jacobi-like-G-Newton}
G_{d,k}(z)
\coloneq
F_{d,1}(z)
\prod_{\ell=1}^{k}
\frac{z+d+a_\ell}{z+d+b_{\ell+1}},
\qquad 0\le k\le q.
\end{equation}
The Gamma functional equation gives
\(G_{d,0}=F_{d,1}\) and \(G_{d,q}=F_{d+1,1}\). Thus the functions in
\eqref{eq:Jacobi-like-G-Newton}, read cycle after cycle, form one
rational Newton sequence.

For \(0\le n\le q-1\), partial fractions give the finite change of basis
\begin{equation}
\label{eq:Jacobi-like-F-G-connection}
F_{d,n+1}
=
\sum_{k=0}^{n}c_{n,k}G_{d,k},
\qquad
c_{n,k}
=
(b_{k+1}-a_{k+1})
\frac{\prod_{\ell=1}^{k}(b_{n+1}-b_\ell)}
{\prod_{\ell=1}^{k+1}(b_{n+1}-a_\ell)}.
\end{equation}
At a removable equality the coefficient is its algebraically simplified,
continuous value. This convention is applied entrywise before any minor is
formed.
The same lower triangular matrix
\({C\coloneq[c_{n,k}]_{n,k\in\{0,\ldots,q-1\}}}\)
connects every complete \(q\)-cycle.

\begin{lemma}[Finite rational Newton collocation]
\label{lem:Jacobi-like-finite-Newton}
Take \({x_0<x_1<\cdots<x_M}\) and \({\rho_1,\ldots,\rho_M<x_0}\).
For \(0\le k<M\), set
\[
\psi_k(x)
=
\gamma_k
\frac{\prod_{h=0}^{k-1}(x-x_h)}
{\prod_{h=1}^{k+1}(x-\rho_h)},
\qquad \gamma_k>0.
\]
Then the matrix \({[\psi_k(x_n)]_{n\in\{0,\ldots,M\},\,k\in\{0,\ldots,M-1\}}}\)
is totally nonnegative. Every minor not forced to vanish by its lower
triangular zero pattern is positive.
\end{lemma}

\begin{proof}
Write \(A_{n,k}=\psi_k(x_n)\). The numerator zeros give
\(A_{n,k}=0\) for \(n<k\). For \(1\le r\le M\) and
\(r-1\le n\le M\), let
\({\Delta_{n,r}\coloneq\det A[\{n-r+1,\ldots,n\},\{0,\ldots,r-1\}]}\) and \({\Delta_{n,0}\coloneq1}\).
The exact initial-minor formula is
\begin{equation}
 \Delta_{n,r}=
 \frac{\prod_{k=0}^{r-1}\gamma_k
  \prod_{n-r+1\le i<j\le n}(x_j-x_i)
  \prod_{h=0}^{r-2}\prod_{j=h+2}^{r}(x_h-\rho_j)}
 {\prod_{i=n-r+1}^{n}\prod_{j=1}^{r}(x_i-\rho_j)}
 >0.
\end{equation}
To verify it, put the first \(r\) functions over the common denominator
\(\prod_{j=1}^r(x-\rho_j)\). After removing \(\gamma_k\), their
numerators are
\({P_k(x)=\prod_{h=0}^{k-1}(x-x_h)\prod_{j=k+2}^{r}(x-\rho_j)}\) for \({0\le k<r}\).
Their evaluation at \(x_0,\ldots,x_{r-1}\) is lower triangular.
Dividing its determinant by that Vandermonde determinant shows that
the determinant of their coefficient matrix is
\(\prod_{h=0}^{r-2}\prod_{j=h+2}^{r}(x_h-\rho_j)\).
Evaluation at the desired consecutive nodes proves the formula.

The Neville pivot in row \(n\), column \(k\), and the multiplier
eliminating the entry below it are consequently
\[
 p_{n,k}=\frac{\Delta_{n,k+1}}{\Delta_{n-1,k}}>0
 \quad(n\ge k),\qquad
 m_{n,k}=\frac{p_{n,k}}{p_{n-1,k}}>0\quad(n>k),
\]
where a determinant of order zero is one. These formulas follow by
successive elimination, or by the adjacent-minor determinant identity;
see \cite{GascaPena1993}. Reversing the elimination writes \(A\) as
a product of nonnegative lower bidiagonal matrices and a rectangular
diagonal matrix with positive diagonal.
The strict inequalities in the lemma make every active edge weight in the
associated planar network nonzero. A minor with row indices
\(n_1<\cdots<n_r\) and column indices \(k_1<\cdots<k_r\) is allowed by the
triangular pattern precisely when \(n_i\ge k_i\) for every \(i\); the
staircase paths then give a vertex-disjoint family of positive weight.
The Lindstr\"om--Gessel--Viennot path formula
\cite{Lindstrom1973,GesselViennot1985} therefore makes every such minor
strictly positive. Removable zero--pole equalities are deleted before this
lemma is applied in the cyclic construction.
\end{proof}

\begin{proposition}[The finite connection matrix]
\label{prop:Jacobi-like-C-classification}
Let \(p,q\ge1\), let \(\alpha_1<\cdots<\alpha_p<\alpha_1+1\), and take both row lists strictly
increasing, with \(a_h\le b_h\) for every \(h\in\{1,\ldots,q\}\).
Use the initial-parameter reduction in \eqref{eq:Jacobi-like-prefix-reduction}.
When needed, \(\widehat C\) denotes the \(m\)-square connection matrix
obtained from \eqref{eq:Jacobi-like-F-G-connection} with the two lists
\((\widehat{\boldsymbol a},\widehat{\boldsymbol b})\). This prefix
reduction is distinct from the full Mellin reduction
\eqref{eq:Jacobi-like-full-reduction}: the prefix reduction determines the
finite connection matrix, whereas the full Mellin reduction removes every
common Gamma factor in \(R\).
If \(m\le1\), the connection matrix \(C\) is totally nonnegative. If
\(m\ge2\), then
\({C}\) is totally nonnegative if and only if \({\widehat a_{m-1}<b_{r+1}}\).
\end{proposition}

\begin{proof}
For \(q=1\), \(C=[1]\) and the assertion is immediate; hence assume \(q\ge2\).
First suppose that \(b_1\) does not occur in the \(a\)-list. With
\(x_n=b_{n+1}\), the first \(q-1\) columns of \(C\) can be written as
\[
c_{n,k}
=
(x_k-a_{k+1})
\frac{\prod_{h=0}^{k-1}(x_n-x_h)}
{\prod_{h=0}^{k}(x_n-a_{h+1})},
\qquad 0\le k\le q-2.
\]
Lemma~\ref{lem:Jacobi-like-finite-Newton} applies precisely while every
nonterminal pole \(a_1,\ldots,a_{q-1}\) lies to the left of the first
node \(b_1\). Since the \(a\)'s are ordered, this is
\(a_{q-1}<b_1\). The last column of \(C\) has only one nonzero entry,
on the diagonal, and that entry is positive. Hence \(C\) is totally
nonnegative.

Necessity is also explicit. For \(1\le k\le q-1\),
\begin{equation}
\label{eq:Jacobi-like-C-obstruction}
\det C[\{1,\ldots,k\},\{0,\ldots,k-1\}]
=
\frac{
\prod_{i=1}^{k}(b_1-a_i)
\prod_{2\le i<j\le k+1}(b_j-b_i)
}{
\prod_{i=1}^{k}\prod_{j=i+1}^{k+1}(b_j-a_i)
}.
\end{equation}
If \(a_k\) is the first nonterminal \(a\)-parameter to pass \(b_1\),
all factors on the right are positive except \(b_1-a_k\), so this
minor is negative.

For the cancellation step, suppose that
\(a_s=b_1\), where \(1\le s\le q\), and let \(C^{\mathrm{red}}\) be the
connection matrix for
\({(a_1,\ldots,a_{s-1},a_{s+1},\ldots,a_q)}\) and \({(b_2,\ldots,b_q)}\).
These reduced lists still satisfy the weak pairwise inequalities.
Within a fixed cycle \(d\), move the numerator parameter \(b_1\) from
position \(s\) to position \(1\), successively interchanging it with
\(a_{s-1},a_{s-2},\ldots,a_1\). At the step indexed by
\(K\in\{1,\ldots,s-1\}\), the parameters in the affected quotient are
\({u=a_K}\), \({v=b_1}\) and \({w=b_{K+1}}\), with \({u<v<w}\).
The preceding Newton function is
\({\phi_{K-1}(z) =F_{d,1}(z)\prod_{h=1}^{K-1} \frac{z+d+a_h}{z+d+b_{h+1}}}\).
The next function before and after the interchange is
\({\phi_K(z)=\phi_{K-1}(z)(z+d+u)/(z+d+w)}\) and \({\widetilde\phi_K(z)=\phi_{K-1}(z)(z+d+v)/(z+d+w)}\), respectively.
All later functions contain both numerator factors and are unchanged.
The identity \({\widetilde\phi_K=\theta_K\phi_{K-1}+(1-\theta_K)\phi_K}\), with \({\theta_K=(b_1-a_K)/(b_{K+1}-a_K)\in(0,1)}\),
represents the interchange by a lower bidiagonal matrix \(E_K\), equal
to the identity except that its row \(K\) has entries
\((E_K)_{K,K-1}=\theta_K\) and
\((E_K)_{K,K}=1-\theta_K\). The interchanges are performed in the order
\(K=s-1,s-2,\ldots,1\), so their product is
\(E=E_1E_2\cdots E_{s-1}\). This product is lower bidiagonal, with
\({E_{K,K-1}=\theta_K}\) and \({E_{K,K}=1-\theta_K}\) for \({1\le K<s}\),
and its other diagonal entries are one. If
\(\boldsymbol G_d=(G_{d,0},\ldots,G_{d,q-1})^{\mathsf T}\), the final
reordered vector is \(\widetilde{\boldsymbol G}_d=E\boldsymbol G_d\).

Once \(b_1\) is the first numerator parameter,
\(\widetilde G_{d,1}=R(z+d)/(z+d+b_2)=F_{d,2}\);
the remaining Newton functions
are exactly those for the reduced lists, with their indices increased
by one. The common factor in \(R\) has canceled as well. Uniqueness of
the finite change of basis therefore gives the explicit recursion
\begin{equation}
\label{eq:Jacobi-like-C-prefix-recursion}
C=\operatorname{diag}(1,C^{\mathrm{red}})E.
\end{equation}
It proves that total nonnegativity of \(C^{\mathrm{red}}\) implies that
of \(C\).

For the reverse implication, let \(1\le k\le q-1\), let \(I\) be any
\(k\)-element row set in \(\{0,\ldots,q-2\}\), and define
\({J_k=\{0,\ldots,\min(k,s-1)-1\}\cup\{s,\ldots,k\}}\) and \({\eta_k=\prod_{K=1}^{\min(k,s-1)}\theta_K>0}\),
with reversed intervals empty. In the Cauchy--Binet expansion of
\eqref{eq:Jacobi-like-C-prefix-recursion} on rows \(I+1\) and columns
\(J_k\), column zero of the first factor vanishes on these rows, and the
bidiagonal support of \(E\) then forces the intermediate set
\(\{1,\ldots,k\}\). It follows that
\({\det C[I+1,J_k] =\eta_k\det C^{\mathrm{red}}[I,\{0,\ldots,k-1\}]}\).
Thus every minor of \(C^{\mathrm{red}}\) formed from its first \(k\) columns and any \(k\) rows is nonnegative. These are its left flag minors. Together with its positive diagonal,
this implies total nonnegativity of \(C^{\mathrm{red}}\). For
completeness, this last implication follows from the triangular
initial-minor criterion: multiply \(C^{\mathrm{red}}\) on the left by
the lower Pascal matrix
\({(P_\varepsilon)_{i,j}=\binom{i}{j}\varepsilon^{i-j}}\) for \({i\ge j}\), with \({\varepsilon>0}\).
Every minor of \(P_\varepsilon\) allowed by its triangular pattern is
positive. Cauchy--Binet makes every left flag minor of
\(P_\varepsilon C^{\mathrm{red}}\) positive, since the term using
the first \(k\) intermediate indices is positive. The lower-triangular
initial-minor criterion \cite{GascaPena1993} makes this product totally
nonnegative, and letting \(\varepsilon\downarrow0\) proves the claim.

Consequently, \({C}\) is totally nonnegative if and only if \({C^{\mathrm{red}}}\) is totally nonnegative.
Apply this step first to \(b_1\), then to \(b_2\) in the reduced lists,
and continue through \(b_r\). Induction leaves exactly
\(\widehat C\) from \eqref{eq:Jacobi-like-prefix-reduction}. If
\(m\le1\), that remaining matrix is empty or \([1]\). If \(m\ge2\),
maximality of \(r\) says that \(b_{r+1}\) is absent from the remaining
\(a\)-list. The no-leading-cancellation argument above, applied to
these lists, gives precisely
\(\widehat a_{m-1}<b_{r+1}\), including necessity through
\eqref{eq:Jacobi-like-C-obstruction}.

\end{proof}

\begin{lemma}[Cyclic rational Newton collocation]
\label{lem:Jacobi-like-cyclic-Newton}
Let \(p,q\ge1\). Assume
\({a_1<\cdots<a_q}\), \({b_1<\cdots<b_q}\), \({a_h\le b_h}\) and \({a_q<b_1+1}\).
Let the column parameters satisfy the integrability conditions
\(\alpha_i+a_h>-1\) and the nonresonance conditions
\(\alpha_i-\alpha_j\notin\mathbb Z\) for \(i\ne j\), but impose no labelled
order on them. Let
\(\Phi_0,\Phi_1,\ldots\) be the sequence obtained by reading
\eqref{eq:Jacobi-like-G-Newton} cycle by cycle, with every removable common factor canceled within
the expression for each function, without deleting function indices. Then, for every increasing finite
list \(x_0<\cdots<x_M\) chosen from the labelled node set
\eqref{eq:Jacobi-like-nodes}, the collocation matrix
\({[\Phi_n(x_k)]_{n,k\in\{0,\ldots,M\}}}\)
is strictly totally positive. Moreover, if the last node is replaced by
a variable \(z\) and then \(z\to+\infty\), every minor containing that
column has a strictly positive limit after that column is multiplied by
\(z^{\delta+1}\).
\end{lemma}

\begin{proof}
No order of the labelled \(\alpha_i\) is used: the nodes are first put in
increasing order, nonresonance makes them distinct, and integrability puts
them to the right of every Newton pole. The weak inequalities \(a_h\le b_h\) are allowed throughout the argument;
common factors in the expressions for the functions are canceled
algebraically.
The common factor \(\Phi_0(x_k)\) is positive and may be divided out of
column \(k\). Number the successive rational quotients by
\({\Phi_m(z)/\Phi_{m-1}(z)=(z+A_m)/(z+B_m)}\) for \({m\ge1}\).
More explicitly, for \(d\ge0\) and \(1\le\ell\le q\),
\({A_{qd+\ell}=d+a_\ell}\) and \({B_{qd+\ell}=d+b_{\ell+1}}\), with \({b_{q+1}=b_1+1}\).
The assumptions imply the following inequalities between the zero and pole parameters
\begin{equation}
\label{eq:Jacobi-like-Newton-prefix-separation}
A_u<B_v,
\qquad 1\le u\le v.
\end{equation}
Indeed, suppose first that \(u\) and \(v=qd+\ell\) belong to the same
cycle. If \(\ell<q\), then
\({A_u\le d+a_\ell\le d+b_\ell<d+b_{\ell+1}=B_v}\);
if \(\ell=q\), then \(A_u\le d+a_q<d+b_1+1=B_v\).
If the quotient indexed by \(u\) belongs to an earlier cycle than the
quotient indexed by \(v\), then
\({A_u\le d_v-1+a_q<d_v+b_1\le B_v}\),
where \(d_v\) is the cycle number of \(v\). Integrability places all
evaluation nodes to the right of the poles.

The minors needed for strict total positivity can now be computed. Fix
\(n\ge0\), \(r\ge0\), and \(y_0<\cdots<y_r\). Factoring
\(\Phi_n(y_k)\) from column \(k\) and putting the remaining rational
functions over their common denominator gives
\begin{equation}
\label{eq:Jacobi-like-cyclic-Newton-solid-minor}
\det\!\left[\Phi_{n+i}(y_k)\right]_{i,k=0}^{r}
=
\left(\prod_{k=0}^{r}\Phi_n(y_k)\right)
\frac{
\prod_{0\le u<v\le r}(y_v-y_u)
\prod_{1\le j\le i\le r}(B_{n+i}-A_{n+j})}
{
\prod_{k=0}^{r}\prod_{i=1}^{r}(y_k+B_{n+i})}.
\end{equation}
After the common denominator is removed, row \(i\)
is the evaluation of the monic polynomial
\({P_i(y) = \prod_{h=1}^{i}(y+A_{n+h}) \prod_{h=i+1}^{r}(y+B_{n+h})}\).
Treat the \(A_{n+j}\) and \(B_{n+i}\) first as independent parameters.
When \(B_{n+1},\ldots,B_{n+r}\) are pairwise distinct, evaluation at
the \(r\) points \(-B_{n+1},\ldots,-B_{n+r}\), together with the
leading coefficient, determines every polynomial of degree at most \(r\).
Since \(P_i(-B_{n+j})=0\) for \(i<j\), this evaluation is triangular
after placing the leading-coefficient column first. Dividing its
determinant by that of the same evaluation on \(1,y,\ldots,y^r\) gives
\[
\det\!\left[\operatorname{coeff}_{y^h}P_i\right]_{i,h\in\{0,\ldots,r\}}
=
\prod_{1\le j\le i\le r}(B_{n+i}-A_{n+j}).
\]
Both sides of this coefficient identity are polynomials in the parameters.
Their equality on the open set of pairwise distinct \(B_{n+i}\) therefore
extends to coincident Newton poles, including those caused by the cyclic
parameter relations. Multiplication by the Vandermonde evaluation
matrix at \(y_0,\ldots,y_r\) proves
\eqref{eq:Jacobi-like-cyclic-Newton-solid-minor}.
This determinant identity is algebraic and therefore remains valid, with
its displayed signs, whenever its factors are nonzero. The inequalities \(A_u<B_v\) for \(u\le v\) give the sign of the determinant.

Every factor on the right-hand side of
\eqref{eq:Jacobi-like-cyclic-Newton-solid-minor} is positive by
\eqref{eq:Jacobi-like-Newton-prefix-separation}. Hence every minor with
consecutive function indices is positive. In particular, all initial
row and initial column minors of each finite square collocation matrix
are positive. The Gasca--Pe\~na initial-minor criterion for strict total
positivity \cite{GascaPena1993} now shows that the whole
collocation matrix is
strictly totally positive.

No limiting argument is needed for exact Gamma cancellations. The
prefix inequalities \eqref{eq:Jacobi-like-Newton-prefix-separation}
remain strict when \(a_h=b_h\), and the solid-minor identity is an
algebraic identity for the same functions after common factors have
been simplified. All its displayed positive factors retain their signs.

Finally, the Gamma quotient in \(F_{0,1}\) and every finite rational
quotient in the Newton sequence satisfy
\({\lim_{z\to+\infty} z^{\delta+1}\Phi_k(z)=1}\).
For \(r\ge1\) and \(y_0<\cdots<y_{r-1}\), multiply the last column in
\eqref{eq:Jacobi-like-cyclic-Newton-solid-minor} by
\(z^{\delta+1}\), set \(y_r=z\), and let
\(z\to+\infty\). The limit is
\[
\left(\prod_{k=0}^{r-1}\Phi_n(y_k)\right)
\frac{
\prod_{0\le u<v\le r-1}(y_v-y_u)
\prod_{1\le j\le i\le r}(B_{n+i}-A_{n+j})}
{
\prod_{k=0}^{r-1}\prod_{i=1}^{r}(y_k+B_{n+i})}
>0.
\]
Thus all initial row and column minors of the limiting matrix are
strictly positive. A second application of the Gasca--Pe\~na criterion
shows that every minor containing the scaled column at infinity has a
strictly positive limit. The case of a one-by-one minor follows directly from
the limit of \(z^{\delta+1}\Phi_k(z)\). This proves the final
assertion.
\end{proof}

Let \(\mathcal G\) be the collocation matrix of the cyclic Newton sequence
in \eqref{eq:Jacobi-like-G-Newton}, evaluated at the nodes
\eqref{eq:Jacobi-like-nodes}, and put
\(\mathcal C=\operatorname{diag}(C,C,\ldots)\).  The blockwise connection
formula \eqref{eq:Jacobi-like-F-G-connection} is the matrix identity
\begin{equation}
\label{eq:Jacobi-like-collocation-factorization}
\mathcal F=\mathcal C\mathcal G.
\end{equation}

\noindent\emph{Evaluation of the moment and recurrence minors.}
First note that, after every removable equality in
\eqref{eq:Jacobi-like-F-G-connection} has been simplified,
\begin{equation}
\label{eq:Jacobi-like-C-positive-diagonal}
c_{n,n}
=
\prod_{\ell=1}^{n}
\frac{b_{n+1}-b_\ell}{b_{n+1}-a_\ell}
>0,
\qquad 0\le n<q,
\end{equation}
where the empty product equals one.  Thus every leading principal minor of
the lower triangular matrix \(C\) is positive; no total-nonnegativity
assumption on \(C\) is being made.

Put
\({\mathfrak D_N\coloneq\det\mathscr M[\{0,\ldots,N-1\},\{0,\ldots,N-1\}]}\) and \({\mathfrak D_0\coloneq1}\).
In the Cauchy--Binet expansion of this determinant through
\eqref{eq:Jacobi-like-collocation-factorization}, lower triangularity of
\(\mathcal C\) forces the intermediate index set to be
\(\{0,\ldots,N-1\}\). Hence
\[
\mathfrak D_N
=
\det\mathcal C[
\{0,\ldots,N-1\},\{0,\ldots,N-1\}]
\det\mathcal G[
\{0,\ldots,N-1\},\{0,\ldots,N-1\}]>0,
\]
by \eqref{eq:Jacobi-like-C-positive-diagonal} and
Lemma~\ref{lem:Jacobi-like-cyclic-Newton}.  This proves existence of the
Gauss--Borel factorization.

It remains to check the initial minors of \(T\).  Triangularity in
\(\mathscr M=\mathcal L\mathcal U\), together with
\(T=\mathcal L^{-1}\Lambda_q \mathcal L=\mathcal U\Lambda_p^{\mathsf T} \mathcal U^{-1}\), gives the exact
identities, for \(N\ge1\) and \(0\le s\le q\),
\begin{equation}
\label{eq:Jacobi-like-upper-initial-minor}
\det T[
\{0,\ldots,N-1\},\{s,\ldots,s+N-1\}]
=
\frac{
\det\mathscr M[
R^+_{s,N},\{0,\ldots,s+N-1\}]
}{\mathfrak D_{s+N}},
\end{equation}
where
\({R^+_{s,N} = \{0,\ldots,s-1\}\cup\{q,\ldots,q+N-1\}}\),
and, for \(0\le r\le p\),
\begin{equation}
\label{eq:Jacobi-like-lower-initial-minor}
\det T[
\{r,\ldots,r+N-1\},\{0,\ldots,N-1\}]
=
\frac{
\det\mathscr M[
\{0,\ldots,r+N-1\},S^-_{r,N}]
}{\mathfrak D_r\mathfrak D_N},
\end{equation}
where
\({S^-_{r,N} = \{0,\ldots,r-1\}\cup\{p,\ldots,p+N-1\}}\).
Empty intervals are omitted. Here is a direct finite-block proof of both
identities. Write \(I_t=\{0,\ldots,t-1\}\). The first \(N\) rows of
\(\mathcal L^{-1}\) are supported in \(I_N\), and their leading square block has
determinant one. Consequently,
\({\det T[I_N,s+I_N]=\det \mathcal L[q+I_N,s+I_N]}\).
The upper-right block of
\(\mathcal L[R^+_{s,N},I_{s+N}]\), with the first \(s\) rows and the last \(N\)
columns, is zero; its upper-left block is unit lower triangular. Hence
\({\det \mathcal L[R^+_{s,N},I_{s+N}] =\det \mathcal L[q+I_N,s+I_N]}\).
Upper triangularity of \(\mathcal U\) also gives the finite product
\({\mathscr M[R^+_{s,N},I_{s+N}] =\mathcal L[R^+_{s,N},I_{s+N}] \mathcal U[I_{s+N},I_{s+N}]}\).
Since \(\det \mathcal U[I_t,I_t]=\mathfrak D_t\), these equalities prove
\eqref{eq:Jacobi-like-upper-initial-minor}.

The first \(N\) columns of \(\mathcal U^{-1}\) vanish off \(I_N\), so
\({\det T[r+I_N,I_N] =\frac{\det \mathcal U[r+I_N,p+I_N]}{\mathfrak D_N}}\).
The lower-left block of \(\mathcal U[I_{r+N},S^-_{r,N}]\), with the last \(N\)
rows and the first \(r\) columns, is zero. Therefore
\({\det \mathcal U[I_{r+N},S^-_{r,N}] =\mathfrak D_r\det \mathcal U[r+I_N,p+I_N]}\).
Finally, lower triangularity and the unit diagonal of \(\mathcal L\) imply
\({\det\mathscr M[I_{r+N},S^-_{r,N}] =\det \mathcal U[I_{r+N},S^-_{r,N}]}\),
which proves \eqref{eq:Jacobi-like-lower-initial-minor}.

The row set \(R^+_{s,N}\) meets every \(q\)-block of \(\mathcal C\) in an
initial interval: a prefix in the first and last blocks and complete blocks
in between.  Consequently, in Cauchy--Binet, block diagonality of
\(\mathcal C\), together with lower triangularity of each block, forces the
unique intermediate set \(R^+_{s,N}\). Therefore the numerator
in \eqref{eq:Jacobi-like-upper-initial-minor} equals
\({\det\mathcal C[R^+_{s,N},R^+_{s,N}] \det\mathcal G[ R^+_{s,N},\{0,\ldots,s+N-1\}]}\),
which is positive: the first determinant is a product of leading principal
minors of \(C\), and the second is a minor of the strictly totally positive
Newton collocation matrix.  In
\eqref{eq:Jacobi-like-lower-initial-minor}, the rows form one global prefix,
so the unique intermediate set is \(\{0,\ldots,r+N-1\}\).  Its numerator is
\({\det\mathcal C[ \{0,\ldots,r+N-1\},\{0,\ldots,r+N-1\}] \det\mathcal G[ \{0,\ldots,r+N-1\},S^-_{r,N}]}\),
and is positive for the same reason.  All denominators in
\eqref{eq:Jacobi-like-upper-initial-minor} and
\eqref{eq:Jacobi-like-lower-initial-minor} are positive.  The initial-minor
criterion \cite[Theorem~2.15]{BFM4} now proves that \(T\) is banded totally
positive.

\begin{corollary}[Metelmann factors in Jacobi mixed parameters]
\label{cor:Jacobi-like-Metelmann-factors}
Let \(p\ge1\) and \(q\ge2\), with \(-1<a_1<\cdots<a_q\), \(b_1<\cdots<b_q\), and \(a_h\le b_h\) for each \(h\).
Assume \(\alpha_1<\cdots<\alpha_p<\alpha_1+1\), \(\alpha_1+a_1>-1\), and \(a_q<b_1+1\).
Let \(E_N\coloneq\{0,\ldots,N-1\}\) for \(N\ge1\), with \(E_0\coloneq\varnothing\).
Put \(\mathcal I^-_{r,N}\coloneq\det T[E_N+r,E_N]\) for \(0\le r\le p\) and
\(\mathcal I^+_{s,N}\coloneq\det T[E_N,E_N+s]\) for \(0\le s\le q\), with each empty determinant equal to one.
Then \(T\) has the semi-infinite Metelmann factorization
\begin{equation}
\label{eq:Jacobi-like-Metelmann-factorization}
T
=
\mathsf L^{\mathrm M}_1\cdots\mathsf L^{\mathrm M}_p
\mathsf D^{\mathrm M}
\mathsf U^{\mathrm M}_q\cdots\mathsf U^{\mathrm M}_1,
\end{equation}
where
\({\mathsf L^{\mathrm M}_i=I_{p-i}\oplus L_i^{\mathrm M}}\) and \({\mathsf U^{\mathrm M}_j=I_{q-j}\oplus U_j^{\mathrm M}}\).
The tails \(L_i^{\mathrm M}\) and \(U_j^{\mathrm M}\) are positive
unitriangular bidiagonal matrices, while the factors with superscript
\(\mathrm M\) are totally nonnegative and have structural zeros in their
initial identity blocks. More precisely, for \(1\le r\le p\),
\(1\le s\le q\), and \(N\ge0\),
\begin{align}
\bigl(\mathsf L^{\mathrm M}_{p-r+1}\bigr)_{N+r,N+r-1}
&=
\frac{
\mathcal I^-_{r,N+1}\mathcal I^-_{r-1,N}
}{
\mathcal I^-_{r,N}\mathcal I^-_{r-1,N+1}
},\label{eq:Jacobi-like-Metelmann-lower-parameters}\\*
\bigl(\mathsf U^{\mathrm M}_{q-s+1}\bigr)_{N+s-1,N+s}
&=
\frac{
\mathcal I^+_{s,N+1}\mathcal I^+_{s-1,N}
}{
\mathcal I^+_{s,N}\mathcal I^+_{s-1,N+1}
},\notag\\*
\bigl(\mathsf D^{\mathrm M}\bigr)_{N,N}
&=
\frac{\mathcal I^-_{0,N+1}}{\mathcal I^-_{0,N}}
=
\frac{\mathcal I^+_{0,N+1}}{\mathcal I^+_{0,N}}.\label{eq:Jacobi-like-Metelmann-diagonal-parameters}
\end{align}
Put
\({\mathcal X^+_{s,N}\coloneq\det\mathscr M[R^+_{s,N},E_{s+N}]}\) and
\({\mathcal X^-_{r,N}\coloneq\det\mathscr M[E_{r+N},S^-_{r,N}]}\).
Then \eqref{eq:Jacobi-like-upper-initial-minor} and
\eqref{eq:Jacobi-like-lower-initial-minor} give
\begin{align*}
\bigl(\mathsf L^{\mathrm M}_{p-r+1}\bigr)_{N+r,N+r-1}
&=
\frac{\mathcal X^-_{r,N+1}\mathcal X^-_{r-1,N}}
{\mathcal X^-_{r,N}\mathcal X^-_{r-1,N+1}},\\*
\bigl(\mathsf U^{\mathrm M}_{q-s+1}\bigr)_{N+s-1,N+s}
&=
\frac{\mathcal X^+_{s,N+1}\mathcal X^+_{s-1,N}}
{\mathcal X^+_{s,N}\mathcal X^+_{s-1,N+1}}
\frac{\mathfrak D_{s+N}^{2}}
{\mathfrak D_{s+N-1}\mathfrak D_{s+N+1}},\\*
\bigl(\mathsf D^{\mathrm M}\bigr)_{N,N}
&=
\frac{\mathcal X^-_{0,N+1}\mathfrak D_N}
{\mathcal X^-_{0,N}\mathfrak D_{N+1}}.
\end{align*}
The moment formula \eqref{eq:Jacobi-like-step-line-moment} therefore
expresses every entry of
\eqref{eq:Jacobi-like-Metelmann-factorization} as a finite determinant of
explicit functions of
\(\boldsymbol\alpha,\boldsymbol a,\boldsymbol b\).
\end{corollary}

\begin{proof}
Apply Metelmann's finite-dimensional characterization
\cite[Theorem~2.16]{BFM4} to every leading truncation of \(T\). The
Neville pivots are ratios of contiguous initial minors, and the
corresponding elimination multipliers are ratios of consecutive pivots.
See also \cite{GascaPena1993}.
This gives exactly
\eqref{eq:Jacobi-like-Metelmann-lower-parameters}--%
\eqref{eq:Jacobi-like-Metelmann-diagonal-parameters}.
For every fixed entry these formulas are independent of the truncation size
once the indicated rows and columns are contained, so the factors are
compatible as the truncation grows. Their
coefficientwise limit gives
\eqref{eq:Jacobi-like-Metelmann-factorization}. Positivity follows from
Theorem~\ref{thm:Jacobi-like-BTP-region}.
\end{proof}

\begin{remark}[Metelmann factors versus the prescribed Christoffel factors]
Let \(p\ge1\) and \(q\ge2\), with \(-1<a_1<\cdots<a_q\), \(b_1<\cdots<b_q\), and \(a_h\le b_h\) for each \(h\).
Assume \(\alpha_1<\cdots<\alpha_p<\alpha_1+1\), \(\alpha_1+a_1>-1\), and \(a_q<b_1+1\).
The Metelmann lower multipliers and diagonal entries reduce, through the
solid Newton-minor product
\eqref{eq:Jacobi-like-cyclic-Newton-solid-minor}, to products and quotients
of affine parameter differences after the removable Gamma factors have
been canceled. The intermediate upper multipliers are equally explicit,
but in general retain quotients of rational Newton minors with
nonconsecutive indices.

The factorization \eqref{eq:Jacobi-like-Metelmann-factorization} is not
identified with the cyclic Christoffel factorization
\eqref{eq:introduction-Jacobi-PBF}. Its initial identity blocks introduce
structural zeros, so it need not be a full PBF in the sense of
\cite[Definition~2.20]{BFM4}. After the initial-parameter reduction
\eqref{eq:Jacobi-like-prefix-reduction}, the prescribed factors are positive
if and only if \(m\le1\) or \(\widehat a_{m-1}<b_{r+1}\) for \(m\ge2\).
The Metelmann factorization also exists when \(m\ge2\) and
\(\widehat a_{m-1}\ge b_{r+1}\). Moreover, Theorem~\ref{thm:Jacobi-Newton-PBF}
constructs a full PBF using positive Newton upper factors. Thus failure
of the prescribed chain does not obstruct full PBF existence in this
cyclic BTP region.
\end{remark}

\subsection{Positivity of the prescribed Christoffel factors}

The finite connection-matrix criterion controls the shifted minors for the
upper Christoffel factors. Formulas for the lower factors complete the sign
calculation in Theorem~\ref{thm:Jacobi-like-PBF-region} and also apply to
unordered column exponents in the entrywise tests.

Fix \(p\ge1\), \(q\ge2\), assume
\begin{equation}
 \label{eq:Jacobi-like-entrywise-row-order}
 a_1<\cdots<a_q,\qquad
 b_1<\cdots<b_q,\qquad
 a_h\le b_h,
\end{equation}
\(a_1>-1\), \(\alpha_i+a_h>-1\) for every \(i,h\), and
\begin{equation}
 \label{eq:Jacobi-like-entrywise-alpha-nonresonance}
 \alpha_i-\alpha_j\notin\mathbb Z\quad(i\ne j).
\end{equation}
The next lemma allows the nonresonant column exponents to occur in any
order and to have arbitrary span. Its identities include exact Gamma
cancellations. Extend the labels cyclically by
\(\alpha_{i+p}=\alpha_i+1\).

Put \(\mathcal F^{(q)}=\Lambda_q\mathcal F\). When its
Gauss--Borel factorization exists, write
\(\mathcal F^{(q)}=\mathcal L^{(q)}\mathcal U^{(q)}\), with \(\mathcal L^{(q)}\) unit lower
triangular. When both factorizations exist, define the full upper factor by
\({W\coloneq (\mathcal L^{(q)})^{-1}\Lambda_q \mathcal L =\mathcal U^{(q)}\mathcal U^{-1}}\).
Whenever the intermediate upper Christoffel factors
exist, multiplying the identities for consecutive row shifts gives
\(W=U_q\cdots U_1\); the definition of \({W}\) also applies when an
intermediate factor is singular.

\begin{lemma}[Grouped upper block and lower signs]
\label{lem:Jacobi-like-entrywise-lower-normalizers}
Let \(p\ge1\) and \(q\ge2\). Assume \(a_1<\cdots<a_q\), \(b_1<\cdots<b_q\), and \(a_h\le b_h\) for each \(h\), with \(a_1>-1\) and \(\alpha_i+a_1>-1\) for every \(i\).
Suppose \(\alpha_i-\alpha_j\notin\mathbb Z\) for \(i\ne j\) and
\begin{equation}
 \label{eq:Jacobi-like-entrywise-row-closure}
 a_q<b_1+1.
\end{equation}
Both the ordinary and full-cycle Gauss--Borel factorizations exist.
Every entry of \(W\) at a position \(N\le M\le N+q\) is strictly
positive for every nonresonant labelled order of the \(\alpha_i\).

For \(0\le k\le p\), put
\({\boldsymbol\alpha^{[k]}=(\alpha_{k+1},\ldots,\alpha_p,\alpha_1+1,\ldots,\alpha_k+1)}\).
If
\({N=pu+\ell=qv+j-1}\) with \({0\le\ell<p}\) and \({1\le j\le q}\),
and \(d_{N,i}=u+1\) for \(i\le\ell+1\), \(d_{N,i}=u\) otherwise, the
left normalizer and the \(k\)-th lower entry are
\begin{equation}
\label{eq:Jacobi-like-left-normalizer}
g_N^{[k]}
=-
\frac{
\prod_{\lambda=1}^{q}(a_\lambda-b_j-v)_v
\prod_{h=1}^{j-1}(b_h-b_j)
}{
\prod_{i=1}^{p}
(\alpha_i^{[k]}+b_j+v+1)_{d_{N,i}}
},
\end{equation}
\begin{equation}
\label{eq:Jacobi-like-lower-factor-explicit}
(L_k)_{N+1,N}
=-
\frac{g_{N+1}^{[k-1]}}{g_N^{[k]}}
\frac{
\alpha_{k+\ell+1}-\alpha_k+u
}{
\alpha_{k+\ell+1}+u+1+b_j+v
},
\qquad 1\le k\le p.
\end{equation}
These are rational identities, with no singular denominator on the
stated domain. In
particular,
\begin{equation}
 \label{eq:Jacobi-like-entrywise-lower-sign}
 \operatorname{sgn}(L_k)_{N+1,N}
 =\operatorname{sgn}
 (u+\alpha_{k+\ell+1}-\alpha_k),
 \qquad 1\le k\le p.
\end{equation}
\end{lemma}

\begin{proof}
Let \(D_0\) be the positive periodic diagonal matrix with entries
\({(D_0)_{N,N}=c_{n,n}}\), with \({n=N\bmod q}\),
where positivity follows from
\eqref{eq:Jacobi-like-C-positive-diagonal}.
For each \(s\in\{0,\ldots,q\}\), let
\(\mathcal G^{(s)}=\Lambda_s\mathcal G\), with
\(\Lambda_0=I\), and put
\({E_N^{(s)}=\det\mathcal G[\{s,\ldots,s+N-1\},\{0,\ldots,N-1\}]}\) and \({E_0^{(s)}=1}\).
Let \(\pi_N\) be the permutation that puts the labelled nodes
\(\zeta_0,\ldots,\zeta_{N-1}\) in increasing order, and set
\(\varepsilon_N=\operatorname{sgn}\pi_N\), with \(\varepsilon_0=1\).
Nonresonance makes these nodes distinct. By
Lemma~\ref{lem:Jacobi-like-cyclic-Newton},
\({E_N^{(s)}=\varepsilon_N\widetilde E_N^{(s)}}\) with \({\widetilde E_N^{(s)}>0}\).
The sign \(\varepsilon_N\) is independent of the row shift \(s\), because
the column set is always \(\{0,\ldots,N-1\}\). Thus all the Newton
factorizations
\(\mathcal G^{(s)}=L_{\mathcal G}^{(s)}U_{\mathcal G}^{(s)}\)
exist. Deleting the first row of \(\mathcal G^{(s-1)}\) gives \(\mathcal G^{(s)}\). Let \(V_s\) be the matrix taking the upper triangular factor at step \(s-1\) to the one at step \(s\) by left multiplication. Thus
\[
V_s
=(L_{\mathcal G}^{(s)})^{-1}\Lambda_1
 L_{\mathcal G}^{(s-1)}
=U_{\mathcal G}^{(s)}(U_{\mathcal G}^{(s-1)})^{-1},
\qquad 1\le s\le q.
\]
The first expression has no entries above its first superdiagonal,
and that superdiagonal consists of ones;
the second is upper triangular. Hence \(V_s\) is upper bidiagonal,
and the ratios of its Gauss--Borel pivots give
\[
(V_s)_{N,N}
=\frac{E_N^{(s-1)}E_{N+1}^{(s)}}
 {E_{N+1}^{(s-1)}E_N^{(s)}}
=\frac{\varepsilon_N\varepsilon_{N+1}}
 {\varepsilon_{N+1}\varepsilon_N}
\frac{\widetilde E_N^{(s-1)}\widetilde E_{N+1}^{(s)}}
 {\widetilde E_{N+1}^{(s-1)}\widetilde E_N^{(s)}}>0.
\]
The permutation signs cancel. The product
\({W^{\mathcal G}=V_q\cdots V_1 =(L_{\mathcal G}^{(q)})^{-1}\Lambda_qL_{\mathcal G}^{(0)}}\)
has strictly positive entries at every position \(N\le M\le N+q\):
each such position admits a path through the \(q\) positive bidiagonal
factors.

The block-periodic connection matrix satisfies
\(\Lambda_q\mathcal C=\mathcal C\Lambda_q\). Therefore
\(\mathcal F=\mathcal C\mathcal G\) and
\(\mathcal F^{(q)}=\mathcal C\mathcal G^{(q)}\). Uniqueness of the
Gauss--Borel factorization, with
\(\mathcal F^{(s)}\coloneq\Lambda_s\mathcal F\),
\(\mathcal L^{(0)}\coloneq \mathcal L\), and \(\mathcal U^{(0)}\coloneq \mathcal U\), gives for
\(s\in\{0,q\}\),
\({\mathcal L^{(s)}=\mathcal C L_{\mathcal G}^{(s)}D_0^{-1}}\) and \({\mathcal U^{(s)}=D_0 U_{\mathcal G}^{(s)}}\).
In particular these two factorizations exist, and
\({W=D_0W^{\mathcal G}D_0^{-1}}\).
Its active entries are strictly positive. This argument requires no
existence assertion for the intermediate shifted matrices
\(\mathcal F^{(s)}\), \(0<s<q\).

For the lower factors, let
\(\mathscr M^{[k]}=\mathscr M[:,\{k,k+1,\ldots\}]
=\mathcal L^{[k]}\mathcal U^{[k]}\), with unit lower
\(\mathcal L^{[k]}\). Its columns are evaluated at
\(\zeta_k,\zeta_{k+1},\ldots\), where
\(\zeta_{pv+i-1}=v+\alpha_i+1\). All these factorizations exist:
the solid-minor formula has nonzero Vandermonde factors and strictly
positive remaining factors. Deleting the first column gives
\({L_k=(\mathcal L^{[k-1]})^{-1}\mathcal L^{[k]} =\mathcal U^{[k-1]}\Lambda_1^{\mathsf T} (\mathcal U^{[k]})^{-1}}\).
The first expression is unit lower triangular; the second has at most
one subdiagonal. Hence this is a unit lower bidiagonal factor, and
its subdiagonal is the ratio of two pivots:
\begin{equation}
 (L_k)_{N+1,N}=\frac{\varpi_{N+1}^{[k-1]}}{\varpi_N^{[k]}},
 \qquad \varpi_N^{[k]}=(\mathcal U^{[k]})_{N,N}.
\end{equation}
For \(N\ge1\), divide two consecutive solid determinants to obtain
\begin{equation}
 \varpi_N^{[k]}=d_N\Phi_0(\zeta_{N+k})
 \frac{\prod_{j=0}^{N-1}(\zeta_{N+k}-\zeta_{j+k})
       \prod_{h=1}^N(B_N-A_h)}
      {\prod_{j=0}^{N-1}(\zeta_{j+k}+B_N)
       \prod_{h=1}^N(\zeta_{N+k}+B_h)},
 \quad d_N=c_{N\bmod q,N\bmod q},
\end{equation}
and \(\varpi_0^{[k]}=\Phi_0(\zeta_k)\).
To recover the displayed normalizer, set \(B_0=b_1\). Direct grouping
by cycles gives, for every \(N\ge0\),
\({g_N^{[k]}=(-1)^{N+1}d_N \frac{\prod_{h=1}^N(B_N-A_h)} {\prod_{j=0}^{N}(\zeta_{j+k}+B_N)}}\).
Indeed, when \(N=qv+j-1\), one has \(B_N=v+b_j\). The complete
cycles in the numerator give
\(\prod_\lambda\prod_{t=1}^v(b_j+t-a_\lambda)\); its unfinished
cycle cancels the denominator of \(d_N\), leaving
\(\prod_{h<j}(b_j-b_h)\). The denominator is precisely the product
of the \(p\) rising factorials in
\eqref{eq:Jacobi-like-left-normalizer}. This proves that identity.
In the pivot ratio, the common last node is \(\zeta_{N+k}\).
Its common factors cancel, leaving
\({(L_k)_{N+1,N} =-\frac{g_{N+1}^{[k-1]}}{g_N^{[k]}} \frac{\zeta_{N+k}-\zeta_{k-1}}{\zeta_{N+k}+B_N}}\),
also for \(N=0\) by the separate formula for \(\varpi_0^{[k]}\).
This is \eqref{eq:Jacobi-like-lower-factor-explicit}. It agrees with
\cite[Proposition~7.1 and Theorem~7.3]{JacobiLaguerreMixed}, but the
argument above does not require those results.

Their signs can be read without any further result. If
\(N=qv+j-1\), every factor in
\((a_\lambda-b_j-v)_v\) is negative, because its largest factor is
\(a_\lambda-b_j-1<0\). The other numerator product has \(j-1\)
negative factors, whereas all denominator factors are positive by
integrability and the nonnegative cyclic shifts of the alpha parameters.
Consequently
\({\operatorname{sgn}g_N^{[k]}=(-1)^{qv+j}=(-1)^{N+1}}\),
independently of \(k\). It follows that
\(-g_{N+1}^{[k-1]}/g_N^{[k]}>0\). The denominator
\(\alpha_{k+\ell+1}+u+1+b_j+v\) in the lower entry is also positive,
so its only variable sign is precisely
\(u+\alpha_{k+\ell+1}-\alpha_k\). This proves
\eqref{eq:Jacobi-like-entrywise-lower-sign}. This also proves the assertions when \(a_h=b_h\).
Indeed, \(b_{r+1}-a_h>0\) for \(h\le r\), so \(d_N>0\);
\(B_N>A_h\) for each \(h\le N\). Integrability makes every denominator positive. Thus none of
the displayed pivots or normalizers vanishes at the allowed equalities.
No limit of strictly positive quantities is being used to infer strict
positivity at the boundary.
\end{proof}

\subsection{A full PBF throughout the cyclic BTP region}
\label{subsec:Jacobi-Newton-PBF}

In the cyclic BTP region the lower Christoffel factors can be retained.
Deleting successive rows of the Newton evaluation matrix and rescaling
the resulting factors diagonally gives the positive upper factors needed
to complete the factorization.

\begin{theorem}[A Newton PBF on the cyclic BTP region]
\label{thm:Jacobi-Newton-PBF}
Let \(p\ge1\) and \(q\ge2\), with \(-1<a_1<\cdots<a_q\), \(b_1<\cdots<b_q\), and \(a_h\le b_h\) for each \(h\).
Assume \(\alpha_1<\cdots<\alpha_p<\alpha_1+1\), \(\alpha_1+a_1>-1\), and \(a_q<b_1+1\).
The recurrence matrix has a full positive bidiagonal factorization
\({T=L_1\cdots L_p\widetilde U_q\cdots\widetilde U_1}\).
The lower factors are the cyclic Christoffel factors. The upper factors
have unit superdiagonal and are obtained from the positive Newton
factors \(V_s\) in the proof of
Lemma~\ref{lem:Jacobi-like-entrywise-lower-normalizers} as follows:
\begin{equation}
\label{eq:Jacobi-Newton-upper-gauge}
 D_s=\diag(d_{N+s})_{N\ge0},\qquad
 \widetilde U_s=D_sV_sD_{s-1}^{-1},\qquad
 d_N=c_{N\bmod q,N\bmod q}.
\end{equation}
In particular, no additional initial-parameter condition on the row
parameters is needed for existence of a full PBF in this region.
\end{theorem}

\begin{proof}
The cyclic alpha shifts preserve the strict cyclic order and integrability.
For each such shift, the Newton collocation matrix has positive leading
minors and the connection matrix is lower triangular with positive
diagonal. Thus all lower Christoffel factors exist. Their full-cycle
identity gives \(T=L_1\cdots L_pW\), and their subdiagonal entries are
positive by \eqref{eq:Jacobi-like-entrywise-lower-sign}.

The proof of Lemma~\ref{lem:Jacobi-like-entrywise-lower-normalizers}
gives \(W=D_0V_q\cdots V_1D_0^{-1}\), where each \(V_s\)
has positive diagonal and unit superdiagonal. Periodicity gives
\(D_q=D_0\). Hence the diagonal rescalings in
\eqref{eq:Jacobi-Newton-upper-gauge} telescope to \(W\), and
\({(\widetilde U_s)_{N,N}=(d_{N+s}/d_{N+s-1})(V_s)_{N,N}>0}\) and \({(\widetilde U_s)_{N,N+1}=1}\).
These are the required full positive factors. All products are entrywise finite.
\end{proof}

After endpoint normalization, the Newton factors give \(p+q\)
two-outcome moves throughout this region. The extra condition in
Theorem~\ref{thm:Jacobi-like-PBF-region} characterizes when these moves
can instead be taken from the prescribed cyclic transformations of the
weights. Section~\ref{subsec:Jacobi-stochastic-factors} gives the
transition probabilities for both choices.

For a semi-infinite BTP matrix, write \(T=LDU\) with \(L,U\) unit
triangular and \(D\) diagonal. Following Ma\~nas~\cite{ManasBTPChebyshev2026},
put \(\Sigma\coloneq\diag[(-1)^n]_{n\ge0}\),
\(\mathcal Q^-\coloneq\Sigma L^{-1}\Sigma\), and
\(\mathcal Q^+\coloneq\Sigma(U^{\mathsf T})^{-1}\Sigma\).
For \(k\ge1\), let \(\mathcal I_{k,n}\coloneq\{n,\ldots,n+k-1\}\),
\(\mathcal C_k^{(0)}\coloneq\mathcal I_{k,0}\), and
\(\mathcal C_k^{(1)}\coloneq(\mathcal C_k^{(0)}\setminus\{k-1\})\cup\{k\}\).
For the lower sign take \(1\le k<p\), and for the upper sign take
\(1\le k<q\). The inverse-minor ratios are
\begin{equation}
\label{eq:Jacobi-BTP-limit-definition}
 \kappa^{\pm}_{k,n}\coloneq
 \frac{\det\mathcal Q^{\pm}[\mathcal I_{k,n},\mathcal C_k^{(0)}]}
      {\det\mathcal Q^{\pm}[\mathcal I_{k,n},\mathcal C_k^{(1)}]},
 \qquad n\ge1.
\end{equation}
Ma\~nas~\cite[Lemma~2.16 and Corollary~2.20]{ManasBTPChebyshev2026}
proved that the ratios decrease to nonnegative limits and that a full PBF
exists if and only if all \(p-1\) lower and \(q-1\) upper limits are
positive. The Jacobi classification uses the first-column inequality
from Ma\~nas~\cite[Theorem~2.19]{ManasBTPChebyshev2026}.

\begin{lemma}[First-column bound for a positive bidiagonal product]
\label{lem:Jacobi-prefix-bound}
Let \(A_1,\ldots,A_r\) be unit lower bidiagonal matrices with strictly
positive subdiagonals. Fix \(1\le k<r\), put \(E\coloneq A_1\cdots A_k\),
and write \(g_j\coloneq E_{j,0}\). Put \(\Sigma\coloneq\diag[(-1)^n]_{n\ge0}\). For the signed inverse
\(Q\coloneq\Sigma(A_1\cdots A_r)^{-1}\Sigma\) and the ratios of
\eqref{eq:Jacobi-BTP-limit-definition}, one has
\(\kappa_{k,n}\ge g_k/g_{k-1}>0\) for every \(n\ge1\).
\end{lemma}

\begin{proof}
Put \(V\coloneq\Sigma E^{-1}\Sigma\) and
\(W\coloneq\Sigma(A_{k+1}\cdots A_r)^{-1}\Sigma\), so \(Q=WV\).
For a single factor with subdiagonal \(b_i>0\), the signed inverse
has entries \(s_i\boldsymbol1_{i\ge j}/s_j\), with
\(s_i\coloneq\prod_{t=1}^i b_t\). A minor of
\([\boldsymbol1_{i\ge j}]\) on increasing row and column sets
\((i_1,\ldots,i_k)\) and \((j_1,\ldots,j_k)\) equals one when
\(j_1\le i_1<j_2\le i_2<\cdots<j_k\le i_k\), and zero otherwise,
by successive row differences. Hence \(V\) and \(W\) are totally
nonnegative by Cauchy--Binet.

The first column of \(E\) has support \(\{0,\ldots,k\}\) and is positive
there. Thus \(V\Sigma E\Sigma=I\) gives
\(e_0=\sum_{j=0}^k(-1)^jg_j V[:,j]\).
For any \(k\)-element row set \(J\), append \(e_0\) to the first
\(k-1\) columns of \(V\) and restrict to \(J\). Expansion along
\(e_0\) gives a determinant of sign \((-1)^{k-1}\) or zero.
Expansion by the column identity therefore gives
\(g_{k-1}\det V[J,\mathcal C_k^{(0)}]\ge
g_k\det V[J,\mathcal C_k^{(1)}]\).
Cauchy--Binet with the left factor \(W\) transfers this inequality
to \(Q\). Its denominator minor is positive: from
\(\mathcal C_k^{(1)}\) to \(\mathcal I_{k,n}\), move the largest index
to its target in the first signed inverse factor, the next largest in
the second, and continue for \(k\) factors, keeping the indices fixed
in the remaining factors. The interlacing condition above holds at
each step, since \(n\ge1\). This gives a positive term in the minor.
Division proves the bound.
\end{proof}

\begin{corollary}[Inverse-minor bounds for the Jacobi factors]
\label{cor:Jacobi-BTP-positive-limits}
Let \(p\ge1\) and \(q\ge2\), with \(-1<a_1<\cdots<a_q\), \(b_1<\cdots<b_q\), and \(a_h\le b_h\) for each \(h\).
Assume \(\alpha_1<\cdots<\alpha_p<\alpha_1+1\), \(\alpha_1+a_1>-1\), and \(a_q<b_1+1\).
Let
\(v_s(N)\coloneq(V_s)_{N,N}\), \(P_0\coloneq I\), and
\(P_s\coloneq\diag[\prod_{r=1}^s v_r(N)]_{N\ge0}\). With
\(\mathsf N_s\coloneq D_0P_s^{-1}V_sP_{s-1}D_0^{-1}\), the normalized
triangular factors of the Jacobi recurrence matrix are
\begin{equation}
\label{eq:Jacobi-Newton-normalized-LDU}
 L=L_1\cdots L_p,\qquad D=P_q,\qquad U=\mathsf N_q\cdots \mathsf N_1.
\end{equation}
Each \(\mathsf N_s\) is unit upper bidiagonal with
\({(\mathsf N_s)_{N,N+1}=\frac{d_N}{d_{N+1}}\frac{\prod_{r=1}^{s-1}v_r(N+1)}{\prod_{r=1}^s v_r(N)}>0}\).
Let \(A^-_k\coloneq L_1\cdots L_k\) for \(1\le k<p\) and
\(A^+_k\coloneq \mathsf N_1^{\mathsf T}\cdots \mathsf N_k^{\mathsf T}\) for \(1\le k<q\).
Then \(\kappa^{\pm}_{k,n}\ge\kappa^{\pm}_{k,\infty}\ge
(A^{\pm}_k)_{k,0}/(A^{\pm}_k)_{k-1,0}>0\) for every \(n\ge1\)
in the corresponding index range.
\end{corollary}

\begin{proof}
The diagonal of \(P_s^{-1}V_sP_{s-1}\) is one, and its superdiagonal
gives the stated entry of \(\mathsf N_s\) after conjugation by \(D_0\).
Cancellation of each \(P_sP_s^{-1}\) in the product gives
\(P_q \mathsf N_q\cdots \mathsf N_1=D_0V_q\cdots V_1D_0^{-1}\), the upper block
in Theorem~\ref{thm:Jacobi-Newton-PBF}. This proves
\eqref{eq:Jacobi-Newton-normalized-LDU}. Lemma~\ref{lem:Jacobi-prefix-bound}
applied to the factors of \(L\) and \(U^{\mathsf T}\) gives the two
lower bounds, which are uniform in \(n\). Monotonicity then gives the
stated inequalities for the limits.
\end{proof}

\begin{theorem}[Exact limits from power asymptotics of factor products]
\label{thm:regular-prefix-endpoints}
Let \(L=L_1\cdots L_r\), where \(L_s\) is unit lower bidiagonal with
subdiagonal \(\ell_s(n)>0\), \(n\ge1\). For \(1\le s<r\), put
\({X_s(n)=\prod_{t=1}^n (\ell_s(t)/\ell_{s+1}(t))}\) and \({X_s(0)=1}\).
Suppose that, for constants \(c_s>0\), \(\beta_s>0\),
\begin{equation}
\label{eq:regular-prefix-hypothesis}
 X_s(n)=c_s n^{\beta_s-1}(1+\mathrm o(1)),\qquad n\to\infty.
\end{equation}
Let \(\Sigma\coloneq\diag[(-1)^n]_{n\ge0}\), \(\mathcal Q\coloneq\Sigma L^{-1}\Sigma\), and define
\(\kappa_{k,n}\) using rows \(n,\ldots,n+k-1\) and column sets
\(\mathcal C_k^{(0)}=\{0,\ldots,k-1\}\), \(\mathcal C_k^{(1)}=\{0,\ldots,k-2,k\}\).
Then, for every \(1\le k<r\),
\begin{equation}
\label{eq:regular-prefix-endpoint}
 \kappa_{k,\infty}
 =\frac{(L_1\cdots L_k)_{k,0}}{(L_1\cdots L_k)_{k-1,0}}
 =\frac{\prod_{s=1}^k\ell_s(k-s+1)}
 {\displaystyle\sum_{j=1}^k
  \left(\prod_{s<j}\ell_s(k-s)\right)
  \left(\prod_{s>j}\ell_s(k-s+1)\right)}>0.
\end{equation}
All empty products are one. Thus each limit is determined by finitely
many entries of the given factors. A factorization with arbitrary
positive entries need not satisfy the asymptotic hypothesis.
\end{theorem}

\begin{proof}
Write \(A_s(n)=\prod_{t=1}^n\ell_s(t)\). For \(0\le j\le m\le r-1\),
define
\({f_{j,j}(n)=1}\) and, for \({j<m}\), \({f_{j,m}(n)=\sum_{t=0}^nX_m(t)f_{j,m-1}(t)}\),
and set \(f_{j,m}=0\) if \(j>m\). The signed inverse of the tail product
has first column
\[
 R_j(n)=\bigl[\Sigma(L_{j+1}\cdots L_r)^{-1}\Sigma\bigr]_{n,0}
       =A_r(n)f_{j,r-1}(n),\qquad 0\le j<r.
\]
For \(n\ge t\), the entry \((L_s^{-1})_{n,t}\) equals
\((-1)^{n-t}A_s(n)/A_s(t)\). Multiplying the signed inverses
\(\Sigma L_s^{-1}\Sigma\) gives the stated sums.

Put \(\sigma_0=0\), \(\sigma_j=\sum_{s=1}^j\beta_s\), and
\(c_{j,m}=\prod_{s=j+1}^mc_s\). Repeated summation of powers gives
\begin{equation}
\label{eq:regular-nested-asymptotic}
 f_{j,m}(n)
 \sim\frac{c_{j,m}\,n^{\sigma_m-\sigma_j}}
 {\prod_{s=j+1}^m(\sigma_s-\sigma_j)},\qquad n\to\infty,\quad j\le m.
\end{equation}
Indeed, at the step from \(m-1\) to \(m\) the summand has exponent
\(\sigma_m-\sigma_j-1>-1\). Comparing its sum with the integral of that power
adds the factor \((\sigma_m-\sigma_j)^{-1}\), which proves the formula by
induction. The term at \(t=0\) is lower order. All limits in this
argument keep \(r,j,m\) and the parameters fixed.

To compare the minors themselves, take any
\(k\) columns of \(R=[R_0,\ldots,R_{r-1}]\) on rows
\(n,\ldots,n+k-1\). First divide row \(i\) by \(A_r(n+i)\).
The exact identity
\({f_{j,m}(t)-f_{j,m}(t-1)=X_m(t)f_{j,m-1}(t)}\)
gives a precise elimination procedure. At stage \(h\in\{1,\ldots,k-1\}\),
replace row \(i\) by its difference with row \(i-1\), in the order
\(i=k-1,k-2,\ldots,h\), and divide the new row by
\(X_{r-h}(n+i)\). The descending order ensures that the previous row
has not yet been changed at this stage. After stage \(h\), the rows
with \(i\ge h\) contain \(f_{j,r-1-h}(n+i)\); earlier rows keep
the values from their preceding stages. At the end, row \(i\) therefore
contains \(f_{j,r-1-i}(n+i)\). All extracted factors are positive
and independent of the selected columns. This uses exact differences
of nested sums, so it requires no differentiation of an asymptotic
remainder.

Use \eqref{eq:regular-nested-asymptotic} and factor the row and column
powers of \(n\). Up to positive row and column constants, the limiting
entry in row \(i\), column \(j\), is
\({\prod_{t=r-i}^{r-1}(\sigma_t-\sigma_j)}\).
This formula also gives zero when \(j>r-1-i\). These are polynomials
of degrees \(0,\ldots,k-1\) in \(\sigma_j\), with leading coefficients
\((-1)^i\). Their determinant on any \(k\) distinct columns is a
nonzero signed Vandermonde determinant because
\(\sigma_0<\cdots<\sigma_{r-1}\). Consequently, if \(K\ne \mathcal C_k^{(0)}\) is any
\(k\)-element subset of \(\{0,\ldots,r-1\}\),
\[
 \frac{\det R[\mathcal I_{k,n},K]}{\det R[\mathcal I_{k,n},\mathcal C_k^{(0)}]}
 =\mathrm O\!\left(n^{-\sum_{j\in K}\sigma_j+
                           \sum_{j=0}^{k-1}\sigma_j}\right)
 \longrightarrow0,\qquad n\to\infty.
\]

Let \(H_j=L_1\cdots L_j\), \(H_0=I\), and let the upper triangular
\(r\)-square matrix \(Z\) have entries
\(Z_{i,j}=(-1)^i(H_j)_{i,0}\). Its diagonal entries are nonzero, and
\({R=\mathcal Q[:,\{0,\ldots,r-1\}]Z}\).
To see this identity, multiply \(\mathcal Q\) by the signed first column of
\(H_j\): cancellation in \(L^{-1}H_j\) leaves the inverse of
\(L_{j+1}\cdots L_r\). Since \(H_j[:,0]\) vanishes below row \(j\),
only the displayed finite block contributes. Now solve for the first
\(r\) columns of \(\mathcal Q\) and apply Cauchy--Binet. Dividing both minors
by \(\det R[\mathcal I_{k,n},\mathcal C_k^{(0)}]\) leaves only the term indexed by \(\mathcal C_k^{(0)}\),
because every other ratio tends to zero. The denominator coefficient
below is nonzero, since \((H_k)_{k-1,0}>0\). Thus the limit is
\[
 \frac{\det Z^{-1}[\mathcal C_k^{(0)},\mathcal C_k^{(0)}]}{\det Z^{-1}[\mathcal C_k^{(0)},\mathcal C_k^{(1)}]}
 =-\frac{Z_{k,k}}{Z_{k-1,k}}
 =\frac{(H_k)_{k,0}}{(H_k)_{k-1,0}}.
\]
The middle equality is the elementary cofactor identity for an upper
triangular matrix. Finally, \((H_k)_{k,0}\) uses all \(k\) subdiagonal
steps, whereas \((H_k)_{k-1,0}\) sums the paths omitting one factor.
This gives the finite formula in \eqref{eq:regular-prefix-endpoint}.
\end{proof}

\begin{theorem}[Finite formulas for all Jacobi inverse-minor limits]
\label{thm:Jacobi-all-exact-limits}
Let \(p\ge1\) and \(q\ge2\), with \(-1<a_1<\cdots<a_q\), \(b_1<\cdots<b_q\), and \(a_h\le b_h\) for each \(h\).
Assume \(\alpha_1<\cdots<\alpha_p<\alpha_1+1\), \(\alpha_1+a_1>-1\), and \(a_q<b_1+1\).
Put
\({\ell_s(n)=(L_s)_{n,n-1}}\) and \({u_s(n)=(\mathsf N_s)_{n-1,n}}\) for \({n\ge1}\),
where the unit upper factors \(\mathsf N_s\) are defined in
Corollary~\ref{cor:Jacobi-BTP-positive-limits}.
Every lower and upper prefix bound is attained:
\begin{equation}
\label{eq:Jacobi-all-exact-limits}
 \kappa^-_{k,\infty}
 =\frac{(L_1\cdots L_k)_{k,0}}{(L_1\cdots L_k)_{k-1,0}},\qquad
 \kappa^+_{k,\infty}
 =\frac{(\mathsf N_1^{\mathsf T}\cdots \mathsf N_k^{\mathsf T})_{k,0}}
 {(\mathsf N_1^{\mathsf T}\cdots \mathsf N_k^{\mathsf T})_{k-1,0}}.
\end{equation}
The lower index range is \(1\le k<p\), and the upper range is
\(1\le k<q\). Formula~\eqref{eq:regular-prefix-endpoint}, applied to
\(\ell_s\) or \(u_s\), evaluates these limits as finite rational
functions of the Jacobi parameters, including the permitted Gamma
cancellations. In particular, for \(p,q\ge2\),
\[
 \kappa^-_{1,\infty}
 =\frac{(b_2-b_1)(\alpha_2-\alpha_1)}
 {(\alpha_1+b_2+1)(\alpha_2+b_2+1)},\qquad
 \kappa^+_{1,\infty}
 =\frac{(b_2-a_1)(\alpha_1+b_2+1)}
 {(b_2-b_1)(\alpha_1+a_1+1)}.
\]
\end{theorem}

\begin{proof}
Extend \(\alpha_{i+p}=\alpha_i+1\), put
\(x_N=b_{1+(N\bmod q)}+\lfloor N/q\rfloor+1\), and retain the
Newton sequences \(A_m,B_m\) from the proof of
Lemma~\ref{lem:Jacobi-like-cyclic-Newton}.
Cancellation in the explicit factor formulas gives
\begin{align}
 \frac{\ell_s(n)}{\ell_{s+1}(n)}
 &=\frac{\alpha_{s+n+1}+x_n}{\alpha_{s+n}+x_{n-1}}
   \frac{\alpha_{s+1}+x_{n-1}}{\alpha_s+x_n}
   \frac{\alpha_{s+n}-\alpha_s}
        {\alpha_{s+n+1}-\alpha_{s+1}},
 \label{eq:Jacobi-lower-adjacent-step}\\
 \frac{u_s(n)}{u_{s+1}(n)}
 &=\frac{\zeta_{n-1}+A_{s+1}}{\zeta_n+A_s}
   \frac{\zeta_n+B_{s+n}}{\zeta_{n-1}+B_{s+n-1}}
   \frac{B_{s+n-1}-A_s}{B_{s+n}-A_{s+1}}.
 \label{eq:Jacobi-upper-adjacent-step}
\end{align}
For the lower identity, the denominator of \(-g_N^{[k]}\) in
\eqref{eq:Jacobi-like-left-normalizer} is
\(H_N^{[k]}=\prod_{i=1}^p(\alpha_{k+i}+x_N)_{d_{N,i}}\).
Writing \(N=pv+j\), \(0\le j<p\), gives the telescoping identity
\({\frac{H_N^{[k]}}{H_N^{[k-1]}} =\frac{\alpha_{k+j+1}+x_N+v}{\alpha_k+x_N}}\).
Substitution into \eqref{eq:Jacobi-like-lower-factor-explicit} proves
\eqref{eq:Jacobi-lower-adjacent-step}. For the upper identity,
\(u_s(n)/u_{s+1}(n)=v_{s+1}(n-1)/v_s(n)\); the solid-minor
cross-ratio \eqref{eq:Jacobi-like-solid-minor-cross-ratio} cancels to
\eqref{eq:Jacobi-upper-adjacent-step}.

All three quotients in each identity are rational functions of \(n\)
on residue classes modulo \(\operatorname{lcm}(p,q)\), and each tends
to one. In the lower identity, write
\(\delta\alpha_n=\alpha_{s+n+1}-\alpha_{s+n}\) and
\(\delta x_n=x_n-x_{n-1}\). The coefficient of \(n^{-1}\) in the
product is
\({(p+q)(\alpha_{s+1}-\alpha_s) -\frac{p^2}{p+q}\delta\alpha_n -\frac{q^2}{p+q}\delta x_n}\).
The means of these periodic increments are \(1/p\) and \(1/q\).
The same expansion of the upper identity replaces the parameter gap by
\(a_{s+1}-a_s\), and the increments by
\(\zeta_n-\zeta_{n-1}\) and \(B_{s+n}-B_{s+n-1}\), with the same means.
Taking logarithms and summing, the zero-mean periodic terms contribute
a convergent constant and a remainder of order \(n^{-1}\). Therefore
\begin{align}
 \prod_{t=1}^n\frac{\ell_s(t)}{\ell_{s+1}(t)}
 &=C_s^-n^{(p+q)(\alpha_{s+1}-\alpha_s)-1}
       (1+\mathrm O(n^{-1})),\label{eq:Jacobi-lower-regular-products}\\
 \prod_{t=1}^n\frac{u_s(t)}{u_{s+1}(t)}
 &=C_s^+n^{(p+q)(a_{s+1}-a_s)-1}
       (1+\mathrm O(n^{-1})),\label{eq:Jacobi-upper-regular-products}
\end{align}
where \(C_s^\pm>0\) and \(n\to\infty\) in both formulas.
Strict parameter ordering makes the corresponding \(\beta_s\) positive.
Theorem~\ref{thm:regular-prefix-endpoints} now applies to
\(L=L_1\cdots L_p\) and \(U^{\mathsf T}=\mathsf N_1^{\mathsf T}\cdots \mathsf N_q^{\mathsf T}\).
The two first-limit formulas follow by evaluating the factors at \(n=1\).
All factor entries used are finite products and quotients of affine
parameter expressions, which proves rationality as well.
\end{proof}

\begin{remark}[The two different product series]
Let \(p\ge1\) and \(q\ge2\), with \(-1<a_1<\cdots<a_q\), \(b_1<\cdots<b_q\), and \(a_h\le b_h\) for each \(h\).
Assume \(\alpha_1<\cdots<\alpha_p<\alpha_1+1\), \(\alpha_1+a_1>-1\), and \(a_q<b_1+1\).
The products in \eqref{eq:Jacobi-lower-regular-products} and
\eqref{eq:Jacobi-upper-regular-products} belong to the full positive
Christoffel--Newton factors, and their series diverge. They are not the
adjacent products of the Metelmann factors in the global
criterion: those latter series converge, with reciprocals
\eqref{eq:Jacobi-all-exact-limits}. The order and choice of factors matter.
\end{remark}

\subsection{Exact BTP and PBF regions, including other alpha orders}
\label{subsec:Jacobi-exact-regions}

The inequality \(a_q<b_1+1\) is necessary for banded total positivity in
every column order. Within the BTP region the order of the column exponents
determines whether a full positive bidiagonal factorization exists.

In this subsection the domain is
\begin{equation}
\label{eq:Jacobi-exact-domain}
 p,q\ge1,\quad a_1<\cdots<a_q,\quad b_1<\cdots<b_q,\quad
 a_h\le b_h,\quad a_1>-1,\quad \alpha_i+a_h>-1.
\end{equation}
The labelled alpha list may be in any order. ``Ordinary normality'' means
that every leading moment minor is nonzero, so the usual triangular
factorization defines the same recurrence matrix, with no confluent
replacement of repeated columns. Common Gamma parameters remain allowed.

\begin{theorem}[Exact BTP and full-PBF regions]
\label{thm:Jacobi-exact-regions}
Let \(p\ge1\) and \(q\ge1\). Assume \(a_1<\cdots<a_q\), \(b_1<\cdots<b_q\), and \(a_h\le b_h\) for each \(h\), with \(a_1>-1\) and \(\alpha_i+a_1>-1\) for every \(i\).
Suppose every leading principal minor of \(\mathscr M\) is nonzero. Then
\begin{align}
 T\text{ is BTP}
 &\quad\text{if and only if}\quad
 a_q<b_1+1\ \text{ and }\ \max_i\alpha_i-\min_i\alpha_i<1,
 \label{eq:Jacobi-exact-BTP}\\
 T\text{ admits a full PBF}
 &\quad\text{if and only if}\quad
 a_q<b_1+1\ \text{ and }\
 \alpha_1<\cdots<\alpha_p<\alpha_1+1.
 \label{eq:Jacobi-exact-PBF}
\end{align}
For $p=1$ the alpha condition is automatic. Thus BTP and full-PBF
existence coincide for increasing column exponents. Suppose \(a_q<b_1+1\) and take a list of distinct column
exponents of span less than one. Each ordering other than the increasing
one gives a BTP matrix without a full PBF. Permuting the column labels
changes the step-line recurrence matrix.
\end{theorem}

Ma\~nas~\cite[Proposition~3.4 and Corollary~3.5]{JacobiLaguerreMixed}
computed the leading moment determinants and characterized their
nonvanishing. The Newton determinants also give the criterion for the
shifts used below.

\begin{lemma}[Ordinary normality]\label{lem:Jacobi-ordinary-normality}
Let \(p\ge1\) and \(q\ge1\). Assume \(a_1<\cdots<a_q\), \(b_1<\cdots<b_q\), and \(a_h\le b_h\) for each \(h\), with \(a_1>-1\) and \(\alpha_i+a_1>-1\) for every \(i\). All leading principal minors of \(\mathscr M\) are nonzero if and only if
\({\alpha_i-\alpha_j\notin\mathbb Z}\) for \({i\ne j}\) and \({a_h-b_j\notin\mathbb Z_{>0}}\) for \({h,j\in\{1,\ldots,q\}}\).
The shifted Newton row factorizations and the cyclic alpha factorizations
used below are then also well defined.
\end{lemma}

\begin{proof}
Write $\mathscr M=\mathcal C\mathcal G$ as above. Every leading block
of $\mathcal C$ has positive determinant: its diagonal is
$d_N=c_{N\bmod q,N\bmod q}>0$, including removable cancellations.
The algebraic solid-minor formula
\eqref{eq:Jacobi-like-cyclic-Newton-solid-minor} therefore applies even
without the inequality \(a_q<b_1+1\). Its node factors and denominators are
positive, except for the Vandermonde sign. Labelled nodes repeat exactly
when two alpha parameters differ by an integer.

The other possible zeros are $B_t-A_h$ with $h\le t$. In the same
cycle, a nonclosing pole $b_j$ precedes the zero $a_h$ whenever
$a_h=b_j$: indeed $h\ge j$, since $a_h\le b_h$ and the $b$'s are
strictly ordered. Thus such an equality cannot occur with zero index
no larger than pole index. Across a closing step or later cycle, a
coincidence requires a positive integer $a_h-b_j$. Conversely,
$a_h=b_j+m$, $m\ge1$, gives $A_h=B_{qm+j-1}$, where for $j=1$ the
index is $qm$. This index is at least $h$, so a sufficiently large
leading determinant vanishes. The argument is unchanged by shifting
the Newton sequence or cyclically shifting the alpha list. This proves
both assertions. In particular, $a_q=b_1+1$ destroys ordinary
normality, whereas allowed direct Gamma cancellations do not.
\end{proof}

\begin{lemma}[Positivity forced by signed inverse-minor asymptotics]
\label{lem:Jacobi-signed-positivity}
Let $L=L_1\cdots L_r$ be unit lower triangular, where $L_s$ is unit
lower bidiagonal with real nonzero entries $\ell_s(n)$ on its subdiagonal.
Suppose
\[
 \prod_{t=1}^n\frac{\ell_s(t)}{\ell_{s+1}(t)}
 =c_sn^{\beta_s-1}(1+\mathrm o(1)),\qquad n\to\infty,
 \quad c_s\ne0,\quad\beta_s>0\quad(1\le s<r).
\]
If $L$ is totally nonnegative and its extreme subdiagonal is strictly
positive, every $\ell_s(n)$ is positive.
\end{lemma}

\begin{proof}
For $r=1$ this is immediate. For $r>1$, let $\mathcal Q\coloneq\Sigma L^{-1}\Sigma$. Jacobi's
complementary-minor identity on finite leading blocks shows that $\mathcal Q$ is
totally nonnegative. The proof of
Theorem~\ref{thm:regular-prefix-endpoints}, up to the final cofactor
calculation, extends to the present signed entries. Indeed, the relative products \(X_s(n)\) have eventually constant
signs; each power-sum
exponent still exceeds $-1$, and every extracted row factor is nonzero
and independent of the selected columns. Thus the nested-sum
equivalents and the nonzero Vandermonde determinant still prove dominance
of the column set $\mathcal C_k^{(0)}$ in the tail-inverse matrix $R$.

Use the same upper triangular matrix
$Z_{i,j}=(-1)^i(L_1\cdots L_j)_{i,0}$ as in that proof. Its diagonal
is nonzero and $Z_{0,j}=1$. Applying Cauchy--Binet with the whole column
set shifted by one gives, for $1\le k<r$,
\begin{equation}
 \lim_{n\to\infty}
 \frac{\det\mathcal Q[\mathcal I_{k,n},\{1,\ldots,k\}]}
      {\det\mathcal Q[\mathcal I_{k,n},\mathcal C_k^{(0)}]}
 =\frac{\det Z^{-1}[\mathcal C_k^{(0)},\{1,\ldots,k\}]}
       {\det Z^{-1}[\mathcal C_k^{(0)},\mathcal C_k^{(0)}]}
 =\frac1{\prod_{s=1}^k\ell_s(k-s+1)}.
\end{equation}
The second equality is the complementary-minor formula in the leading
$(k+1)$-square block: its value is $(-1)^kZ_{0,k}/Z_{k,k}$.
Both leading determinant coefficients are nonzero. The denominator is
therefore nonzero for all sufficiently large $n$, and total
nonnegativity forces the displayed nonzero limit to be positive.

Every trailing principal submatrix $L^{[m]}$ is the product of the
corresponding trailing factors. Its accumulated products are
$X_s(m+n)/X_s(m)$ and retain the same exponents. Consequently
\({\prod_{s=1}^k\ell_s(m+k-s+1)>0}\) for \({m\ge0}\) and \({1\le k<r}\).
Taking $k=1$ and then increasing $k$ proves positivity of all entries
of $L_1,\ldots,L_{r-1}$. The extreme diagonal identity
$L_{n+r-1,n-1}=\prod_{s=1}^r\ell_s(n+r-s)>0$ proves it for $L_r$.
\end{proof}

\begin{proof}[Proof of the BTP assertion in Theorem~\ref{thm:Jacobi-exact-regions}]
Retain the Newton zeros and poles $A_m,B_m$, and the labelled nodes
$\zeta_{pv+i}=v+\alpha_{i+1}+1$. Ordinary normality makes every
Newton factor $V_s$ well defined. Its diagonal $v_s(N)$ is nonzero;
the solid-minor cross-ratio gives $v_s(0)=(\zeta_0+A_s)/(\zeta_0+B_s)$
and, for $N\ge1$,
\begin{equation}
\label{eq:Jacobi-signed-connector}
 v_s(N)=\frac{\zeta_N+A_s}{\zeta_N+B_{s+N}}
 \prod_{j=0}^{N-1}\frac{\zeta_j+B_{s+N-1}}{\zeta_j+B_{s+N}}
 \frac{\prod_{h=2}^{N+1}(B_{s+N}-A_{s-1+h})}
      {\prod_{h=1}^{N}(B_{s+N-1}-A_{s-1+h})}.
\end{equation}
The normalized upper factor still has $U=\mathsf N_q\cdots\mathsf N_1$, with
\begin{equation}
\label{eq:Jacobi-signed-upper}
 u_s(n)=(\mathsf N_s)_{n-1,n}
 =\frac{d_{n-1}}{d_n}
  \frac{\prod_{t<s}v_t(n)}{\prod_{t\le s}v_t(n-1)}.
\end{equation}
These are algebraic identities, not positivity assumptions. The cycle
identities give $T=LW$, $W=D_0V_q\cdots V_1D_0^{-1}=P_qU$, because
$\mathcal C$ commutes with the $q$-shift. Uniqueness of unit LDU then
identifies the displayed $U$. Alternatively, divide column $pv+i-1$
of $\mathscr M$ by $R(\alpha_i+1)>0$. All entries become rational
Pochhammer quotients, and the moment lower factor is unchanged.
Entrywise rational continuation from the nonempty sufficient region
proves the same identities throughout ordinary normality.

The upper adjacent-product calculation
\eqref{eq:Jacobi-upper-adjacent-step} uses neither the inequality \(a_q<b_1+1\)
nor the alpha ordering. Taking logarithms of absolute values yields
\[
 \prod_{t=1}^n\frac{u_s(t)}{u_{s+1}(t)}
 =c_s n^{(p+q)(a_{s+1}-a_s)-1}
       (1+\mathrm O(n^{-1})),\qquad n\to\infty,\quad c_s\ne0.
\]
Finitely many initial signs are absorbed in $c_s$; the periodic
first-order coefficient has the same mean as before. If $T$ is BTP,
its normalized triangular factors are totally nonnegative with positive
extreme diagonals, by the finite Metelmann theorem on consistent leading
blocks. Lemma~\ref{lem:Jacobi-signed-positivity}, applied to
$U^{\mathsf T}=\mathsf N_1^{\mathsf T}\cdots\mathsf N_q^{\mathsf T}$, forces every
$u_s(n)>0$. Formula~\eqref{eq:Jacobi-signed-upper} successively forces
every $v_s(N)>0$. For $q\ge2$, however,
\begin{equation}
 v_{q-1}(1)=
 \frac{\zeta_1+a_{q-1}}{\zeta_1+b_1+1}
 \frac{\zeta_0+b_q}{\zeta_0+b_1+1}
 \frac{b_1+1-a_q}{b_q-a_{q-1}}.
\end{equation}
All factors other than $b_1+1-a_q$ are positive. Hence BTP requires
$a_q<b_1+1$. For $q=1$ this follows already from $a_1\le b_1$.

Under that inequality, the Newton collocation matrix is strictly totally
positive on sorted nodes by Lemma~\ref{lem:Jacobi-like-cyclic-Newton}.
The initial-minor identities
\eqref{eq:Jacobi-like-upper-initial-minor} and
\eqref{eq:Jacobi-like-lower-initial-minor} remain algebraic identities
for arbitrary alpha labels. Block triangularity of $\mathcal C$ again
forces one Cauchy--Binet term in their numerators. In the upper identity,
the same labelled node set occurs in numerator and denominator, so the
permutation signs cancel and all upper initial minors are positive.
For the lower identity, $\zeta_{p+j}=\zeta_j+1$ gives
\begin{equation}
\label{eq:Jacobi-exact-lower-sign}
 \operatorname{sgn}\mathcal I^-_{r,N}
 =\operatorname{sgn}
   \prod_{i=0}^{r-1}\prod_{j=0}^{N-1}(1+\zeta_j-\zeta_i),
 \qquad 1\le r\le p.
\end{equation}
The two internal Vandermonde signs cancel separately. If the alpha span
is less than one, all displayed factors are positive, and the initial-minor
criterion proves BTP. Conversely, BTP makes every rectangular product in
\eqref{eq:Jacobi-exact-lower-sign} positive. Its cross-ratio at
$(r,N),(r-1,N-1),(r-1,N),(r,N-1)$ is
$1+\zeta_{N-1}-\zeta_{r-1}>0$. Taking $r,N\le p$ gives every
inequality $1+\alpha_j-\alpha_i>0$, hence the strict span condition.
This proves \eqref{eq:Jacobi-exact-BTP}.
\end{proof}

\begin{proposition}[Inverse-minor limits for every labelled alpha order]
\label{prop:Jacobi-labelled-limits}
Let \(p\ge1\) and \(q\ge1\). Assume \(a_1<\cdots<a_q\), \(b_1<\cdots<b_q\), and \(a_h\le b_h\) for each \(h\), with \(a_1>-1\) and \(\alpha_i+a_1>-1\) for every \(i\).
Suppose every leading principal minor of \(\mathscr M\) is nonzero, \(a_q<b_1+1\), and \(\max_i\alpha_i-\min_i\alpha_i<1\). Write
$\mathscr M=\mathcal L\mathcal U$, with $\mathcal L$ unit lower.
For $1\le k<p$,
\begin{equation}
 \kappa^-_{k,\infty}=
 \begin{cases}
 \displaystyle\frac{\mathcal U_{k,k}}{\mathcal U_{k-1,k}}>0,
       &\alpha_{k+1}>\alpha_k,\\[6pt]
 0,    &\alpha_{k+1}<\alpha_k.
 \end{cases}
\end{equation}
The nonzero value is the finite rational expression
\begin{equation}
\label{eq:Jacobi-labelled-finite-value}
 \frac{\mathcal U_{k,k}}{\mathcal U_{k-1,k}}
 =\frac{d_k}{d_{k-1}}
  \frac{\zeta_k-\zeta_{k-1}}{\zeta_k+B_k}
  \frac{\chi_k}{\chi_{k-1}},\qquad
 \chi_0=1,\quad
 \chi_n=\frac{\prod_{h=1}^n(B_n-A_h)}
                   {\prod_{j=0}^{n-1}(\zeta_j+B_n)}.
\end{equation}
All upper limits are strictly positive and retain the upper formula
in \eqref{eq:Jacobi-all-exact-limits}. At each descent,
$\kappa^-_{k,n}=C_k n^{-(p+q)(\alpha_k-\alpha_{k+1})}(1+\mathrm o(1))$
as $n\to\infty$, with $C_k>0$.
\end{proposition}

\begin{proof}
The upper claim follows immediately from
\eqref{eq:Jacobi-signed-connector}: under the inequality \(a_q<b_1+1\)
all its factors are positive for every alpha order. The accumulated
upper products have strictly positive exponent gaps, so
Theorem~\ref{thm:regular-prefix-endpoints} applies.

Elimination at shifted nodes gives the lower claim for all signs of the lower Christoffel factors. Put
$t_j=\zeta_j+1$ and let
$\mathscr M^{+}=\mathscr M[:,\{p,p+1,\ldots\}]
=\Lambda_q\mathscr M=\mathcal L^+\mathcal U^+$.
Uniqueness of the triangular decomposition gives
$L=\mathcal L^{-1}\mathcal L^+$.
Let $\mathcal U_0=\mathcal U[\{0,\ldots,p-1\},\{0,\ldots,p-1\}]$.
Newton elimination of the first $n$ shifted columns produces the residual
\begin{equation}
 \psi_n(y)=\Phi_0(y)\eta_n
   \frac{\prod_{j=0}^{n-1}(y-t_j)}{\prod_{h=1}^n(y+B_h)},
 \qquad
 \eta_n=\frac{\prod_{h=1}^n(B_n-A_h)}
                 {\prod_{j=0}^{n-1}(t_j+B_n)},\quad\eta_0=1.
\end{equation}
This is the ratio of the solid determinant with columns
$t_0,\ldots,t_{n-1},y$ to its leading $n$-square determinant.
Since the moment and Newton lower factors satisfy
$\mathcal L^+=\mathcal C L_{\mathcal G}^+D_0^{-1}$, it follows that
\[
 \mathcal Q^-[:,\{0,\ldots,p-1\}]=\mathscr Y\mathcal U_0^{-1}\Sigma_p,
 \quad \mathscr Y_{n,i}=d_n(-1)^n\psi_n(\zeta_i),
 \quad \Sigma_p\coloneq\diag[(-1)^i]_{i\in\{0,\ldots,p-1\}}.
\]
All $\mathscr Y_{n,i}$ are positive because $t_j>\zeta_i$ for
$i<p$ on the strict span region.

For $I=\mathcal I_{k,n}$ define
$\rho_{k,n}=\det\mathscr Y[I,\mathcal C_k^{(1)}]/\det\mathscr Y[I,\mathcal C_k^{(0)}]$.
Upper triangularity leaves only the intermediate set $\mathcal C_k^{(0)}$ for columns
$\mathcal C_k^{(0)}$, and only $\mathcal C_k^{(0)},\mathcal C_k^{(1)}$ for columns $\mathcal C_k^{(1)}$. Therefore Cauchy--Binet
gives the exact identity
\begin{equation}
\label{eq:Jacobi-labelled-finite-ratio}
 \kappa^-_{k,n}=
 \frac{\mathcal U_{k,k}}
 {\mathcal U_{k-1,k}-\mathcal U_{k-1,k-1}\rho_{k,n}}.
\end{equation}
To compute $\rho_{k,n}$, put $x=\zeta_{k-1}$, $y=\zeta_k$.
After dividing each row by $d_{n+i}\eta_{n+i}$, the successive
quotients of the residual functions are
$(t_{n+i}-z)/(z+B_{n+i+1})$. The same rational determinant calculation
as for the Newton solid minors cancels all factors independent of the
chosen columns and yields
\begin{equation}
 \rho_{k,n}=
 \frac{\Phi_0(y)}{\Phi_0(x)}
 \prod_{j=0}^{n-1}\frac{t_j-y}{t_j-x}
 \prod_{h=1}^{n+k-1}\frac{x+B_h}{y+B_h}
 \prod_{j=0}^{k-2}\frac{y-\zeta_j}{x-\zeta_j}.
\end{equation}
In particular, both determinants defining $\rho_{k,n}$ are nonzero;
their signs need not be positive.

Split the first long product into the $p$ arithmetic progressions of
$t_j$, and the second into the $q$ progressions of $B_h$. The Gamma
quotient asymptotic, with the finitely many fixed factors left intact,
gives
\[
 \rho_{k,n}=C\,n^{-(p+q)(y-x)}(1+\mathrm O(n^{-1})),
 \qquad n\to\infty,\qquad C\ne0.
\]
The coefficient has a fixed sign; it is nonzero by distinctness of the
alpha parameters. If $y>x$ this tends to zero. If $y<x$ its absolute
value diverges. Equation~\eqref{eq:Jacobi-labelled-finite-ratio} proves
the two limits and the decay exponent. BTP makes every finite ratio
positive, hence the nonzero decay coefficient is positive as well.

For completeness, unshifted Newton elimination gives
\[
 \mathcal U_{n,m}=d_n\Phi_0(\zeta_m)\chi_n
  \frac{\prod_{j=0}^{n-1}(\zeta_m-\zeta_j)}
       {\prod_{h=1}^n(\zeta_m+B_h)},\qquad m\ge n.
\]
Dividing its entries $(k,k)$ and $(k-1,k)$ proves
\eqref{eq:Jacobi-labelled-finite-value}. Every factor except
$\zeta_k-\zeta_{k-1}$ is positive. This verifies the strict sign at
each ascent and completes the proof.
\end{proof}

\begin{proof}[Completion of Theorem~\ref{thm:Jacobi-exact-regions}]
A full PBF implies BTP by Cauchy--Binet and positive staircase paths,
so its parameters satisfy \eqref{eq:Jacobi-exact-BTP}. Normalize any
such factorization to unit lower and upper triangular factors. Uniqueness
of the unit LDU decomposition identifies them with the same \(L,U\)
used to define the inverse-minor ratios. Lemma~\ref{lem:Jacobi-prefix-bound}
gives a strictly positive lower bound independent of \(n\) for every
lower ratio of this factorization.
Proposition~\ref{prop:Jacobi-labelled-limits} gives a zero lower limit
at every adjacent alpha descent. No descent is therefore possible.
Conversely, increasing labels give the explicit full PBF of
Theorem~\ref{thm:Jacobi-Newton-PBF}; the same construction applies
when a side has bandwidth one. This proves
\eqref{eq:Jacobi-exact-PBF}.
\end{proof}

\begin{corollary}[The full Jacobi--Pi\~neiro range]
\label{cor:Jacobi-q1-negative-gamma}
Let \(p\ge1\), \(q=1\), and \(\gamma=b_1-a_1>-1\). Suppose
\(\alpha_i+a_1>-1\) for every \(i\) and \(\alpha_i-\alpha_j\notin\mathbb Z\) for \(i\ne j\).
The recurrence is BTP if and only if \(\max_i\alpha_i-\min_i\alpha_i<1\).
It admits a full PBF if and only if \(\alpha_1<\cdots<\alpha_p<\alpha_1+1\).
\end{corollary}
\begin{proof}
Here the weight is
\(x^{a_1}(1-x)^\gamma/\Gamma(\gamma+1)\), and \(C=[1]\).
The solid-minor identity uses
\(A_h=a_1+h-1\), \(B_t=b_1+t\), so
\(B_t-A_h=\gamma+1+t-h>0\) whenever \(h\le t\).
Also \(\Phi_0(z)=\Gamma(z+a_1)/\Gamma(z+b_1+1)>0\)
at every column node, and all factors \(\zeta_i+B_t\), \(t\ge1\),
are positive. In particular, if \(\zeta_i+b_1=0\), the Gamma recurrence
simplifies \(R(z)/(z+b_1)\) to \(\Phi_0(z)\) before
evaluation. The initial pivot is \(\varpi_0^{[k]}=\Phi_0(\zeta_k)\),
and the subdiagonal entries of the lower factors are
\(\varpi_{N+1}^{[k-1]}/\varpi_N^{[k]}\). These formulas also apply
when the auxiliary expression \(g_0^{[k]}=-1/(\zeta_k+b_1)\) has a pole.
The initial-minor and shifted-pivot arguments prove BTP precisely on the region \(\max_i\alpha_i-\min_i\alpha_i<1\) and construct positive lower factors for increasing labels.
The shifted-node calculation of the lower limits uses the same positive
factors, so an alpha descent again gives a zero limit and contradicts the
universal PBF bound. There are no upper limits when \(q=1\).
\end{proof}

\begin{remark}[A larger algebraic sufficient region]
\label{rem:Jacobi-algebraic-sufficient-region}
For \(q\ge2\), the Newton construction also proves full-PBF existence
if the increasing row lists satisfy
\({a_h<b_{h+1}}\) for \({h<q}\) and \({a_q<b_1+1}\),
the column exponents satisfy \(\alpha_1<\cdots<\alpha_p<\alpha_1+1\), and
\(\alpha_i+a_1>-1\), \(\alpha_i+b_1>-1\).
Indeed these assumptions give \(d_N>0\), positive node factors, and
\(A_h<B_t\) whenever \(h\le t\). The pivot proof of the lower
factors and the construction of the positive Newton upper factors
therefore apply verbatim to the Gamma moment matrix. For example,
\(p=1\), \(\alpha_1=0\),
\(\boldsymbol a=(1/2,3/5)\), \(\boldsymbol b=(1/5,9/10)\)
satisfy these conditions although \(a_1>b_1\).
This is a sufficient algebraic extension, not a classification of all
row parameters or a positivity assertion for the original row measures.
\end{remark}

\begin{example}[A BTP recurrence with a vanishing PBF limit]
Take $p=2$, $q=3$, $\boldsymbol\alpha=(1/2,0)$,
$\boldsymbol a=(0,3/2,7/4)$ and $\boldsymbol b=(1,5/2,11/4)$.
Here \(a_3<b_1+1\) and \(\max_i\alpha_i-\min_i\alpha_i<1\), so $T$ is BTP.
Nevertheless $\kappa^-_{1,\infty}=0$, and $T$ has no full PBF.
Interchanging the two alpha labels produces another recurrence matrix
with a full PBF and $\kappa^-_{1,\infty}=3/56$.
Thus the inverse-minor criterion distinguishes the labelled regions
within the BTP domain, rather than merely confirming positivity in a
previously known PBF region.
\end{example}

\subsection{Entrywise positivity and finite criteria}
\label{sec:JP-entrywise-positivity}

Positivity of the entries on the band suffices for Markov normalization
when the recurrence has a positive fixed vector. In the parameter domains
considered below, inequalities on the exponents and finitely many initial
rows decide this positivity.

\subsubsection{The Jacobi--Pi\~neiro boundary}
\label{subsec:JP-entrywise}

For one row weight, the coefficients of the monic Jacobi--Pi\~neiro
recurrence give a finite positivity test for any number of column weights
and an exact classification for three.

For \(q=1\), put
\({\widehat\alpha_i=\alpha_i+a_1}\) and \({\gamma=b_1-a_1}\).
Up to a common positive constant, the weights are
\({w_i(x)=x^{\widehat\alpha_i}(1-x)^\gamma}\).
Suppress the hat in this subsection and assume
\begin{equation}
 \label{eq:JP-admissibility}
 \alpha_i,\gamma>-1,
 \qquad
 \alpha_i-\alpha_j\notin\mathbb Z\quad(i\ne j).
\end{equation}
If \(P_N\) is the monic balanced step-line polynomial, write
\begin{equation}
 \label{eq:JP-step-recurrence}
 xP_N=P_{N+1}+\sum_{j=0}^{\min\{p,N\}}b_N^{(j)}P_{N-j}.
\end{equation}
Thus \(T_{N,N+1}=1\) and \(T_{N,N-j}=b_N^{(j)}\).  Strict
positivity below always means positivity at every active position of this
band, namely every position not forced to vanish by its bandwidth.
There is no change of recurrence normalization here. For \(q=1\),
\eqref{eq:Jacobi-like-explicit-components} makes \(B_N^{(1)}\) monic,
and \(B_N=w_1B_N^{(1)}\). Dividing its recurrence by the common
weight gives \eqref{eq:JP-step-recurrence}, with
\(P_N=B_N^{(1)}\). The admissibility domain
\eqref{eq:JP-admissibility} is also the full Jacobi--Pi\~neiro
domain of Corollary~\ref{cor:Jacobi-q1-negative-gamma}, which gives
the exact BTP and full-PBF criteria for every \(\gamma>-1\).
The cyclic BTP theorem is stated for \(q\ge2\), and the prescribed-factor criterion also covers \(q=1\).

\begin{proposition}[Extreme diagonal and finite reduction]
\label{prop:JP-general-p-extreme}
For the Jacobi--Pi\~neiro weights \(x^{\alpha_i}(1-x)^\gamma\) with \(p\ge1\) and \(q=1\), assume \(\gamma>-1\), \(\alpha_i>-1\) for every \(i\), and \(\alpha_i-\alpha_j\notin\mathbb Z\) for \(i\ne j\).
Let \(\beta_1<\cdots<\beta_p\) be the increasing rearrangement of the
exponents and put
\({m_{a,b}=\lfloor\beta_b-\beta_a\rfloor}\) and \({M=\lfloor\beta_p-\beta_1\rfloor}\).
For \(N=pR+k\), \(R\ge1\), \(0\le k<p\),
\begin{equation}
 \label{eq:JP-general-extreme-sign}
 \operatorname{sgn}b_{pR+k}^{(p)}
 =
 \operatorname{sgn}\prod_{j\ne k+1}
 (R+\alpha_{k+1}-\alpha_j).
\end{equation}
The whole extreme subdiagonal is positive if and only if
\begin{equation}
 \label{eq:JP-general-even-layers}
 \#\{b>a:m_{a,b}=h\}\quad\text{is even}
 \quad(a\in\{1,\ldots,p\};\ h\in\N).
\end{equation}
Moreover \(b_N^{(0)},b_N^{(1)}>0\) throughout the admissible domain, and
every active coefficient is positive for \(N\ge p(M+1)\).  Hence
entrywise positivity is equivalent to
\eqref{eq:JP-general-even-layers} and the finite tests
\begin{equation}
 \label{eq:JP-general-finite-head}
 b_N^{(j)}>0,
 \qquad 2\le j\le p-1,
 \qquad j\le N<p(M+1).
\end{equation}
\end{proposition}

\begin{proof}
The unique extreme path in the Jacobi--Pi\~neiro factorization gives
\eqref{eq:JP-general-extreme-sign}; see
\cite[Eq.~(5.8)]{BranquinhoDiazFoulquieLimaManas2026JAT}.  Counting the
negative factors at the ordered exponent \(\beta_a\), and then taking
differences of consecutive integer tails, gives
\eqref{eq:JP-general-even-layers}.

For the tail, use the factor sequence and path formula of
\cite[Eq.~(2.10)]{BranquinhoDiazFoulquieLimaManas2026JAT}.
Put \(\mathfrak a_i=\alpha_i+1\) and extend
\(\mathfrak a_{i+p}=\mathfrak a_i+1\).  In the block
\(c_{(p+1)(pm+k)+i}\), \(0\le k<p\), \(0\le i\le p\),
after cancellation the factor that determines the sign is
\({m+\mathfrak a_{k+1}}\) for \({i=0}\) and \({m+\mathfrak a_{k+i+1}-\mathfrak a_i}\) for \({1\le i\le p}\).
All other factors are positive. With the convention \(c_t=0\) for
integers \(t<0\), the path formula reads
\[
 b_N^{(j)}=\sum_{p\ge\ell_0>\cdots>\ell_j\ge0}
 \prod_{r=0}^j c_{(p+1)(N-j+r)+\ell_r-p},
 \qquad N\ge j.
\]
Suppose \(N=p(M+1)+d\), \(d\ge0\).
If \(\ell_r=p\), necessarily \(r=0\), and the corresponding
factor is an upper factor with positive sign-bearing term.
Otherwise write
\({t=N-j+r-1=pm+k}\) and \({i=\ell_r+1}\).
Since \(\ell_r\ge j-r\), one has \(t\ge pM\).
If \(m\ge M+1\), positivity follows from
\(\max\mathfrak a_i-\min\mathfrak a_i<M+1\).
If \(m=M\), then \(k=p+d-j+r-1\), so
\({k+i+1=p+d-j+r+\ell_r+1\ge p+1}\).
Consequently the cyclic extension contributes one unit, and the
sign-bearing term is \(M+1+\mathfrak a_s-\mathfrak a_i>0\).
This proves positivity of every path for \(N\ge p(M+1)\), including
the first row of the asserted tail.

Finally, the zeros of consecutive monic polynomials strictly interlace
in \((0,1)\) \cite{FidalgoMedinaMinguez2013,JP}. Write the zeros of
\(P_N\) as \(\lambda_1<\cdots<\lambda_N\), and those of
\(P_{N+1}\) as \(\mu_1<\cdots<\mu_{N+1}\). For \(N\ge1\),
partial fractions give
\[
 \frac{P_{N+1}(x)}{P_N(x)}
 =x-b_N^{(0)}-\sum_{j=1}^N\frac{c_j}{x-\lambda_j},
 \qquad c_j=-\frac{P_{N+1}(\lambda_j)}{P_N'(\lambda_j)}>0.
\]
Comparison with the recurrence at infinity gives
\(b_N^{(1)}=\sum_jc_j>0\). Comparing the next-to-leading polynomial
coefficients gives
\({b_N^{(0)}=\mu_1+\sum_{j=1}^N(\mu_{j+1}-\lambda_j)>0}\).
For \(N=0\), the main-diagonal entry is the single zero of \(P_1\),
again positive; there is no active subdiagonal entry. These observations
leave exactly \eqref{eq:JP-general-finite-head}.
\end{proof}

\paragraph{Three weights.}

Put \(a=\min_i\alpha_i+1\), \(G=\gamma+1\).  For \(m,R\in\mathbb N\)
and \(0<u,v<1\), define
\begin{align}
 Q_0(R)
 &=
 \frac{(m-R+u)(m-R+v)(R+a-1)
 (4R+m+a+u+G-4)_4}
 {(R+u-v)(R+m+u)(R+m+a+u-1)
 (4R+a+G-4)_4},
 \label{eq:JP-p3-Q0}\\
 Q_1(R)
 &=
 \frac{(m-R+u)(m-R+v)(R+a-1)
 (4R+m+a+v+G-3)_4}
 {(R-u+v)(R+m+v)(R+m+a+v-1)
 (4R+a+G-3)_4},
 \\
 Q_2(R)
 &=
 \frac{(m-R+u)(m-R+v)R(R+a-1)
 (4R+m+a+u+G-1)_4}
 {(R+1+u-v)(R+1)(R+m+u+1)(R+m+a+u)
 (4R+a+G-2)_4}.
 \label{eq:JP-p3-Q2}
\end{align}

\begin{theorem}[Exact three-weight classification]
\label{thm:JP-p3-entrywise-classification}
For the Jacobi--Pi\~neiro weights \(x^{\alpha_i}(1-x)^\gamma\) with \(p=3\) and \(q=1\), assume \(\gamma>-1\), \(\alpha_i>-1\) for every \(i\), and \(\alpha_i-\alpha_j\notin\mathbb Z\) for \(i\ne j\).
The recurrence matrix \(T\) is strictly positive in every position permitted by its
bandwidth if and only
if one of the following mutually exclusive alternatives holds.
\begin{enumerate}
\item The exponents satisfy \({\max_i\alpha_i-\min_i\alpha_i<1}\).
The labels may occur in any order.
\item The unique minimum is \(\alpha_2=a-1\). For some \(m\ge1\)
and \(0<u,v<1\), the other exponents are \({\alpha_1=a+m-1+u}\)
and \({\alpha_3=a+m-1+v}\). The test on \(Q_0\) requires
\({Q_0(R)<1}\) for \({1\le R\le \max\{1,\lfloor m/2\rfloor\}}\).
The test on \(Q_1\) requires \({Q_1(R)<1}\) for \({1\le R\le \lfloor m/2\rfloor}\).
\item The unique minimum is \(\alpha_3=a-1\). For some \(m\ge1\)
and \(0<u,v<1\), the other exponents are \({\alpha_1=a+m-1+u}\)
and \({\alpha_2=a+m-1+v}\). The test on \(Q_1\) requires
\({Q_1(R)<1}\) for \({1\le R\le \lfloor m/2\rfloor}\).
The test on \(Q_2\) requires \({Q_2(R)<1}\) for \({1\le R\le \lfloor(m-1)/2\rfloor}\).
\end{enumerate}
An interval with upper endpoint zero is empty; nonresonance excludes
\(u=v\).
\end{theorem}

\begin{proof}
The even-layer condition gives either the central region, or one minimum
and two exponents in the same shifted unit interval.  For later use, the
initial extreme coefficients have the following explicit form, valid for
\(1\le n\le p\):
\begin{equation}
\label{eq:JP-initial-extreme-selfcontained}
 b_n^{(n)}=
 \frac{(\alpha_1+1)(\gamma+1)_n
       \prod_{i=2}^n(1+\alpha_1-\alpha_i)}
 {(\alpha_1+\gamma+2)_n
  (\alpha_1+\gamma+n+1)(\alpha_1+\gamma+n+2)
  \prod_{i=2}^n(\alpha_i+\gamma+n+1)}.
\end{equation}
To verify this identity, write \(P_n(x)=\sum_{k=0}^n c_kx^k\), with
\(c_n=1\), and set
\({\mathfrak q_n(s)\coloneq\sum_{k=0}^n c_k \frac{(s+1)_k}{(s+\gamma+2)_k}}\).
The numerator over the common denominator \((s+\gamma+2)_n\) has
degree at most \(n\) and zeros \(\alpha_1,\ldots,\alpha_n\), by
the first \(n\) beta moment conditions. At
\(s=-\gamma-n-1\), only the term \(c_n\) contributes to this
numerator, giving \((-1)^n(\gamma+1)_n\). Thus
\[
\mathfrak q_n(s)=
\frac{(\gamma+1)_n\prod_{i=1}^n(s-\alpha_i)}
{(s+\gamma+2)_n\prod_{i=1}^n(\alpha_i+\gamma+n+1)}.
\]
Integrating the recurrence against the first weight leaves
\(b_n^{(n)}=(\alpha_1+1)\mathfrak q_n(\alpha_1+1)/(\alpha_1+\gamma+2)\),
which gives \eqref{eq:JP-initial-extreme-selfcontained}.
The empty products have value one. In particular, \(b_2^{(2)}\)
excludes the first label as the minimum in a shifted region.
In the central region \(b_2^{(2)}>0\), and the sharp cutoff already
proved makes every row \(N\ge3\) positive.  Together with
\(b_N^{(0)},b_N^{(1)}>0\), this proves the central alternative for all
six label orders.

In either remaining shifted region, \(b_2^{(2)}>0\), and the extreme
subdiagonal is positive.  Substitution in the explicit recurrence formula
\cite[Corollary~2.2]{BranquinhoDiazFoulquieManas2025Classical} gives
\[
\begin{array}{c|cc}
\alpha_2\text{ minimal}
 &\operatorname{sgn}b_{3R}^{(2)}=\operatorname{sgn}(1-Q_0(R))
 &\operatorname{sgn}b_{3R+1}^{(2)}=\operatorname{sgn}(1-Q_1(R))\\[2pt]
\alpha_3\text{ minimal}
 &\operatorname{sgn}b_{3R+1}^{(2)}=\operatorname{sgn}(1-Q_1(R))
 &\operatorname{sgn}b_{3R+2}^{(2)}=\operatorname{sgn}(1-Q_2(R)).
\end{array}
\]
The recurrence multipliers in this table are positive for \(R\ge1\).
To see how \(Q_0\) arises, put \(n(z)\coloneq(z+R)\prod_{h=1}^3(z-\alpha_h+R)\),
\(d_k(z)\coloneq(z+G+4R+k-3)_4\), and \(f\coloneq n/d_0\).
When \(\alpha_2\) is minimal, substitution gives \(f(\alpha_2)/f(\alpha_1)=Q_0(R)\).
Hence \([\alpha_2,\alpha_1]f=f(\alpha_1)(1-Q_0(R))/(\alpha_1-\alpha_2)\).
Here \(\alpha_1-\alpha_2=m+u>0\), and the factors of \(f(\alpha_1)\)
are positive since \(R\ge1\) and \(R+u-v>0\). This gives the first sign in the table.

Write \(Q_j=N_j/D_j\) with the factored numerators and positive
denominators above. Seven polynomial identities certify the signs of
\(H_j\coloneq D_j-N_j\) beyond the finite tests. For \(M,K\in\Nzero\),
the pairs \((m,R)\) for \(H_0\) are \((2M,M+1+K)\),
\((2M+3,M+2+K)\) and \((1,2+K)\). For \(H_1\) take
\((2M,M+1+K)\) and \((2M+1,M+1+K)\). For \(H_2\) take
\((2M+2,M+1+K)\) and \((2M+1,M+1+K)\). With \(m\ge1\)
these ranges exhaust the indices strictly above the respective cutoffs.

The two remaining identities give the missing residue classes. When \(\alpha_2\) is minimal,
take \(x=\alpha_3\) and \(y=\alpha_1+1\). The sign of \(b_{3R+2}^{(2)}\)
is that of \(n(y)d_2(x)-n(x)d_2(y)\), since \(y-x=1+u-v>0\).
When \(\alpha_3\) is minimal, take \(x=\alpha_1\) and \(y=\alpha_2\).
The sign of \(b_{3R}^{(2)}\) is that of
\((n(x)d_0(y)-n(y)d_0(x))/(x-y)\), a polynomial by divisibility.
Both products \(d_k(x)d_k(y)\) and both recurrence prefactors are
positive. In these two identities take \(m=M+1\) and \(R=K+1\).

For each of the nine polynomials substitute \(u=U/(1+U)\) and
\(v=V/(1+V)\) and clear the corresponding powers of \(1+U\) and
\(1+V\). \certpdf{1}{Certificate~A.1 (pp.~1--2)} gives the coefficient rule and,
for each expansion, the number of nonzero coefficients, their minimum and the value
at \(M=K=0\), \(a=G=U=V=1\). The accompanying program regenerates the coefficients
from the factored expressions above. Each minimum and each of the nine values
is strictly positive.
Thus each expansion has a positive monomial independent of \(M,K\).
It is strictly positive for \(a,G,U,V>0\) even when \(M=0\) or
\(K=0\). This proves the two residue signs and \(Q_j(R)<1\) throughout
the seven ranges. The remaining inequalities are exactly those in
the statement.
\end{proof}

\begin{remark}[Entries versus the prescribed factorization]
For the Jacobi--Pi\~neiro weights \(x^{\alpha_i}(1-x)^\gamma\) with \(p=3\) and \(q=1\), assume \(\gamma>-1\), \(\alpha_i>-1\) for every \(i\), and \(\alpha_i-\alpha_j\notin\mathbb Z\) for \(i\ne j\).
The prescribed cyclic factors are positive exactly when
\({\alpha_1<\alpha_2<\alpha_3<\alpha_1+1}\).
These parameters form a strict subset of those for which every active entry of the recurrence is positive.  In particular,
\begin{equation}
 \label{eq:JP-p3-exterior-point}
 (\alpha_1,\alpha_2,\alpha_3)
 =\left(\frac25,-\frac45,\frac35\right)
\end{equation}
gives an entrywise-positive recurrence for every \(\gamma>-1\), although
the prescribed factorization has negative entries.
At the point \eqref{eq:JP-p3-exterior-point}, the only remaining
inequality is \(Q_0(1)<1\), where
\({Q_0(1)=\frac1{154}\frac{(\gamma+12/5)_4}{(\gamma+6/5)_4}}\).
Each of its four factor ratios decreases with \(\gamma>-1\), and its
limit as \(\gamma\downarrow-1\) is \(17/88<1\).
Thus the asserted positivity holds for the entire interval
\(\gamma>-1\).
\end{remark}

\paragraph{Four weights.}

Let \(\beta_1<\cdots<\beta_4\) be the increasing rearrangement, put
\(M=\lfloor\beta_4-\beta_1\rfloor\), and extend the labelled exponents by
\(\widetilde\alpha_{i+4}=\widetilde\alpha_i+1\).  For \(N=4R+k\),
\(0\le k\le3\), define
\begin{equation}
 \label{eq:JP-p4-F}
 F_{R,k}^{(j)}(z)
 =
 \frac{(z+R)\prod_{\nu=1}^4(z-\alpha_\nu+R)}
 {(z+\gamma+5R+k-j)_{j+2}}.
\end{equation}
Form the divided difference
\([x_0,\ldots,x_d]f\coloneq\sum_\nu f(x_\nu)/\prod_{\mu\ne\nu}(x_\nu-x_\mu)\)
at generic parameters and extend the resulting rational function in the
parameters. For \(N=3\) and \(j=2\) its value throughout the admissible
domain is \([\alpha_1+1,\alpha_2+1]g\), where
\(g(z)\coloneq z\prod_{\nu=1}^3(z-\alpha_\nu)/(z+\gamma+1)_4\).

\begin{theorem}[Finite four-weight criterion]
\label{thm:JP-p4-finite-criterion}
For the Jacobi--Pi\~neiro weights \(x^{\alpha_i}(1-x)^\gamma\) with \(p=4\) and \(q=1\), assume \(\gamma>-1\), \(\alpha_i>-1\) for every \(i\), and \(\alpha_i-\alpha_j\notin\mathbb Z\) for \(i\ne j\).
The recurrence matrix \(T\) is strictly positive in every position permitted by its
bandwidth if and only
if the following conditions hold.
\begin{enumerate}
\item Either \(M=0\), or, for \(m=M\ge1\), \(h>-1\), the ordered exponents
have the form
\begin{equation}
 \label{eq:JP-p4-split}
 (\beta_1,\beta_2,\beta_3,\beta_4)
 =(h,h+u_2,h+m+u_3,h+m+u_4),
\end{equation}
where
\({0<u_2<u_3<u_4<1}\) or \({0<u_3<u_4<u_2<1}\).
\item
\begin{equation}
 \label{eq:JP-p4-label}
 \alpha_2,\alpha_3,\alpha_4<\alpha_1+1.
\end{equation}
\item For \(N=4R+k\),
\[
 [\widetilde\alpha_{k+1},\widetilde\alpha_{k+2},\widetilde\alpha_{k+3}]F_{R,k}^{(2)}>0\quad(3\le N\le4M+3),\qquad
 [\widetilde\alpha_{k+1},\widetilde\alpha_{k+2}]F_{R,k}^{(3)}>0\quad(4\le N\le4M+3).
\]
\end{enumerate}
The main diagonal and first subdiagonal are positive throughout
the admissible domain.  In the central region
\(M=0\), the tests hold for all \(24\) assignments of the labels.
\end{theorem}

\begin{proof}
The even-layer condition first forces
\(\beta_4-\beta_3<1\), then
\(\lfloor\beta_3-\beta_2\rfloor=\lfloor\beta_4-\beta_2\rfloor\).
Applied at \(\beta_1\), it forces
\(\beta_2-\beta_1<1\) and
\(\lfloor\beta_3-\beta_1\rfloor=
\lfloor\beta_4-\beta_1\rfloor=M\).
Writing the resulting exponents as in \eqref{eq:JP-p4-split}, the
condition at \(\beta_2\) says precisely that \(u_2\) lies outside
\((u_3,u_4)\).  This gives the two simplices; the case
\(M=0\) is the central region.

Successive use of \eqref{eq:JP-initial-extreme-selfcontained} for
\(n=2,3,4\) gives \eqref{eq:JP-p4-label}, and also proves that the
initial coefficients omitted from the divided-difference tests are
positive under that condition.  The main diagonal and first subdiagonal are
positive by Proposition~\ref{prop:JP-general-p-extreme}.

The recurrence formula
\cite[Corollary~2.2]{BranquinhoDiazFoulquieManas2025Classical} gives
\({b_{4R+k}^{(j)}=A_{R,k}^{(j)} [\widetilde\alpha_{k+1},\ldots,\widetilde\alpha_{k+5-j}]F_{R,k}^{(j)}}\),
where the multiplier has the explicit expression
\begin{equation}
\label{eq:JP-p4-positive-prefactor-explicit}
 A_{R,k}^{(j)}=
 \frac{(\widetilde\alpha_{k+1}+\gamma+5R+k+1-j)
       (\gamma+4R+k+1-j)_j
       \prod_{\nu=1}^4(\alpha_\nu+\gamma+4R+k+1-j)_j}
 {\prod_{h=6+k-j}^{5+k}
   (\widetilde\alpha_h+\gamma+5R+k-j)
  \prod_{h=k+1}^{k+4}
   (\widetilde\alpha_h+\gamma+5R+k+1-j)_j}.
\end{equation}
Every factor in \eqref{eq:JP-p4-positive-prefactor-explicit} is
positive in the stated ranges. For \(R\ge1\), \(5R+k-j\ge2\), so
the denominator of \(F_{R,k}^{(j)}\) is positive at every node.
For \(R=0\) the only test has \(N=3\) and \(j=2\).
Here \(F_{0,3}^{(2)}(z)=(z-\alpha_4)g(z)\). At generic parameters
the summand at \(\alpha_4\) vanishes and the factor \(z-\alpha_4\)
cancels in the other two summands, giving \([\alpha_1+1,\alpha_2+1]g\).
The two nodes are distinct and positive, so this expression is regular
also when \(\alpha_4+\gamma+1=0\). Thus each test gives the sign of
its recurrence coefficient. Proposition~\ref{prop:JP-general-p-extreme}
gives positivity in the remaining rows
\begin{equation}
\label{eq:JP-p4-tail}
N\ge4(M+1).
\end{equation}

When \(M=0\), the only extra coefficient before the tail is
\(b_3^{(2)}\). The factors containing \(\alpha_4\) cancel from
\eqref{eq:JP-p4-positive-prefactor-explicit} as well. The resulting
coefficient is the three-weight \(b_3^{(2)}\) for the first three
labels, already proved positive in the central region. This proves the
final assertion for every assignment of the four labels.
\end{proof}

\begin{proposition}[A certified noncentral point]
\label{prop:JP-p4-exterior-point}
For \(q=1\), take the four Jacobi--Pi\~neiro weights \(x^{\alpha_i}(1-x)^\gamma\) with
\({(\alpha_1,\alpha_2,\alpha_3,\alpha_4)=(2/5,-4/5,3/5,-7/10)}\).
Every entry of the recurrence matrix permitted by its bandwidth is strictly positive for every \(\gamma>-1\).
\end{proposition}

\begin{proof}
The increasing rearrangement is \((-4/5,-7/10,2/5,3/5)\), so
\(M=1\) and the affine conditions of
Theorem~\ref{thm:JP-p4-finite-criterion} hold. For \(G=\gamma+1>0\),
write \(\Delta_{N,j}\) for the divided difference of depth \(j\) in
that theorem. The nine finite inequalities are
\(\Delta_{N,2}>0\) for \(N\in\{3,4,5,6,7\}\) and
\(\Delta_{N,3}>0\) for \(N\in\{4,5,6,7\}\). Substitution of the
labelled exponents in \eqref{eq:JP-p4-F} gives in each case a positive
rational constant times \(P_{N,j}(G)/\prod_{c\in\mathcal D_{N,j}}(G+c/10)\).
\certpdf{2}{Certificate~A.2 (pp.~2--3)} lists the nine constants, the
coefficients of each \(P_{N,j}\) and the shifts \(c\). All are strictly positive. The regular divided difference for \((N,j)=(3,2)\)
is the one specified after \eqref{eq:JP-p4-F}. Thus every finite test
is positive for \(G>0\), and \eqref{eq:JP-p4-tail} supplies every
row \(N\ge8\).
\end{proof}

\subsubsection{General mixed systems}

With several row weights, positivity on the lowest subdiagonal imposes
a parity condition on the gaps between column exponents. Under the
row-parameter hypotheses of the next theorem, the other entries need
only be checked in finitely many initial rows.

Let \(\beta_1<\cdots<\beta_p\) be the increasing rearrangement and put
\({m_{a,b}=\lfloor\beta_b-\beta_a\rfloor}\) and \({M_\alpha=\lfloor\beta_p-\beta_1\rfloor}\).

\begin{theorem}[Parity and finite test for arbitrary \(p,q\)]
\label{thm:Jacobi-like-entrywise-finite-test}
Let \(p\ge1\) and \(q\ge2\). Assume \(a_1<\cdots<a_q\), \(b_1<\cdots<b_q\), and \(a_h\le b_h\) for each \(h\), with \(a_1>-1\) and \(\alpha_i+a_1>-1\) for every \(i\).
Suppose \(a_q<b_1+1\) and \(\alpha_i-\alpha_j\notin\mathbb Z\) for \(i\ne j\). For \(N=pR+k\), \(R\ge1\) and \(k\in\{0,\ldots,p-1\}\),
\begin{equation}
 \label{eq:Jacobi-like-entrywise-extreme-sign}
 \operatorname{sgn}T_{pR+k,pR+k-p}
 =\operatorname{sgn}\prod_{i\ne k+1}
 (R+\alpha_{k+1}-\alpha_i).
\end{equation}
The extreme subdiagonal is positive exactly when
\begin{equation}
 \label{eq:Jacobi-like-entrywise-even-layers}
 \#\{b>a:m_{a,b}=h\}\quad\text{is even for every \(a\) and \(h\ge1\)}.
\end{equation}
Every active entry is positive in every row
\({N\ge p(M_\alpha+1)}\).
Consequently, entrywise positivity is equivalent to
\eqref{eq:Jacobi-like-entrywise-even-layers} and the finitely many inequalities
\({T_{N,M}>0}\) for \({0\le N<p(M_\alpha+1)}\) and \({\max\{0,N-p+1\}\le M\le N+q-1}\).
\end{theorem}

\begin{proof}
The unique extreme path multiplies all \(p\) lower-factor signs in
\eqref{eq:Jacobi-like-entrywise-lower-sign}. One of their factors is
\(R>0\), corresponding to equal exponent labels; the other \(p-1\)
factors are those displayed in
\eqref{eq:Jacobi-like-entrywise-extreme-sign}. This gives
\eqref{eq:Jacobi-like-entrywise-extreme-sign} and the same layer-parity
argument as Proposition~\ref{prop:JP-general-p-extreme}.  In a path from
row \(N=pR+t\), a lower factor used after \(r\) previous falls has sign
\(R+\alpha_{k+t-r}-\alpha_k\).  Here \(r\le k-1\), so \(k+t-r\ge1\); reducing this index
to \(1,\ldots,p\) adds a nonnegative integer to its exponent.
Thus its sign-bearing expression is bounded below by
\(R+\min_i\alpha_i-\max_i\alpha_i>0\) when
\(R\ge M_\alpha+1\). The grouped upper block is positive by the lemma.
Thus every active entry has a positive path after the stated cutoff,
leaving exactly the finite list of initial rows above.
\end{proof}

\begin{corollary}[Increasing column exponents]
Let \(p\ge1\) and \(q\ge2\), with \(-1<a_1<\cdots<a_q\), \(b_1<\cdots<b_q\), and \(a_h\le b_h\) for each \(h\).
Assume \(\alpha_1<\cdots<\alpha_p<\alpha_1+1\), \(\alpha_1+a_1>-1\), and \(a_q<b_1+1\).
Every active entry of \(T\) is strictly positive.
\end{corollary}

For a concise generic criterion outside
\eqref{eq:Jacobi-like-entrywise-row-closure}, assume that there are no
zero--pole cancellations, exclude
\(a_r-b_j\in\mathbb Z_{>0}\), and put
\({\mathfrak c_j^\infty=\sum_{r=1}^q\max\{0,\lfloor a_r-b_j\rfloor\}}\).
For the successive Newton zeros set
\({A_{qd+\ell}=d+a_\ell}\). The corresponding pole is \({B_{qd+\ell}=d+b_{\ell+1}}\) for \({\ell<q}\) and \({B_{qd+q}=d+b_1+1}\) for \({\ell=q}\).
Define
\({C(s,N)= \#\{(i,r):1\le r\le i\le N-1,\ A_{s+r}>B_{s+i}\}}\), and put
\begin{equation}
 \label{eq:Jacobi-like-entrywise-crossing-count}
\mathfrak c(s,N)\coloneq C(s,N+1)-C(s,N)
=\#\{1\le r\le N:A_{s+r}>B_{s+N}\}.
\end{equation}

\begin{proposition}[Finite reduction beyond \(a_q<b_1+1\)]
\label{prop:Jacobi-like-entrywise-row-parity}
Let \(p\ge1\) and \(q\ge2\). Assume \(a_1<\cdots<a_q\), \(b_1<\cdots<b_q\), and \(a_h\le b_h\) for each \(h\), with \(a_1>-1\) and \(\alpha_i+a_1>-1\) for every \(i\).
Suppose \(\alpha_i-\alpha_j\notin\mathbb Z\) for \(i\ne j\). Assume there are no zero--pole cancellations and
\(a_h-b_j\notin\mathbb Z_{>0}\) for every \(h,j\).
If \(\mathfrak c_j^\infty=\sum_{h=1}^q\max\{0,\lfloor a_h-b_j\rfloor\}\) is even for every \(j\), then all active entries of \(T\) are positive
for every row \(N\ge N_*\), where an explicit sufficient cutoff is
\({N_*=p+\max\{q(K+1)+1,\,p(M_\alpha+1)\}}\) with \({K=\max\{0,\lfloor a_q-b_1\rfloor\}}\).
Hence entrywise positivity is decided by the finite list of active
entries in rows \(0\le N<N_*\). This cutoff need not be optimal.
Evenness is sufficient to make all rows after
the cutoff positive; it is not asserted to be necessary for the grouped
product.
\end{proposition}

\begin{proof}
Applied to every cyclic tail of the node sequence, the solid-minor identity
\eqref{eq:Jacobi-like-cyclic-Newton-solid-minor} and the exclusion of
positive-integer zero--pole coincidences make all required leading minors
nonzero.  The triangular connection \(\mathcal F=\mathcal C\mathcal G\)
transfers this nonvanishing to the original system, so its ordinary
Gauss--Borel factorization exists. The intermediate Newton factorizations
used below exist by the same solid-minor formula.
The eventual sign calculation is uniform in the cyclic shifts.
At a pole \(B_{qd+\ell}\), a crossing corresponds to
\(a_r-b_j>t\) for an integer \(t\ge1\), where \(j=\ell+1\)
if \(\ell<q\) and \(j=1\) otherwise. The ordering excludes
crossings within the same cycle when \(\ell<q\); the closing pole
has the extra shift by one. Every crossing has \(t\le K\).
Once \(d\ge K+1\), none of the crossing numerator indices is
removed by an initial shift \(0\le s\le q\). Therefore
\({\mathfrak c(s,N)=\mathfrak c^\infty_{[s+N+1]_q}}\) for \({N\ge q(K+1)+1}\) and \({0\le s\le q}\),
where \([v]_q\in\{1,\ldots,q\}\) denotes the cyclic label.
The solid-minor cross-ratio now gives
\({\operatorname{sgn}(U_s^{\mathcal G})_{N,N} =(-1)^{\mathfrak c^\infty_{[N+s]_q}+\mathfrak c^\infty_{[N+s+1]_q}}}\).
The exact lower normalizers have sign
\((-1)^{qv+j-\mathfrak c_j^\infty}\) at \(N=qv+j-1\) whenever \(v\ge K\):
their sign-bearing product is
\(\prod_r\prod_{t=1}^v(a_r-b_j-t)\), and precisely \(\mathfrak c_j^\infty\)
of these factors are positive. The additional affine alpha difference
in a lower entry at \((N+1,N)\) is positive for
\(N\ge p(M_\alpha+1)\). Thus, when all \(\mathfrak c_j^\infty\) are even,
the lower entries are positive for
\(N\ge\max\{qK,p(M_\alpha+1)\}\), and every Newton upper
factor is positive in rows \(N\ge q(K+1)+1\).

The grouped Jacobi upper factor satisfies
\(W=D_0W^{\mathcal G}D_0^{-1}\), with \(D_0\) positive diagonal,
by the same algebraic connection identity as in
Lemma~\ref{lem:Jacobi-like-entrywise-lower-normalizers}; that identity
only requires the nonzero pivots established above.
In \(T=L_1\cdots L_pW\), a path starting in row \(N\) falls at
most \(p\) times before entering \(W\). Every lower entry used has
column at least \(N-p\), and the row entering the upper product is
at least \(N-p\). The stated \(N_*\) places every factor on each
such path in its positive range. Every active band position admits a
path, proving the assertion.
\end{proof}

\begin{example}[Entrywise positivity outside the BTP region]
For
\({p=2}\), \({q=3}\), \({\boldsymbol\alpha=(-1/6,1/6)}\),
and
\begin{equation}
 \label{eq:Jacobi-like-entrywise-q3-exterior-point}
 \boldsymbol a=\left(0,\frac{31}{20},\frac85\right),
 \qquad
 \boldsymbol b=\left(\frac12,2,3\right),
\end{equation}
one has \((\mathfrak c_1^\infty,\mathfrak c_2^\infty,\mathfrak c_3^\infty)=(2,0,0)\), although \(a_3>b_1+1\). Here
\(K=1\), \(M_\alpha=0\), and
\(N_*=2+\max\{7,2\}=9\). Proposition
\ref{prop:Jacobi-like-entrywise-row-parity} proves positivity in every
row \(N\ge9\). The nine preceding rows can be checked without
evaluating Gamma functions: divide column \(pv+i-1\) of the moment
matrix by \(R(\alpha_i+1)>0\). Its entry in row \(qu+j-1\) becomes
\[
 \frac{1}{\alpha_i+1+u+v+b_j}
 \prod_{h=1}^q\frac{(\alpha_i+1+a_h)_{u+v}}
 {(\alpha_i+1+b_h)_{u+v}}.
\]
This positive column scaling leaves the unit lower factor \(\mathcal L\), and
hence \(T=\mathcal L^{-1}\Lambda_q\mathcal L\), unchanged. Substitution of these rational
entries gives the following minima over each row's permitted band:
\[
\begin{array}{c|c@{\qquad}c|c}
 N&\min_M T_{N,M}&N&\min_M T_{N,M}\\ \hline
 0&10439/54740&5&398470687252428/6342825267716027\\
 1&281853/10701670&6&865775223/259149027737600\\
 2&1127412/1049707925&7&16255547451/6334142412500\\
 3&6209811/682000000000&8&125484267863562/1173149644166885\\
 4&275319/62968750&&
\end{array}
\]
Thus every row before the cutoff is positive as well, and \(T\) is strictly
positive in its band. In
addition,
\(\mathfrak c(0,N)=2\) for positive multiples of three and \(\mathfrak c(0,N)=0\)
otherwise. At a closing pole the two crossings come from the last
complete cycle's \(a_2,a_3\); neither nonclosing pole has a crossing.
For these parameters, exact elimination in
\eqref{eq:Jacobi-like-upper-initial-minor} with \(s=2\) gives
\(\mathcal I^+_{2,N}>0\) for \(1\le N<50\) and
\(\mathcal I^+_{2,50}<0\). Thus this family of initial minors detects
the failure of BTP at order fifty, although every active transition
is positive after the normalization of
Corollary~\ref{cor:Jacobi-like-entrywise-positive-normalization}.
\end{example}

\begin{example}[BTP with negative prescribed Christoffel factors]
\label{ex:Jacobi-like-BTP-without-prescribed-PBF}
Take
\({p=2}\), \({q=3}\), \({\boldsymbol\alpha=(0,1/2)}\), \({\boldsymbol a=(0,3/2,7/4)}\), and \({\boldsymbol b=(1,5/2,11/4)}\).
These strict, noncanceling data satisfy \(a_3<b_1+1\), so
Theorem~\ref{thm:Jacobi-like-BTP-region} makes \(T\) BTP and,
in particular, strictly positive in its band. However, the prescribed
upper factors satisfy
\({(U_1)_{2,2}=-102/49}\) and \({(U_2)_{2,2}=-1985/836}\).
These values follow from
\eqref{eq:Jacobi-like-upper-factor-minor-cross-ratio} using the rational
moments
\[
 \mathscr M_{3u+j-1,\,2v+i-1}
 =\frac{1}{s(s+\frac32)(s+\frac74)(s+b_j)},
 \qquad s=u+v+\alpha_i+1.
\]
Thus the exact BTP region contains matrices whose prescribed
Christoffel chain is not positive, already for \(q=3\). Nevertheless,
Theorem~\ref{thm:Jacobi-Newton-PBF} supplies a full alternative PBF.
The three global limits are evaluated in
Proposition~\ref{prop:Jacobi-BTP-exact-limits} below.
\end{example}

\begin{proposition}[Exact limits for the alternative PBF example]
\label{prop:Jacobi-BTP-exact-limits}
Take \(p=2\), \(q=3\), \(\boldsymbol\alpha=(0,1/2)\),
\(\boldsymbol a=(0,3/2,7/4)\) and \(\boldsymbol b=(1,5/2,11/4)\). Then
the three limits are
\({\kappa^-_{1,\infty}=3/56}\), \({\kappa^+_{1,\infty}=35/6}\), and \({\kappa^+_{2,\infty}=8415/1484}\).
Thus all three prefix bounds are attained, although the prescribed
upper Christoffel factors are not positive.
\end{proposition}

\begin{proof}
The factors give
\({(L_1)_{1,0}=3/56}\), \({(\mathsf N_1)_{0,1}=35/6}\), \({(\mathsf N_1)_{1,2}=2805/98}\), and \({(\mathsf N_2)_{0,1}=49/34}\).
Theorem~\ref{thm:Jacobi-all-exact-limits} identifies all three limits
with their prefix ratios. The first two are the initial entries above;
the third is
\[
 \frac{(\mathsf N_1)_{1,2}(\mathsf N_2)_{0,1}}
 {(\mathsf N_1)_{0,1}+(\mathsf N_2)_{0,1}}
 =\frac{(2805/98)(49/34)}{35/6+49/34}=\frac{8415}{1484}.
\]
This uses a formula valid for every Jacobi system in the stated region,
not a numerical extrapolation of the example's finite ratios.
\end{proof}

For increasing column labels, the prescribed region is contained in the
BTP region, which is contained in the region of strict positivity
on the band. The binomial family in Theorem~\ref{thm:common-binomial} makes the
first containment strict for every \(q\ge3\). It becomes
equality for \(q=2\). The exterior example
\eqref{eq:Jacobi-like-entrywise-q3-exterior-point} gives strictness
of the second containment.

\subsection{Connection minors for the prescribed Christoffel factors}
\label{subsec:prescribed-positivity}

The necessity argument in Theorem~\ref{thm:Jacobi-like-PBF-region}
compares the Newton and Christoffel factorizations of the same upper
block. The minors of their signed inverse columns recover the minors
of the finite connection matrix formed from its first columns.

\begin{lemma}[Signs of minors of inverse final products]\label{lem:prescribed-kernel}
Let \(A_1,\ldots,A_r\) be unit lower bidiagonal matrices with strictly positive subdiagonals \(\ell_s(n)\), \(n\ge1\).
Put \(\Sigma\coloneq\diag[(-1)^n]_{n\ge0}\) and
\(\mathcal R_j(n)\coloneq[\Sigma(A_{j+1}\cdots A_r)^{-1}\Sigma]_{n,0}\) for \(0\le j<r\).
For every increasing $k$-element row set $I$ and column set
$K\subset\{0,\ldots,r-1\}$,
\begin{equation}\label{eq:prescribed-kernel-sign}
 (-1)^{k(k-1)/2}\det\mathcal R[I,K]\ge0.
\end{equation}
No asymptotic hypothesis on the positive entries is required.
\end{lemma}

\begin{proof}
Put $\mathfrak A_s(n)=\prod_{t=1}^n \ell_s(t)$ and
$X_s(n)=\mathfrak A_s(n)/\mathfrak A_{s+1}(n)$, with all empty products one. Multiplication
of bidiagonal inverses gives \({\mathcal R_j(n)=\mathfrak A_r(n)f_{j,r-1}(n)}\),
where \({f_{j,j}(n)=1}\) and
\({f_{j,m}(n)=\sum_{t=0}^n X_m(t)f_{j,m-1}(t)}\) for \(j<m\).
These sums have a planar path interpretation. Use vertices $(t,h)$,
$0\le t\le\max I$, $0\le h<r$, with horizontal edges to the right of
weight one and vertical edges $(t,h-1)\to(t,h)$ of weight $X_h(t)>0$.
The path sum from $(0,j)$ to $(n,r-1)$ is $f_{j,r-1}(n)$: the times
of successive vertical edges are weakly increasing. Along the boundary,
the sources in decreasing $j$ order and the sinks in increasing $n$
order are compatible. The Lindstr\"om--Gessel--Viennot determinant
formula \cite{Lindstrom1973,GesselViennot1985} is therefore a sum of nonnegative
weights after the chosen columns are reversed. In its determinant expansion,
intersecting path families cancel in pairs by exchanging the two paths after
their first intersection. For the remaining disjoint families, planarity
forces precisely this reversed source order. Reversing $k$ columns
has sign $(-1)^{k(k-1)/2}$, and the row factors $\mathfrak A_r(n)$ are positive.
This proves \eqref{eq:prescribed-kernel-sign}.
\end{proof}

\begin{proposition}[A necessary condition for two positive factorizations]\label{prop:prescribed-transition}
Let \(L=A_1\cdots A_r=\widetilde A_1\cdots\widetilde A_r\), where all factors are unit lower bidiagonal with strictly positive subdiagonals.
Write \(\ell_s(t)=(A_s)_{t,t-1}\). For each \(1\le s<r\), assume
\(\prod_{t=1}^n\frac{\ell_s(t)}{\ell_{s+1}(t)}\sim c_s n^{\beta_s-1}\) as \(n\to\infty\), with \(c_s,\beta_s>0\). Put
\({H_j=A_1\cdots A_j}\) and \({Z_{i,j}=(-1)^i(H_j)_{i,0}}\) for \({0\le i,j<r}\),
and define $\widetilde Z$ analogously, with $H_0=\widetilde H_0=I$.
The matrix \(K=Z^{-1}\widetilde Z\) expresses the columns of \(\widetilde Z\) in the basis formed by the columns of \(Z\). It is upper triangular and totally nonnegative.
\end{proposition}

\begin{proof}
Both triangular matrices $Z,\widetilde Z$ have nonzero diagonal;
the signs of both diagonals are $(-1)^i$. Thus $K$ has positive
diagonal. With $\mathcal Q\coloneq\Sigma L^{-1}\Sigma$, cancellation of the first $j$ factors
gives
\({\mathcal R=\mathcal Q[:,\{0,\ldots,r-1\}]Z}\) and \({\widetilde{\mathcal R}=\mathcal R K}\).
Put $\mathcal I_{k,n}=\{n,\ldots,n+k-1\}$ and $\mathcal C_k^{(0)}=\{0,\ldots,k-1\}$.
The determinant argument in the proof of
Theorem~\ref{thm:regular-prefix-endpoints} makes
$\det\mathcal R[\mathcal I_{k,n},\mathcal C_k^{(0)}]$ eventually nonzero and gives
$\det\mathcal R[\mathcal I_{k,n},H]/\det\mathcal R[\mathcal I_{k,n},\mathcal C_k^{(0)}]\to0$
as $n\to\infty$ for every other $k$-element column set $H$.
Cauchy--Binet therefore implies, for every
$k$-element column set $B$,
\begin{equation}\label{eq:prescribed-flag-limit}
 \lim_{n\to\infty}
 \frac{\det\widetilde{\mathcal R}[\mathcal I_{k,n},B]}
      {\det\mathcal R[\mathcal I_{k,n},\mathcal C_k^{(0)}]}
 =\det K[\mathcal C_k^{(0)},B]\ge0.
\end{equation}
The inequality follows from Lemma~\ref{lem:prescribed-kernel}: numerator and
denominator have the same fixed sign, and the latter is eventually
nonzero. The case $k=r$ follows either in the same way or from the
positive diagonal of $K$.

For clarity, these flag inequalities imply total nonnegativity of $K$.
Transpose it and multiply on the left by the lower Pascal matrix
$(P_\varepsilon)_{i,j}=\binom{i}{j}\varepsilon^{i-j}$, $i\ge j$,
where $\varepsilon>0$. Cauchy--Binet makes every left flag minor of
$P_\varepsilon K^{\mathsf T}$ positive: every term is nonnegative, and the
term using $\mathcal C_k^{(0)}$ is positive because $K$ has positive diagonal. The
triangular initial-minor criterion \cite{GascaPena1993} makes this product
totally nonnegative. Letting $\varepsilon\downarrow0$ proves the claim.
\end{proof}

Write $\mathscr M=\mathcal L\mathcal U$ and $\mathcal G=L_{\mathcal G}U_{\mathcal G}$,
with unit lower factors. Let $D_0=\diag(d_n)_{n\ge0}$, where
$d_n=c_{n\bmod q,n\bmod q}$. Since $\mathscr M=\mathcal C\mathcal G$,
\begin{equation}\label{eq:prescribed-lower-change}
 \mathcal L=\mathcal C L_{\mathcal G}D_0^{-1}.
\end{equation}
Let $\Lambda_s$ remove the first $s$ rows, and write $\mathcal L^{(s)}$ for
the unit lower factor of $\Lambda_s\mathscr M$ whenever it exists. The recurrence
is $T=\mathcal L^{-1}\Lambda_q\mathcal L$. Its full upper block is
$W=(\mathcal L^{(q)})^{-1}\Lambda_q\mathcal L$. Since
$\Lambda_q\mathcal C=\mathcal C\Lambda_q$, equation
\eqref{eq:prescribed-lower-change} and multiplication of the factors for consecutive Newton row shifts give
\({W=D_0V_q\cdots V_1D_0^{-1}}\),
where the Newton factors $V_s$ have positive diagonal and unit
superdiagonal under the present hypotheses. This construction does not require
$C$ to be totally nonnegative. Their diagonal entries are denoted by
$v_s(n)$. Define the positive diagonal matrix
\({P_j=\diag(\prod_{s=1}^jv_s(n))_{n\ge0}}\), with \(P_0=I\),
and put \({\mathsf N_j=D_0P_j^{-1}V_jP_{j-1}D_0^{-1}}\).
Then $W=P_qU$, where $U=\mathsf N_q\cdots\mathsf N_1$ is unit upper triangular.
Thus $U^{\mathsf T}=\mathsf N_1^{\mathsf T}\cdots\mathsf N_q^{\mathsf T}$ is the reference factorization
in Proposition~\ref{prop:prescribed-transition}.

The regularity hypothesis is exactly
\eqref{eq:Jacobi-upper-regular-products}, with
$\beta_s=(p+q)(a_{s+1}-a_s)>0$.

Suppose now that all prescribed upper factors $U_j$ exist and have
positive diagonal and unit superdiagonal. Their product is the same $W$.
Put \({\widehat P_j=\diag(\prod_{s=1}^j(U_s)_{n,n})_{n\ge0}}\)
and \({\widehat{\mathsf N}_j=\widehat P_j^{-1}U_j\widehat P_{j-1}}\).
Then $U=\widehat{\mathsf N}_q\cdots\widehat{\mathsf N}_1$, so the second positive
factorization of $U^{\mathsf T}$ uses $\widehat{\mathsf N}_j^{\mathsf T}$.

For the change-of-basis matrix in Proposition~\ref{prop:prescribed-transition},
restrict the finite matrices to indices in $\{0,\ldots,q-1\}$ and write $D_0^{[q]}\coloneq\diag[d_0,\ldots,d_{q-1}]$,
$\Sigma_q\coloneq\diag[(-1)^i]_{i\in\{0,\ldots,q-1\}}$,
$\lambda_j=P_j(0)$ and $\mu_j=\widehat P_j(0)$.
Multiplying the identities for consecutive row shifts gives
\({(V_j\cdots V_1)_{0,i}=(L_{\mathcal G})_{j,i}}\) and \({(U_j\cdots U_1)_{0,i}=(\mathcal L)_{j,i}}\).
Indeed, the product of the first $j$ factors in reverse order is $(L^{(j)})^{-1}\Lambda_j L$,
and the first row of $(L^{(j)})^{-1}$ is the first coordinate row.
Consequently the two prefix matrices are
\({Z=\Sigma_q(D_0^{[q]})^{-1}L_{\mathcal G}^{\mathsf T}\diag(d_0/\lambda_j)}\) and \({\widehat Z=\Sigma_q \mathcal L^{\mathsf T}\diag(1/\mu_j)}\).
Using \eqref{eq:prescribed-lower-change}, which restricts exactly to the first
$q$ indices, yields
\begin{equation}\label{eq:prescribed-transition-C}
 K=Z^{-1}\widehat Z
   =\diag(\lambda_j/d_0)\,C^{\mathsf T}\,\diag(1/\mu_j).
\end{equation}
Both diagonal multipliers are strictly positive. In fact $d_0=1$ and
\[
 \lambda_j=\prod_{h=1}^j\frac{\zeta_0+a_h}{\zeta_0+b_{h+1}},
 \qquad \mu_j=\frac{\zeta_0+b_1}{\zeta_0+b_{j+1}},
 \qquad 0\le j<q.
\]

\begin{example}[An obstruction missed by corner tests]
Take \(p=1\), \(q=5\), and \(\alpha_1=0\). Choose the row parameters
\({\boldsymbol a=(0,1/10,6/5,7/5,8/5)}\) and \({\boldsymbol b=(1,11/10,11/5,12/5,13/5)}\).
The lower-left corner minor of order \(q-s\) is
\(E_s=\det C[\{s,\ldots,q-1\},\{0,\ldots,q-s-1\}]\),
\(1\le s<q\). Their product formula is derived later in
\eqref{eq:Jacobi-like-corner-minor}. Their values are \({E_1=1/148764}\), \({E_2=1/966966}\),
\({E_3=3/598}\), and \({E_4=5/13}\).
However, the first crossing $a_3>b_1$ gives the negative minor
\({\det C[\{1,2,3\},\{0,1,2\}]=-65/42504}\).
The corresponding limit in \eqref{eq:prescribed-flag-limit} is
$\det K[\{0,1,2\},\{1,2,3\}]=-221/649152$.
Every finite ratio would be nonnegative under a positive prescribed
chain. Thus the flag limit detects the obstruction missed by all four
corner tests. Direct shifted moment determinants also give
$(U_2)_{3,3}=-104719/19859375$. Another full PBF nevertheless exists
by Theorem~\ref{thm:Jacobi-Newton-PBF}.
\end{example}

A prescribed chain can have positive entries through any fixed row while
its connection matrix has a negative minor. Take \(p=1\), \(q=3\), and \(\alpha_1=0\), with
\({\boldsymbol a=(0,1+\varepsilon,3/2)}\) and \({\boldsymbol b=(1,5/3,7/3)}\), where \({0\le\varepsilon<1/2}\).
The inequality \(a_q<b_1+1\) holds throughout this interval. At
\(\varepsilon=0\), deleting \(a_2=b_1=1\) leaves the lists
\((0,3/2)\) and \((5/3,7/3)\). Their first entries satisfy \(0<5/3\),
so Theorem~\ref{thm:Jacobi-like-PBF-region} gives strict positivity
of every active entry of the original prescribed factors. For
\(0<\varepsilon<1/2\), formula~\eqref{eq:Jacobi-like-C-obstruction}
with \(k=2\) gives
\[
 \det C[\{1,2\},\{0,1\}]
 =\frac{(b_1-a_1)(b_1-a_2)(b_3-b_2)}
        {(b_2-a_1)(b_3-a_1)(b_3-a_2)}
 =-\frac{18\varepsilon}{35(4-3\varepsilon)}<0.
\]
For fixed \(M\in\Nzero\), the finitely many shifted moment determinants
in \eqref{eq:Jacobi-like-upper-factor-minor-cross-ratio} for
\(n\in\{0,\ldots,M\}\) depend continuously on \(\varepsilon\)
and are positive at zero. Hence, for all sufficiently small
\(\varepsilon>0\), the diagonal entries \((U_s)_{n,n}\) are
positive for every \(s\in\{1,2,3\}\) and \(n\in\{0,\ldots,M\}\).
The negative minor excludes a full positive prescribed chain by
Theorem~\ref{thm:Jacobi-like-PBF-region}, whereas the Newton factors of
Theorem~\ref{thm:Jacobi-Newton-PBF} remain positive.

\begin{remark}[The mixed Pi\~neiro specialization]
Let \(p,q\ge1\) and take \(\boldsymbol a=\boldsymbol b=\boldsymbol\beta\).
Complete Gamma cancellation gives \(w_j(x)=x^{\beta_j}\) and \(C=I_q\),
as observed by Ma\~nas~\cite[\href{https://arxiv.org/pdf/2608.00788v2\#page=70}{v2, Corollary~9.11}]{ManasMarkov2026}.
If \(\alpha_i+\beta_j>-1\) for every \(i,j\), the moments at \(N=qu+j-1\) and \(M=pv+i-1\) are the Cauchy entries
\(\mathscr M^{\mathrm P}_{N,M}=1/(u+v+\alpha_i+\beta_j+1)\).
Ma\~nas~\cite[Proposition~7.2 and Theorem~7.9]{ManasMarkov2026}
gives the Cauchy construction and the exact positivity region of the
prescribed factors. In the order \(\alpha_1<\cdots<\alpha_p<\alpha_1+1\)
and \(\beta_1<\cdots<\beta_q\), with \(\alpha_1+\beta_1>-1\),
the criterion reduces to \(\beta_q<\beta_1+1\).

Indeed, choosing \(-1-\beta_1<c<\alpha_1+1\) puts both
\(\alpha_1-c\) and \(\beta_1+c\) above \(-1\).
The opposite translations preserve all exponent sums and hence all
ordinary and shifted moments. An integral difference between two row
exponents repeats a Cauchy row and precludes ordinary normality.
For these increasing column exponents,
Theorem~\ref{thm:Jacobi-exact-regions} identifies the same inequality
as the exact condition for banded total positivity and for existence of
a full PBF of the recurrence matrix.
\end{remark}

\subsection{Boundedness of the recurrence operator}
\label{subsec:recurrence-boundedness}

For \(q\ge2\), the cyclic spacings of the row parameters determine
whether the Jacobi recurrence is bounded before stochastic normalization.
The calculation begins with the growth of the prescribed upper factors.

For \(q=1\) the canonical mixed Gauss--Borel normalization agrees with
the monic type-II Hessenberg normalization of Section~\ref{subsec:JP-entrywise}.

\begin{proposition}[Shifted-minor asymptotics]
Let \(p\ge1\), \(q\ge2\), and let \(a_1<\cdots<a_q\) and \(b_1<\cdots<b_q\) be disjoint lists with \(a_h<b_h\) for every \(h\).
Assume \(\alpha_1<\cdots<\alpha_p<\alpha_1+1\), \(a_1>-1\), \(\alpha_1+a_1>-1\), and \(a_q<b_1+1\).
For \(1\le s<q\), define the lower-left connection minor
\({E_s \coloneq \det C[\{s,\ldots,q-1\},\{0,\ldots,q-s-1\}]}\).
After common removable factors are canceled,
\begin{equation}
\label{eq:Jacobi-like-corner-minor}
E_s
=
\frac{
\prod_{j=1}^{q-s}(b_j-a_j)
\prod_{1\le i<j\le q-s}(b_i-a_j)
\prod_{s+1\le i<j\le q}(b_j-b_i)
}{
\prod_{\ell=s+1}^{q}\prod_{h=1}^{q-s}(b_\ell-a_h)
}.
\end{equation}
If \(E_s<0\), a shifted leading minor of the Jacobi mixed collocation
matrix is negative for all sufficiently large orders in each fixed
residue class modulo \(\operatorname{lcm}(p,q)\). Hence the prescribed
cyclic Christoffel factorization cannot be positive.
\end{proposition}

\begin{proof}
Fix \(N\ge q-s\), so that the first incomplete row block is fully
included. The proof has three steps. First, Cauchy--Binet reduces
\(D_N^{(s)}\) to at most \(\binom{q}{s}\) nonzero terms, indexed by
the \(s\) labels omitted from the first cycle. Second, replacing an
omitted label \(a_u\) by a larger one \(a_v\) multiplies the associated
Newton minor by a positive constant times
\(m^{(p+q)(a_v-a_u)}\), within each fixed residue class. Hence the term
omitting the largest \(s\) labels is the unique dominant term, and its
connection coefficient is \(E_s\).

Let
\(\mathcal C\coloneq\operatorname{diag}(C,C,\ldots)\), so that
\(\mathcal F=\mathcal C\mathcal G\) as in
\eqref{eq:Jacobi-like-collocation-factorization}, and use the shifted
leading minors from
\eqref{eq:Jacobi-like-shifted-leading-minor-definition}.
Cauchy--Binet gives the finite expansion
\begin{equation}
\label{eq:Jacobi-like-shifted-CB}
D_N^{(s)}
=
\sum_{\substack{
I\subset\{0,\ldots,N+s-1\}\\ |I|=N}}
\det\mathcal C[\{s,\ldots,s+N-1\},I]\,
\det\mathcal G[I,\{0,\ldots,N-1\}].
\end{equation}
All Newton minors in this sum are positive by
Lemma~\ref{lem:Jacobi-like-cyclic-Newton}. Because \(\mathcal C\) is
block diagonal, every complete block after the first contributes all of
its columns, and the columns in the final incomplete block are forced as
well. Thus all \(s\) omitted columns lie in the first block. Equivalently,
the only choice is a set of \(q-s\) columns from that block, so there are
\(\binom{q}{s}\) candidate terms; an individual connection minor may vanish. Every complete intermediate block
contributes \(\det C>0\), and the final incomplete block contributes a
positive principal minor. After these common positive factors are
removed, the only varying connection coefficient is the corresponding
\((q-s)\)-minor of the first block (C).

The Newton minors in
\eqref{eq:Jacobi-like-shifted-CB} are compared next. Divide the first \(N+s\) Newton
functions by their common positive initial factor and put the resulting
rational functions over the common denominator
\({Q_{N,s}(z) \coloneq \prod_{k=0}^{N+s-2}(z+\nu_k)}\),
where
\({\nu_{qd+k}=d+b_{k+2}}\) for \({0\le k\le q-2}\) and \({\nu_{qd+q-1}=d+b_1+1}\), with \({d\ge0}\).
Their numerators span the polynomials of degree at most \(N+s-1\).
Consequently the evaluation matrix at
\(\zeta_0,\ldots,\zeta_{N-1}\) has an \(s\)-dimensional left
nullspace. A basis is obtained from the rational functions
\begin{equation}
\label{eq:Jacobi-like-null-functions}
\mathcal R_\ell(z)
\coloneq
\frac{
z^\ell\prod_{n=0}^{N-1}(z-\zeta_n)
}{
Q_{N,s}(z)
},
\qquad 0\le\ell<s,
\end{equation}
because they belong to the same numerator space and vanish at all
\(N\) evaluation nodes. This also proves that the nullspace has exactly
the asserted dimension.

To make the complementary-minor step explicit, put
\({\mathcal G_{N,s} \coloneq \mathcal G[ \{0,\ldots,N+s-1\},\{0,\ldots,N-1\}]}\),
and normalize the Newton functions by
\(\varphi_j=\Phi_j/\Phi_0\). Let \(\mathcal K_{N,s}\) be the
\(s\)-by-\((N+s)\) coefficient matrix of
\(\mathcal R_0,\ldots,\mathcal R_{s-1}\) in
\(\varphi_0,\ldots,\varphi_{N+s-1}\). Equivalently, it is the
coefficient matrix of \(\Phi_0\mathcal R_\ell\) in the original
functions \(\Phi_j\). Multiplication of the evaluation columns by
the nonzero factors \(\Phi_0(\zeta_n)\) preserves the left kernel.
Consequently
\(\mathcal K_{N,s}\mathcal G_{N,s}=0\), and
\(\mathcal K_{N,s}\) has full row rank. After fixing the orientation of
this kernel basis, there is a number \(\sigma_{N,s}>0\), independent of
the \(N\)-set \(I\), such that
\begin{equation}
\label{eq:Jacobi-like-complementary-minors}
\det\mathcal G_{N,s}[I,:]
=
\sigma_{N,s}(-1)^{\sum_{i\in I}i}
\det\mathcal K_{N,s}[:,I^{\mathsf c}],
\qquad
I\subset\{0,\ldots,N+s-1\},\quad |I|=N.
\end{equation}
This is the standard complementary-minor identity for a matrix and an
oriented basis of its left nullspace \cite{Pinkus}. It follows by
expanding a determinant along the complementary row sets; its proportionality
factor is independent of the chosen set \(I\).

The coefficients in \(\mathcal K_{N,s}\) are recovered triangularly by
evaluating \eqref{eq:Jacobi-like-null-functions} at the successive
Newton zeros. Explicitly, for \(d\ge0\) and \(0\le k<q\), the quotient
\({\frac{\Phi_{qd+k+1}(z)}{\Phi_{qd+k}(z)}}\)
has its zero at \(-d-a_{k+1}\). In other words, the relevant column has
position \(j=qd+k\), and its coefficient is recovered by evaluating at
\(-d-a_{k+1}\). This is the precise meaning of the corresponding cycle
shift.

Here is the asymptotic comparison explicitly. Let \(a_u<a_v\), put
\(\ell_0=\operatorname{lcm}(p,q)\), fix \(r=N\bmod\ell_0\), and write
\(N=qm+t\), with \(0\le t<q\). Grouping the evaluation nodes by their
\(p\) residue classes and using
\(\Gamma(x+c)/\Gamma(x+d)=x^{c-d}(1+\mathrm O(x^{-1}))\),
\(x\to+\infty\), gives
\begin{equation}
\label{eq:Jacobi-like-node-ratio-asymptotic}
\prod_{n=0}^{N-1}
\frac{\zeta_n+a_v}{\zeta_n+a_u}
=
\kappa_{\zeta,u,v,r}\,
m^{p(a_v-a_u)}
\bigl(1+\mathrm O(m^{-1})\bigr),\qquad m\to+\infty.
\end{equation}
Grouping the poles \(\nu_k\) by their \(q\) residue classes similarly
gives
\begin{equation}
\label{eq:Jacobi-like-pole-ratio-asymptotic}
\prod_{k=0}^{N+s-2}
\frac{\nu_k-a_u}{\nu_k-a_v}
=
\kappa_{\nu,u,v,s,r}\,
m^{q(a_v-a_u)}
\bigl(1+\mathrm O(m^{-1})\bigr),\qquad m\to+\infty.
\end{equation}
For a precise comparison, put
\({\Delta_a\coloneq\min_{1\le i<q}(a_{i+1}-a_i)}\) and \({\delta_a\coloneq\min\{1,(p+q)\Delta_a\}>0}\).
For an \(s\)-set \(J=\{j_1<\cdots<j_s\}\subset\{1,\ldots,q\}\),
let \(\mathcal N_{J,N}\) denote the Newton minor whose omitted positions
in the first cycle carry the labels \(a_j\), \(j\in J\), and put
\(J^\flat=\{j-1:j\in J\}\). Using the same normalized Newton
sequence \(\varphi_j=\Phi_j/\Phi_0\), set
\[
\mathcal E=[\varphi_{j-1}(-a_i)]_{i,j=1}^{q},
\qquad
(\mathcal H_{N,s})_{\ell,i}=\mathcal R_{\ell-1}(-a_i)
=(-a_i)^{\ell-1}\mathcal R_0(-a_i).
\]
The matrix \(\mathcal E\) is lower triangular, independent of \(N\),
and has nonzero diagonal; removable coincidences are treated after the
cancellations already prescribed above. Evaluating the kernel expansions
at \(-a_1,\ldots,-a_q\) gives
\({\mathcal H_{N,s} =\mathcal K_{N,s}[:,\{0,\ldots,q-1\}]\mathcal E^{\mathsf T}}\).
Cauchy--Binet and the upper triangularity of
\(\mathcal E^{-\mathsf T}\) therefore give, on each fixed residue class,
\[
\det\mathcal K_{N,s}[:,J^\flat]
=A_J\!\left(\prod_{j\in J}\mathcal R_0(-a_j)\right)
 \prod_{1\le u<v\le s}(a_{j_v}-a_{j_u})
 \bigl(1+\mathrm O(N^{-(p+q)\Delta_a})\bigr),\quad N\to+\infty,
\]
where
\(A_J=(-1)^{\binom{s}{2}}
\det\mathcal E^{-\mathsf T}[J,J]\ne0\).
Indeed, every further Cauchy--Binet term is indexed by
\(I=\{i_1<\cdots<i_s\}\) with \(i_h\le j_h\); unless \(I=J\),
\(\sum_{i\in I}a_i\le\sum_{j\in J}a_j-\Delta_a\). Moreover,
\[
\frac{\mathcal R_0(-a_v)}{\mathcal R_0(-a_u)}
=\prod_{n=0}^{N-1}\frac{\zeta_n+a_v}{\zeta_n+a_u}
 \prod_{k=0}^{N+s-2}\frac{\nu_k-a_u}{\nu_k-a_v}.
\]
Thus \eqref{eq:Jacobi-like-node-ratio-asymptotic},
\eqref{eq:Jacobi-like-pole-ratio-asymptotic}, and
\eqref{eq:Jacobi-like-complementary-minors} give, on every fixed residue
class \(r=N\bmod\ell_0\),
\begin{equation}
\label{eq:Jacobi-like-Newton-minor-ratio}
\frac{\mathcal N_{J',N}}{\mathcal N_{J,N}}
=\kappa_{J',J,s,r}
 N^{(p+q)(\sum_{j\in J'}a_j-\sum_{j\in J}a_j)}
 \bigl(1+\mathrm O(N^{-\delta_a})\bigr),
\qquad N\to+\infty,
\end{equation}
where \(\kappa_{J',J,s,r}>0\).

Since \(a_1<\cdots<a_q\), the unique dominant term in
\eqref{eq:Jacobi-like-shifted-CB} is the one that omits the largest
\(s\) \(a\)-parameters. Its connection coefficient is
\({\det C[\{s,\ldots,q-1\},\{0,\ldots,q-s-1\}]=E_s}\).
All remaining block factors are positive. Hence
\(\operatorname{sgn}D_N^{(s)}=\operatorname{sgn}E_s\) for all
sufficiently large \(N\) in each fixed residue class. Finally,
substituting the coefficients from
\eqref{eq:Jacobi-like-F-G-connection} into this determinant and
factoring the Cauchy--Vandermonde numerator and denominator gives
\eqref{eq:Jacobi-like-corner-minor}.

If $E_s<0$, the negative shifted minor contradicts positivity of the
prescribed upper chain: its diagonal cross-ratios, starting with
$D_0^{(s)}=1$ and the positive unshifted minors, would make every
$D_N^{(s)}$ positive.
\end{proof}

\begin{proposition}[Prescribed upper factors in the generic Christoffel-positive region]
\label{prop:Jacobi-like-boundedness-criterion}
Let \(p\ge1\), \(q\ge2\), and let \(a_1<\cdots<a_q\) and \(b_1<\cdots<b_q\) be disjoint lists with \(a_h<b_h\) for every \(h\).
Assume \(\alpha_1<\cdots<\alpha_p<\alpha_1+1\), \(a_1>-1\), \(\alpha_1+a_1>-1\), and \(a_q<b_1+1\). Suppose also that \(a_{q-1}<b_1\).
Put \(b_{q+1}=b_1+1\) and
\({\vartheta_j\coloneq b_{j+1}-b_j}\) for \({j\in\{1,\ldots,q\}}\).
For \(s\in\{1,\ldots,q\}\), let
\(\rho(N,s)\in\{1,\ldots,q\}\) be determined by
\(\rho(N,s)\equiv N+s\pmod q\).  Along every fixed residue class
\(N\equiv r\pmod{\operatorname{lcm}(p,q)}\),
\begin{equation}
\label{eq:Jacobi-like-upper-factor-asymptotic}
 (U_s)_{N,N}=C_{s,r}N^{q\vartheta_{\rho(N,s)}-1}
 \bigl(1+\mathrm o(1)\bigr),\qquad
 C_{s,r}>0,\quad N\to+\infty .
\end{equation}
\end{proposition}

\begin{proof}
For \(0\le s\le q\), use the minors
\(D_N^{(s)}\) defined in
\eqref{eq:Jacobi-like-shifted-leading-minor-definition}.
The upper Christoffel connection gives the exact cross-ratio
\eqref{eq:Jacobi-like-upper-factor-minor-cross-ratio}.

The following terms in these minors can contribute a power of
\(N\).  For \(1\le s<q\), the Cauchy--Binet expansion
\eqref{eq:Jacobi-like-shifted-CB} has a unique dominant Newton term
\(\mathcal M_{s,N}\): it is the term which omits the positions
\({J_s^\star=\{q-s,\ldots,q-1\}}\),
corresponding to the largest \(s\) parameters
\(a_{q-s+1},\ldots,a_q\).  Its connection coefficient is \(E_s>0\).
Equations~\eqref{eq:Jacobi-like-node-ratio-asymptotic}--%
\eqref{eq:Jacobi-like-Newton-minor-ratio} give
\begin{equation}
\label{eq:Jacobi-like-dominant-shifted-minor}
D_N^{(s)}
=
\Gamma_{s,N}E_s\mathcal M_{s,N}
\left(1+\mathrm O(N^{-\eta_s})\right),
\qquad
N\to+\infty,
\end{equation}
where \(\eta_s=(p+q)(a_{q-s+1}-a_{q-s})>0\) and
\(\Gamma_{s,N}>0\) is the common product of the complete-block
determinants and the final positive principal connection minor.

Compare \(\mathcal M_{s,N}\) with the solid Newton minor
\({S_{s,N}\coloneq\det[\Phi_{s+i}(\zeta_j)]_{i,j\in\{0,\ldots,N-1\}}}\).
Within the first \(N+s\) Newton functions, \(S_{s,N}\) omits
\(J_s^0=\{0,\ldots,s-1\}\).  Put \(r_s=\min\{s,q-s\}\).
Passing from \(J_s^0\) to \(J_s^\star\) requires the fixed replacements
\({a_u\longmapsto a_{q-r_s+u}}\) for \({u\in\{1,\ldots,r_s\}}\).
Put again
\(\delta_a=\min\{1,(p+q)\min_{1\le i<q}(a_{i+1}-a_i)\}\).
Applying \eqref{eq:Jacobi-like-Newton-minor-ratio} gives, on every fixed
residue class \(r\),
\begin{equation}
\label{eq:Jacobi-like-dominant-to-solid-ratio}
\frac{\mathcal M_{s,N}}{S_{s,N}}
=
\kappa_{s,r}N^{\lambda_s}
\bigl(1+\mathrm O(N^{-\delta_a})\bigr),
\qquad N\to+\infty,
\end{equation}
with \(\kappa_{s,r}>0\) and
\(\lambda_s=(p+q)\sum_{u=1}^{r_s}(a_{q-r_s+u}-a_u)\).
For \(s=0\) and \(s=q\) there is a single
Newton term; define its positive connection factor by
\({D_N^{(s)}=\Gamma_{s,N}S_{s,N}}\) with \({\Gamma_{s,N}>0}\).
  For every \(0\le s\le q\), the adjacent quotients of
  \(\Gamma_{s,N}\) are positive and periodic in \(N\bmod q\). To see this
  directly, write \(N=q\mu+t\), \(0\le t<q\). The block-diagonal form of
  \(\mathcal C\) shows that
  \({\Gamma_{s,N}=(\det C)^{m_{s,N}}\gamma_{s,t}}\) with \({m_{s,N+q}=m_{s,N}+1}\),
  where \(\gamma_{s,t}>0\) is one of the finitely many terminal principal
  minors determined by \((s,t)\). Hence
  \(\Gamma_{s,N+1}/\Gamma_{s,N}\) depends only on \(N\bmod q\). This also
  shows explicitly that all such quotients enter the four-minor
  cross-ratio only through a positive residue-class constant.
Put \(\lambda_0=\lambda_q=0\). Since, with \(n=s-1\),
\[
\frac{N^{\lambda_n}(N+1)^{\lambda_{n+1}}}
{(N+1)^{\lambda_n}N^{\lambda_{n+1}}}
=\left(1+\frac1N\right)^{\lambda_{n+1}-\lambda_n}
=1+\mathrm O(N^{-1}),\qquad N\to+\infty,
\]
equations \eqref{eq:Jacobi-like-dominant-shifted-minor} and
\eqref{eq:Jacobi-like-dominant-to-solid-ratio}, substituted into
\eqref{eq:Jacobi-like-upper-factor-minor-cross-ratio}, give
\[
X_{n,N}
\coloneq
\frac{S_{n,N}S_{n+1,N+1}}
{S_{n,N+1}S_{n+1,N}},
\qquad
(U_s)_{N,N}
=C_{s,r}X_{n,N}\bigl(1+\mathrm o(1)\bigr),
\quad N\to+\infty.
\]
Here \(C_{s,r}>0\). Thus all connection and replacement factors affect only the positive
residue-class constant; the power of \(N\) comes from \(X_{n,N}\).

Apply the solid-minor formula
\eqref{eq:Jacobi-like-cyclic-Newton-solid-minor} to the four terms in
\(X_{n,N}\). With the sequences \(A_m,B_m\) from the proof of
Lemma~\ref{lem:Jacobi-like-cyclic-Newton}, put \(m=n+N\). Direct
cancellation gives
\begin{equation}
\label{eq:Jacobi-like-solid-minor-cross-ratio}
X_{n,N}
=
\frac{\zeta_N+A_{n+1}}
{\zeta_N+B_{m+1}}
\prod_{j=0}^{N-1}
\frac{\zeta_j+B_m}
{\zeta_j+B_{m+1}}
\frac{
\prod_{h=2}^{N+1}(B_{m+1}-A_{n+h})
}{
\prod_{h=1}^{N}(B_m-A_{n+h})
}.
\end{equation}
Put \(\theta=B_{m+1}-B_m\). The last quotient in
\eqref{eq:Jacobi-like-solid-minor-cross-ratio} is
\[
\frac{B_{m+1}-A_{m+1}}{B_m-A_{n+1}}
\prod_{h=2}^{N}
\left(1+\frac{\theta}{B_m-A_{n+h}}\right).
\]
Since \(A_{j+q}=A_j+1\) and \(B_{j+q}=B_j+1\), grouping this product by
the \(q\) residue classes of \(h\) and using Gamma quotients yields
\({c_{n,r}N^{q\theta-1}(1+\mathrm O(N^{-1}))}\)
as \(N\to+\infty\), with \(c_{n,r}>0\).
The first factor in
\eqref{eq:Jacobi-like-solid-minor-cross-ratio} has a finite positive
limit.  Grouping its middle product by the \(p\) residue classes of the
nodes \(\zeta_j\) shows in the same way that this product also has a
finite positive limit.  Finally,
\({\theta=B_{N+s}-B_{N+s-1} =\vartheta_{\rho(N,s)}}\).
Combining the errors in
\eqref{eq:Jacobi-like-dominant-shifted-minor} and
\eqref{eq:Jacobi-like-dominant-to-solid-ratio} gives the
\(\mathrm o(1)\) remainder as \(N\to+\infty\) in
\eqref{eq:Jacobi-like-upper-factor-asymptotic}.

\end{proof}

Ma\~nas~\cite[\href{https://arxiv.org/pdf/2608.00788v2\#page=71}{v2, Proposition~9.12}]{ManasMarkov2026} obtained the
cyclic spacing criterion in the strict, increasingly ordered PBF region
with disjoint Gamma parameter lists. For complete cancellation,
Ma\~nas~\cite[Proposition~7.19]{ManasMarkov2026} proved the same criterion
for the ordered mixed Pi\~neiro PBF region. The following theorem extends it to
every ordinarily normal choice of parameters in the pairwise domain.

\begin{theorem}[Boundedness of the canonical Jacobi recurrence]
\label{thm:Jacobi-ordinary-boundedness}
Let \(p\ge1\) and \(q\ge2\). Assume \(a_1<\cdots<a_q\), \(b_1<\cdots<b_q\), and \(a_h\le b_h\) for each \(h\), with \(a_1>-1\) and \(\alpha_i+a_1>-1\) for every \(i\).
Suppose every leading principal minor of \(\mathscr M\) is nonzero.
For each \(1\le\sigma\le\infty\), the canonical recurrence matrix \(T\)
is bounded on \(\ell^\sigma(\Nzero)\) if and only if
\begin{equation}
\label{eq:Jacobi-like-boundedness-equivalence}
 b_j=b_1+\frac{j-1}{q},\qquad j\in\{1,\ldots,q\}.
\end{equation}
Set \(b_{q+1}\coloneq b_1+1\) and
\(\vartheta_j\coloneq b_{j+1}-b_j\) for \(j\in\{1,\ldots,q\}\).
For arbitrary admissible column labels and Gamma cancellations, the lower
factors satisfy, with \(N=qv+j-1\) and \(k\in\{1,\ldots,p\}\),
\begin{equation}
\label{eq:Jacobi-like-lower-factor-asymptotic}
 |(L_k)_{N+1,N}|=c_{k,j}N^{q\vartheta_j-1}
 \bigl(1+\mathrm O(N^{-1})\bigr),\qquad
 c_{k,j}>0,\quad v\to\infty.
\end{equation}
For every \(j\in\{1,\ldots,q\}\) there is a real \(\gamma_j\ne0\) such that
\[
 T_{N+1,N+q}\sim\gamma_j N^{q\vartheta_j-1},\qquad v\to\infty.
\]
In particular, \(|T_{N+1,N+q}|\to\infty\) if \(\vartheta_j>1/q\).

\end{theorem}

\begin{proof}
Use the Newton zeros and poles \(A_h,B_h\) from
Lemma~\ref{lem:Jacobi-like-cyclic-Newton}. Write \(j'\) for the
successor of \(j\) modulo \(q\) in \(\{1,\ldots,q\}\).
For \(N=qv+j-1\ge1\), set
\({B_N=v+b_j}\) and \({F_N\coloneq\prod_{h=1}^{N}(B_N-A_h)}\).
The complete cycles and the last partial cycle give
\[
 F_N=\prod_{h=1}^{j-1}(b_j-a_h)
      \prod_{h=1}^{q}
      \frac{\Gamma(v+1+b_j-a_h)}{\Gamma(1+b_j-a_h)} .
\]
Every partial-cycle factor is positive because \(a_h\le b_h<b_j\) for
\(h<j\). Ordinary normality excludes \(a_h-b_j\in\mathbb Z_{>0}\),
so all the constant Gamma factors are finite and nonzero. Hence
\(F_N\ne0\), and its sign is eventually constant in each residue class.
Since \(B_{N+1}-B_N=\vartheta_j\), the Gamma quotient asymptotic gives
\begin{equation}
\label{eq:Jacobi-ordinary-pole-ratio}
 \left|\frac{F_{N+1}}{F_N}\right|
   =d_jN^{q\vartheta_j}\bigl(1+\mathrm O(N^{-1})\bigr),
 \qquad d_j>0,\quad v\to\infty.
\end{equation}
This includes the closing step \(j=q\), where \(v\) increases by one.

For the lower factors extend \(\alpha_{i+p}=\alpha_i+1\) and put
\({y\coloneq B_N+1}\), \({y'\coloneq B_{N+1}+1}\), and
\({\kappa_j\coloneq\prod_{h=1}^{j-1}\frac{b_j-b_h}{b_j-a_h}>0}\).
The numerator of \(-g_N^{[k]}\) in \eqref{eq:Jacobi-like-left-normalizer}
is \((-1)^N \kappa_j F_N\), and its denominator is
\(\prod_{t=1}^{N+1}(\alpha_{k+t}+y)\).
Thus the formula for the lower subdiagonal entry
\eqref{eq:Jacobi-like-lower-factor-explicit} gives
\[
 (L_k)_{N+1,N}
 =\frac{\kappa_{j'}}{\kappa_j}\frac{F_{N+1}}{F_N}
   \frac{1}{\alpha_k+y'}
   \left(\prod_{t=1}^{N+1}\frac{\alpha_{k+t}+y}{\alpha_{k+t}+y'}\right)
   \frac{\alpha_{k+N+1}-\alpha_k}{\alpha_{k+N+1}+y}.
\]
Since \(\alpha_{k+t}=t/p+\mathrm O(1)\) as \(t\to\infty\) and
\(y=N/q+\mathrm O(1)\) as \(v\to\infty\), the logarithm of the
product is
\[
 -\vartheta_j\int_0^1\frac{\mathrm{d}x}{x/p+1/q}
     +\mathrm O(N^{-1}),\qquad v\to\infty .
\]
Indeed, the first-order logarithmic expansion has a uniform
\(\mathrm O(N^{-2})\) error per summand as \(v\to\infty\), and the
resulting Riemann sum has error \(\mathrm O(N^{-1})\).
The last rational factor tends to \(q/(p+q)\) with error
\(\mathrm O(N^{-1})\), and \((\alpha_k+y')^{-1}
=(q/N)(1+\mathrm O(N^{-1}))\), as \(v\to\infty\).
This proves \eqref{eq:Jacobi-like-lower-factor-asymptotic}. In each
residue class the sign of the subdiagonal entry of each lower factor is eventually the sign
of \(F_{N+1}/F_N\).

Ordinary normality gives the grouped factorization
\(T=L_1\cdots L_p D_0 V_q\cdots V_1 D_0^{-1}\) from the proof of
Theorem~\ref{thm:Jacobi-exact-regions}, with \(D_0\) positive and
\(q\)-periodic. Each Newton factor \(V_s\) has unit superdiagonal.
Its diagonal entry at row \(M\) is the signed solid-minor quotient
\eqref{eq:Jacobi-signed-connector}. Set \(n=s-1\) and
\(m=M+n\). Its final product quotient is exactly
\[
 \frac{F_{m+1}}{F_m}
 \frac{\prod_{h=1}^{n}(B_m-A_h)}
      {\prod_{h=1}^{n+1}(B_{m+1}-A_h)} .
\]
The second factor is positive for large \(M\) and asymptotic to \(q/M\).
The leading rational factor in \eqref{eq:Jacobi-signed-connector}
has positive limit \(q/(p+q)\). The product over the nodes also has
a finite positive limit on each residue class: use the same logarithmic
sum as above with \(\zeta_t=t/p+\mathrm O(1)\) as \(t\to\infty\).
Consequently the eventual sign of \((V_s)_{M,M}\) is the sign of
\(F_{m+1}/F_m\), and its absolute value is asymptotic to a positive
constant times \(M^{q(B_{m+1}-B_m)-1}\) as \(M\to\infty\) in
that class.

It remains to check that an unbounded factor produces an unbounded
entry of \(T\). A path from row \(N+1\) to column \(N+q\) either
descends once in a lower factor and rises in every Newton factor,
or stays in all lower factors and omits one rise. Each path of the
first kind contributes \((L_k)_{N+1,N}\), since \((D_0)_{N,N}=(D_0)_{N+q,N+q}\).
If the omitted rise occurs in \(V_s\), its row is \(M=N+1+q-s\), so
\(m=M+s-1=N+q\). The path has the sign of \(F_{N+q+1}/F_{N+q}\)
for large \(N\). This is also the sign of \(F_{N+1}/F_N\) by eventual
constancy in each residue class. Each of the \(p\) lower contributions and \(q\) upper contributions,
divided by \(N^{q\vartheta_j-1}\), has a finite nonzero limit along
this residue class. For every upper contribution \(M=N+1+q-s\)
differs from \(N\) by a fixed integer, and \(m=N+q\) gives the same
cyclic spacing \(\vartheta_j\). All these limits have the same sign,
so their sum \(\gamma_j\) is nonzero.

The cyclic spacings sum to one. If they are unequal, one exceeds
\(1/q\), and \eqref{eq:Jacobi-like-lower-factor-asymptotic} gives
the claimed divergent subsequence. Applying \(T\) to the corresponding
coordinate vectors rules out boundedness on every stated space.
If all spacings equal \(1/q\), the estimates for the lower and Newton
factors bound every entry in the finite product. Each bidiagonal
with bounded entries acts boundedly on every \(\ell^\sigma(\Nzero)\);
the periodic diagonals \(D_0,D_0^{-1}\) do as well. Their product gives
the asserted bounded operator.
\end{proof}

The diagonal in the theorem can also be read directly from the
unit lower moment factor \(\mathcal L\). In the identity
\(\mathcal L T=\Lambda_q \mathcal L\), the entry in position \((N+1,N+q)\) gives
\({T_{N+1,N+q}=(\mathcal L)_{N+q+1,N+q}-(\mathcal L)_{N+1,N}}\),
since the outer superdiagonal of \(T\) is one.

Within the ordinary parameter domain, the boundedness locus is the
intersection with the affine subspace of codimension \(q-1\) in
\eqref{eq:Jacobi-like-boundedness-equivalence}.

\section{Jacobi transition probabilities and return laws}
\label{sec:Markov-applications}

At \(x=1\) the mixed forms give a fixed vector of the recurrence
matrix. In the pairwise domain with ordinary normality, entrywise
nonnegativity of the matrix gives strict positivity of this vector.
Diagonal conjugation then gives a Markov transition matrix. The Jacobi
integral gives its transition probabilities, and the scalar spectral
measure at the origin determines the return laws.

\subsection{Stochastic normalization and Jacobi integral formulas}
\label{subsec:Jacobi-stochastic-normalization}

The common leading term of the row weights at \(x=1\) identifies the endpoint
vector from the polynomial components. With this vector, biorthogonality
gives an integral for the transition probabilities of the normalized chain.

\begin{lemma}[Common endpoint behavior]
For the Jacobi weights \(w_j\) put \(\delta\coloneq\sum_{h=1}^{q}(b_h-a_h)\).
Suppose that \(a_h\le b_h\) for each \(h\), or that \(q=1\) and \(b_1-a_1>-1\).
For every \(j\in\{1,\ldots,q\}\), \(w_j(x)\sim (1-x)^\delta/\Gamma(\delta+1)\) as \(x\uparrow1\).
\end{lemma}

\begin{proof}
For the weight \(w_j\), put \(\gamma_h\coloneq b_h-a_h+\delta_{h,j}\).
A factor with \(\gamma_h=0\) has Mellin transform one and can be omitted.
In particular, if \(a_j=b_j\), the factor at \(h=j\) has gap one and its
Mellin transform is \(1/(s+a_j)\). For each \(\gamma_h>0\), the beta
factor is asymptotic to \((1-x)^{\gamma_h-1}/\Gamma(\gamma_h)\) as \(x\uparrow1\).
The substitution \(x=\e^{-y}\) turns Mellin convolution into ordinary
convolution. By the beta integral the convolution of the powers
\(y^{\gamma_h-1}/\Gamma(\gamma_h)\) equals
\(y^\delta/\Gamma(\delta+1)\), since the positive gaps sum to \(\delta+1\).
The claimed asymptotic follows from \(-\log x\sim1-x\) as \(x\uparrow1\).
\end{proof}

\begin{proposition}[Positive fixed vector obtained at \(x=1\)]
\label{prop:Jacobi-like-positive-h}
Let \(a_1<\cdots<a_q\), \(b_1<\cdots<b_q\), \(a_h\le b_h\)
for every \(h\), \(a_1>-1\), and \(\alpha_i+a_1>-1\) for every \(i\).
Assume \(\alpha_i-\alpha_j\notin\mathbb Z\) for \(i\ne j\).
Assume that all leading Jacobi moment determinants are nonzero, so that
the forms \(B_N\) and the recurrence \(T\) are defined. Put
\(\delta\coloneq\sum_{h=1}^q(b_h-a_h)\) and
\begin{equation}
\label{eq:Jacobi-like-h-vector}
h_N
\coloneq
\Gamma(\delta+1)
\lim_{x\uparrow1}
\frac{B_N(x)}
{(1-x)^{\delta}}
=
\sum_{j=1}^{q}B_N^{(j)}(1).
\end{equation}
Then \(Th=h\), and if \(T\) is entrywise nonnegative, \(h_N>0\) for every \(N\ge0\).
Under the stated row and column conditions, either of the following
also guarantees that all leading moment determinants are nonzero and \(h>0\).
\begin{enumerate}[label=\textnormal{(\roman*)}]
\item \(a_q<b_1+1\).
\item \(a_r-b_j\notin\mathbb Z_{>0}\) for all \(r,j\), and for every \(N\ge1\) the number of Newton zeros among the
first \(N\) that exceed the \(N\)-th pole is even. For \(d\in\Nzero\)
the zeros in block \(d\) are \(d+a_1,\ldots,d+a_q\), and its poles,
in order, are \(d+b_2,\ldots,d+b_q,d+b_1+1\).
\end{enumerate}
\end{proposition}

\begin{proof}
The equality in
\eqref{eq:Jacobi-like-h-vector} follows from the common endpoint
asymptotic of the \(q\) weights and the component expansion in
\eqref{eq:Jacobi-like-explicit-components}. Its sign is read from the
moment matrix. Fix \(i\in\{1,\ldots,p\}\), put
\(M_v=pv+i-1\), and take \(v\) sufficiently large that \(M_v\ge N\).
Gaussian elimination gives
\begin{equation}
\label{eq:Jacobi-like-h-minor}
\mathcal U_{N,M_v}
=
\int_0^1B_N(x)x^{v+\alpha_i}\,\dd x
=
\frac{
\det\mathscr M
[\{0,\ldots,N\},\{0,\ldots,N-1,M_v\}]
}{
\det\mathscr M
[\{0,\ldots,N-1\},\{0,\ldots,N-1\}]
}.
\end{equation}
For \(N=0\), the denominator in the last quotient is understood as \(1\).
The elementary beta asymptotic and
\eqref{eq:Jacobi-like-h-vector} give
\begin{equation}
\label{eq:Jacobi-like-h-limit}
h_N
=
\lim_{v\to\infty}
v^{\delta+1}\mathcal U_{N,M_v}.
\end{equation}

The sign of this limit does not require total nonnegativity of the finite
connection matrix. Put \(I_N\coloneq\{0,\ldots,N\}\) and \(J_N(z)\coloneq(\zeta_0,\ldots,\zeta_{N-1},z)\), and let \(\mathcal D_N(z)\) be the corresponding collocation determinant.
Since \(\mathcal C=\operatorname{diag}(C,C,\ldots)\) is lower triangular,
Cauchy--Binet has only one nonzero term. Indeed, if
\(I=\{i_0<\cdots<i_N\}\) and
\(\det\mathcal C[I_N,I]\ne0\), lower triangularity gives
\(i_k\le k\) for every \(k\), hence \(i_k=k\). Therefore
\(\mathcal D_N(z) = \det\mathcal C[I_N,I_N] \det\mathcal G[I_N,J_N(z)]\).
The connection determinant is positive, and the quotient of its
successive leading determinants is
\[
 c_{r,r}
 =\frac{\prod_{\ell=1}^{r}(b_{r+1}-b_\ell)}
 {\prod_{\ell=1}^{r}(b_{r+1}-a_\ell)}>0,
 \qquad r=N\bmod q,
\]
with empty products equal to one. The sign and nonvanishing of the limit follow directly from the
solid-minor formula. Denote the successive Newton zero parameters by
\(\eta_j\) and pole parameters by \(\xi_j\), in the block order of
\textnormal{(ii)} above. Apply
\eqref{eq:Jacobi-like-cyclic-Newton-solid-minor} to the numerator and
denominator, multiply the numerator's last column by
\(z^{\delta+1}\), and let \(z\to+\infty\).
The factors \(\Phi_0(\zeta_k)\), the Vandermonde of the labelled
prefix, and all zero--pole factors with pole index less than \(N\)
cancel. Since
\(\lim_{z\to+\infty}z^{\delta+1}\Phi_0(z)=1\), the resulting exact formula is
\begin{equation}
 h_0=1,
 \qquad
 h_N
 =c_{r,r}
 \frac{\prod_{j=1}^{N}(\xi_N-\eta_j)}
 {\prod_{k=0}^{N-1}(\zeta_k+\xi_N)},
 \qquad N\ge1,\quad r=N\bmod q.
\end{equation}
Here the variable \(z\) along the original column subsequence equals
\(v+\alpha_i+1\), so \(z/v\xrightarrow[v\to+\infty]{}1\) and this is the limit in
\eqref{eq:Jacobi-like-h-limit}. Every denominator factor is positive
by integrability, and ordinary normality excludes \(\xi_N=\eta_j\) for
\(1\le j\le N\) by Lemma~\ref{lem:Jacobi-ordinary-normality}.
Thus \(h_N\ne0\) for every \(N\). Suppose now that \(T\) is entrywise
nonnegative. Put \(\mu_0\coloneq\mathscr M_{0,0}>0\).
Since \(A_0(x)=x^{\alpha_1}/\mu_0\), iterating the band recurrence and
applying \eqref{eq:Jacobi-like-biorthogonality} gives
\(\int_0^1x^{v+\alpha_1}B_N(x)\,\dd x=\mu_0(T^v)_{N,0}\ge0\).
Taking \(i=1\) in \eqref{eq:Jacobi-like-h-minor} and passing to
the limit in \eqref{eq:Jacobi-like-h-limit} gives \(h_N\ge0\), hence \(h_N>0\).

In case~\textnormal{(i)}, \(a_r-b_j\le a_q-b_1<1\) for all \(r,j\).
Lemma~\ref{lem:Jacobi-ordinary-normality} therefore gives normality in
both cases. In case~\textnormal{(i)}, the ordering in \eqref{eq:Jacobi-like-Newton-prefix-separation} gives \(\xi_N-\eta_j>0\) for \(j\le N\), proving \(h_N>0\).
In case~\textnormal{(ii)}, the excluded coincidences make every
numerator factor nonzero, and exactly \(\mathfrak c(0,N)\) of those factors
are negative. Consequently
\begin{equation}
 \label{eq:Jacobi-like-h-exterior-sign}
 \operatorname{sgn}h_N=(-1)^{\mathfrak c(0,N)}.
\end{equation}
The parity condition in \textnormal{(ii)} gives \(h_N>0\) by \eqref{eq:Jacobi-like-h-exterior-sign}.

Finally, the \(N\)-th recurrence relation is \(xB_N(x) = \sum_{M=N-p}^{N+q} T_{N,M}B_M(x)\), with negative indices omitted. Divide by
\((1-x)^{\delta}/\Gamma(\delta+1)\) and let
\(x\uparrow1\). This gives
\((Th)_N=h_N\).
\end{proof}

\begin{corollary}[Markov normalization from entrywise positivity]
\label{cor:Jacobi-like-entrywise-Markov-general}
Let \(T\) be a nonnegative \((p,q)\)-band matrix and suppose that
\(h>0\) and \(Th=h\). Put
\(H=\diag(h_N)\). The following conjugation is an entrywise identity;
it does not assume that \(H\) and \(H^{-1}\) are bounded operators. Then \(P=H^{-1}TH\) is a row-stochastic finite-band matrix. It is bounded on every
\(\ell^\sigma(\mathbb N_0)\), \(1\le\sigma\le\infty\), with
\[
\|P\|_\infty=1,\qquad
\|P\|_1\le p+q+1,\qquad
\|P\|_{\ell^\sigma\to\ell^\sigma}
\le(p+q+1)^{1/\sigma}.
\]
If every active entry of \(T\) is strictly positive, this Markov chain is
irreducible and aperiodic.
\end{corollary}

\begin{proof}
Positive diagonal conjugation preserves the signs, while \(Th=h\) gives
\(P\one=\one\). Every column has at most \(p+q+1\) entries, all at most
one, which proves the endpoint norm bounds; interpolation gives the
remaining spaces. In the strict case
\(P_{N,N+1}>0\), \(P_{N,N-1}>0\) for \(N\ge1\), and \(P_{N,N}>0\).
The nearest-neighbor moves connect \(\mathbb N_0\), and the self-loop
makes its period one.
\end{proof}

\begin{corollary}[Markov normalization on the one-row boundary]
\label{cor:Jacobi-one-row-normalization}
Let \(q=1\) and take the Jacobi--Pi\~neiro weights
\(x^{\widehat\alpha_i}(1-x)^\gamma\) on \((0,1)\), where
\(\widehat\alpha_i=\alpha_i+a_1>-1\), \(\gamma=b_1-a_1>-1\), and
\(\widehat\alpha_i-\widehat\alpha_j\notin\mathbb Z\) for \(i\ne j\).
Let \(P_N\) denote their monic step-line polynomials.
Whenever its recurrence matrix is nonnegative in its
allowed band positions, put \(h_N=P_N(1)\) and \(H=\diag(h_N)\).  Then \(h_N>0\),
\(Th=h\), and \(P=H^{-1}TH\) is a row-stochastic finite-band matrix, bounded on every
\(\ell^\sigma(\mathbb N_0)\), \(1\le\sigma\le\infty\).  If every active
entry of \(T\) is strictly positive, the chain with transition matrix
\(P\) is irreducible and aperiodic.
\end{corollary}

\begin{proof}
All zeros of \(P_N\) lie in \((0,1)\), so \(P_N(1)>0\).
Evaluation of \eqref{eq:JP-step-recurrence} at one gives \(Th=h\).
Corollary~\ref{cor:Jacobi-like-entrywise-Markov-general} now applies
with \(q=1\).
\end{proof}

\begin{corollary}[Stochastic normalization of the entrywise-positive region]
\label{cor:Jacobi-like-entrywise-positive-normalization}
Let \(p\ge1\), \(q\ge2\), \(a_1<\cdots<a_q\), \(b_1<\cdots<b_q\),
\(a_h\le b_h\) for every \(h\), \(a_1>-1\), and \(a_q<b_1+1\).
Assume \(\alpha_i+a_1>-1\) for every \(i\) and
\(\alpha_i-\alpha_j\notin\mathbb Z\) for \(i\ne j\).
Order the column exponents as \(\beta_1<\cdots<\beta_p\) and let
\(M=\lfloor\beta_p-\beta_1\rfloor\). For each \(a\in\{1,\ldots,p\}\)
and integer \(h\ge1\), suppose that the number of \(b>a\) with
\(\lfloor\beta_b-\beta_a\rfloor=h\) is even. Assume also \(T_{N,j}>0\)
for \(0\le N<p(M+1)\) and \(\max(0,N-p+1)\le j\le N+q-1\).
Then every
active entry of \(T\) is positive, the vector \(h\) in
\eqref{eq:Jacobi-like-h-vector} satisfies \(h>0\) and \(Th=h\), and \(P=\diag(h)^{-1}T\diag(h)\) is a bounded row-stochastic matrix. Its chain is irreducible and
aperiodic. The same conclusion holds for \(p=2\), \(q=3\),
\(\boldsymbol\alpha=(-1/6,1/6)\), \(\boldsymbol a=(0,31/20,8/5)\),
and \(\boldsymbol b=(1/2,2,3)\).
\end{corollary}

\begin{proof}
Theorem~\ref{thm:Jacobi-like-entrywise-finite-test} gives positivity
at every permitted position. The example at \eqref{eq:Jacobi-like-entrywise-q3-exterior-point}
establishes the same property for the specified exterior point. Proposition~\ref{prop:Jacobi-like-positive-h}
therefore gives \(h>0\) and \(Th=h\) in both cases. Corollary~\ref{cor:Jacobi-like-entrywise-Markov-general}
gives the assertions about the chain.
\end{proof}

\begin{corollary}[Transition and return formulas after Markov normalization]
\label{cor:Jacobi-like-Markov-kernels}
Suppose that all Jacobi mixed moments
\(\int_0^1 x^{n+\alpha_i}w_j(x)\,\dd x\), \(n\in\Nzero\), are finite,
that every leading moment determinant is nonzero, and that \(T\) is
entrywise nonnegative. For
\(q\ge2\) with \(a_1<\cdots<a_q\), \(b_1<\cdots<b_q\), \(a_h\le b_h\)
for all \(h\), \(a_1>-1\), \(\alpha_i+a_1>-1\) for every \(i\), and
\(\alpha_i-\alpha_j\notin\mathbb Z\) for \(i\ne j\), take
\(h_N=\sum_{j=1}^q B_N^{(j)}(1)\). For \(q=1\) with
\(\alpha_i+a_1>-1\), \(b_1-a_1>-1\), and
\(\alpha_i-\alpha_j\notin\mathbb Z\) for \(i\ne j\), take
\(h_N=P_N(1)\), where \(P_N\) is the monic step-line polynomial.
For other Jacobi data assume that the endpoint values
\(h_N=\sum_{j=1}^q B_N^{(j)}(1)\) are strictly positive and satisfy \(Th=h\).
Put
\(H=\diag(h_N)\) and
\begin{equation}
\label{eq:Jacobi-like-Markov-kernel}
P\coloneq H^{-1}TH.
\end{equation}
Then \(P\) is a bounded Markov transition matrix. This rescaling by \(h\)
makes every row sum to one and is called the Doob \(h\)-transform
\cite{Doob1957,Doob1984}. Its entries are \(P_{N,M}=h_M T_{N,M}/h_N\) for \(N,M\in\Nzero\).
Set \(\widetilde{\mathbf B}=H^{-1}\mathbf B\) and
\(\widetilde{\mathbf A}=H\mathbf A\). In components,
\(\widetilde B_N^{(j)}=B_N^{(j)}/h_N\) and
\(\widetilde A_M^{(\ell)}=h_MA_M^{(\ell)}\).
Then every \(k\)-step transition probability has the integral formula
\begin{equation}
\label{eq:Jacobi-like-discrete-KM}
\bigl(P^k\bigr)_{N,M}
=\int_0^1x^k\widetilde B_N(x)
\widetilde A_M(x)\,\dd x
=\sum_{j=1}^{q}\sum_{\ell=1}^{p}
\int_0^1x^k
\widetilde B_N^{(j)}(x)
\widetilde A_M^{(\ell)}(x)
w_j(x)x^{\alpha_\ell}\,\dd x.
\end{equation}
If the discrete chain is run at the event times of a Poisson process of
rate \(\varrho>0\), its generator is \(Q_{\varrho}=\varrho(P-I)\), and
\begin{equation}
\label{eq:Jacobi-like-continuous-KM}
\bigl(\e^{tQ_{\varrho}}\bigr)_{N,M}
=\int_0^1\e^{-\varrho t(1-x)}\widetilde B_N(x)
\widetilde A_M(x)\,\dd x
=\sum_{j=1}^{q}\sum_{\ell=1}^{p}
\int_0^1\e^{-\varrho t(1-x)}
\widetilde B_N^{(j)}(x)
\widetilde A_M^{(\ell)}(x)
w_j(x)x^{\alpha_\ell}\,\dd x.
\end{equation}
Let \(\tau_N^+\coloneq\inf\{k\ge1:X_k=N\}\) denote the first positive
return time. Its generating function is
\(F_N(z)\coloneq\mathbb E_N[z^{\tau_N^+};\,\tau_N^+<\infty]\).
For \(0\le z<1\), the generating functions of returns and first returns
to state \(N\) are
\begin{equation}
\label{eq:Jacobi-like-general-first-return}
G_N(z)
\coloneq\sum_{k\ge0}(P^k)_{N,N}z^k
=\int_0^1
\frac{\widetilde B_N(x)\widetilde A_N(x)}{1-zx}\,\dd x,
\qquad
F_N(z)=1-\frac1{G_N(z)}.
\end{equation}
\end{corollary}

\begin{proof}
For the ordered row data, Proposition~\ref{prop:Jacobi-like-positive-h}
gives \(h>0\) and \(Th=h\). For the one-row weights this follows from
Corollary~\ref{cor:Jacobi-one-row-normalization}. In the remaining case
both properties are hypotheses.
Corollary~\ref{cor:Jacobi-like-entrywise-Markov-general} gives the
stochastic matrix. Apply Proposition~\ref{prop:common-Markov-formulas}
with \(c=1\), the displayed fixed vector \(h\), and
\(\mathrm d\nu_{N,M}(x)=B_N(x)A_M(x)\,\mathrm{d}x\).
The moment identity follows from the recurrence and
\eqref{eq:Jacobi-like-biorthogonality}, as explained after that
proposition. Expanding the two mixed forms gives the double sums.
The Poisson and first-return formulas are
\eqref{eq:common-Poisson-transitions} and
\eqref{eq:common-return-functions} with this same measure.
\end{proof}

\subsection{The common binomial chain, return laws and fixed-state transitions}
\label{subsec:Jacobi-return-decay}

The return law at zero, obtained from the first row weight and the first
column power, leads to the binomial family in which the full Jacobi and
Toeplitz transition matrices coincide. For the wider Jacobi family the
upper endpoint determines the decay of first returns and, under
irreducibility, of transitions between fixed states.

\begin{proposition}[Jacobi origin returns and recurrence]
\label{prop:Jacobi-origin-returns}
Suppose that the Jacobi mixed moments exist, every leading moment determinant
is nonzero, and \(T\) is entrywise nonnegative. For \(q\ge2\), assume
\(a_h\le b_h\) for every \(h\) and that \(h_N=\sum_{j=1}^q B_N^{(j)}(1)\)
is strictly positive and satisfies \(Th=h\). For \(q=1\), take
\(\alpha_i+a_1>-1\) for every \(i\), \(b_1-a_1>-1\), and
\(\alpha_i-\alpha_j\notin\mathbb Z\) for \(i\ne j\), and put \(h_N=P_N(1)\)
for the monic Jacobi--Pi\~neiro step-line polynomial \(P_N\).
Let \(P=\diag(h)^{-1}T\diag(h)\).
Put
\[
 s_0\coloneq1+\alpha_1,\qquad
 \delta\coloneq\sum_{h=1}^{q}(b_h-a_h),\qquad
 \mu_0\coloneq
 \frac{\Gamma(s_0+a_1)}{\Gamma(s_0+b_1+1)}
 \prod_{h=2}^{q}\frac{\Gamma(s_0+a_h)}{\Gamma(s_0+b_h)}.
\]
Thus \(\mu_0=\int_0^1x^{\alpha_1}w_1(x)\,\mathrm{d}x>0\)
and \(\delta>-1\). For every \(n\in\Nzero\),
\begin{equation}\label{eq:Jacobi-origin-return-exact}
 u_n\coloneq(P^n)_{0,0}
 =\frac{(s_0+a_1)_n}{(s_0+b_1+1)_n}
       \prod_{h=2}^{q}\frac{(s_0+a_h)_n}{(s_0+b_h)_n}.
\end{equation}
Consequently
\begin{equation}\label{eq:Jacobi-origin-return-asymptotic}
 u_n\sim\frac1{\mu_0}n^{-(\delta+1)},\qquad n\to\infty.
\end{equation}
For \(|z|<1\), the return generating function is
\begin{equation}\label{eq:Jacobi-origin-return-hypergeometric}
 G_0(z)={}_{q+1}F_q\left(
 \begin{matrix}1,s_0+a_1,\ldots,s_0+a_q\\s_0+b_1+1,s_0+b_2,\ldots,s_0+b_q\end{matrix};z\right),
\end{equation}
and the first-return generating function is \(F_0(z)=1-G_0(z)^{-1}\).
If the chain is irreducible, it is transient for \(\delta>0\) and
null recurrent for \(-1<\delta\le0\). In the transient case its
expected total number of visits to zero, counting time zero, is
\(G_0(1)\), and its probability of a positive return is
\(1-G_0(1)^{-1}\).
\end{proposition}
\begin{proof}
The first row of the unit lower Gauss--Borel factor is the first
coordinate row. The definitions of the mixed forms therefore give
\(B_0(x)=w_1(x)\) and \(A_0(x)=x^{\alpha_1}/\mu_0\).
The diagonal normalization of the Markov matrix cancels at equal
initial and final states. Hence
\(u_n=\frac1{\mu_0}\int_0^1x^{n+\alpha_1}w_1(x)\,\mathrm{d}x\).
Insert \(s=s_0+n\) in \eqref{eq:Jacobi-like-weight-Mellin} and
combine its first denominator as
\((s+b_1)\Gamma(s+b_1)=\Gamma(s+b_1+1)\).
Dividing by the value at \(n=0\) gives
\eqref{eq:Jacobi-origin-return-exact}. This combined expression remains
valid after the allowed Gamma cancellations and throughout the stated
one-row domain; all its displayed Gamma arguments are positive.

For fixed real \(u,v\),
\(\Gamma(n+u)/\Gamma(n+v)\sim n^{u-v}\) as \(n\to\infty\).
There are \(q\) numerator and denominator factors, and the sum of
the differences of their arguments is \(-\delta-1\).
The remaining constant is \(\mu_0^{-1}\), proving
\eqref{eq:Jacobi-origin-return-asymptotic}.
In the hypergeometric series the factor \((1)_n=n!\) cancels the
series factorial, giving exactly the coefficients in
\eqref{eq:Jacobi-origin-return-exact}. The renewal identity
\eqref{eq:common-return-functions} gives \(F_0\).

The positive series \(\sum_n u_n\) converges exactly when
\(\delta>0\), by comparison with \(n^{-(\delta+1)}\).
Finiteness of this sum is the return criterion for transience.
When it diverges, the renewal identity, with \(z\uparrow1\), gives
\(F_0(1)=1\), so zero is recurrent. Since \(\delta+1>0\), one also
has \(u_n\to0\); its Ces\`aro mean is zero. The reciprocal-mean-return
identity for an irreducible recurrent chain then gives infinite mean
return time, that is, null recurrence. Irreducibility transfers the
classification to every state. The two transient-case formulas follow
from the same return series and renewal identity.
\end{proof}

The scalar density in this proof is
\(x^{\alpha_1}w_1(x)/\mu_0\). Near one it is asymptotic to
\((1-x)^\delta/(\mu_0\Gamma(\delta+1))\); its power determines
\eqref{eq:Jacobi-origin-return-asymptotic}. For the conservative
Chebyshev transform, the corresponding endpoint power is \(1/2\),
and the return exponent is \(3/2\), as proved in
Corollary~\ref{cor:walk-transform-transience}. In the weak pairwise
Jacobi domain \(\delta\ge0\), and its recurrent boundary \(\delta=0\)
is exactly complete pairwise Gamma cancellation. The range
\(-1<\delta<0\) belongs to the one-row extension.

For the symbol polynomial \(P(z)=(1+z)^{r+1}\), Ma\~nas
\cite[Example~4.58, (4.145)]{ManasBTPChebyshev2026} identified the scalar
right polynomials of the binomial Toeplitz matrix of bandwidth \((r,1)\)
with Lima's monic polynomials on \([0,1]\) after rescaling the spectral
variable. Lima~\cite[Theorem~8.5]{Lima2023Hypergeometric} gave their
constant recurrence coefficients and orthogonality measures. Transposing
the Toeplitz matrix puts the scalar polynomials on the dual side. The
following theorem identifies them with those of a Jacobi system of
bandwidth \((1,r)\) and determines its endpoint normalization.
For \(r=2\), Branquinho, D\'iaz, Foulqui\'e-Moreno and Ma\~nas
\cite[Section~4.3]{BDFMUniformMarkov} gave the stochastic bidiagonal factors.

\begin{theorem}[Lima's polynomials and the common binomial Markov chain]
\label{thm:common-binomial}
Fix an integer \(r\ge1\), take \((p,q)=(1,r)\) and put \(d\coloneq r+1\) and
\(\lambda_+\coloneq d^d/r^r\). For the Toeplitz symbol polynomial take
\(P(z)=(1+z)^d\). For the Jacobi system take \(\alpha_1=0\),
\(a_k=k/d\) and \(b_k=k/r\) for \(k\in\{1,\ldots,r\}\), or the simultaneous shift
\((a_k+c,b_k+c,\alpha_1-c)\) with \(c>-1-1/d\).
\begin{enumerate}[label=\textnormal{(\roman*)}]
\item Let \(\Pi_n\) be Lima's monic binomial polynomial of degree \(n\)
on \([0,1]\). For every \(n\in\Nzero\), the scalar dual Jacobi polynomial
satisfies \(\mathcal U_{n,n}A_n^{(1)}(x)=\Pi_n(x)\).
\item The conservative transform of the centered Toeplitz walk and the
endpoint-normalized Jacobi chain have the same transition matrix,
given by
\begin{equation}\label{eq:common-binomial}
 P_{i,j}=\frac{j+1}{i+1}\,\frac{r^{\,i-j}}{\lambda_+}
             \binom{d}{j-i+1},\qquad i,j\in\Nzero.
\end{equation}
The binomial coefficient is zero outside its usual range. With the
Fuss--Catalan numbers \(\mathrm{FC}_d(m)\coloneq\binom{dm}{m}/((d-1)m+1)\),
the origin returns satisfy \(\lambda_+^n(P^n)_{0,0}=\mathrm{FC}_d(n+1)\).
\end{enumerate}
\end{theorem}
\begin{proof}
Put \(S_{i,j}\coloneq\lambda_+^{-1}\binom d{j-i+1}\) for \(i,j\in\Nzero\)
and \(E_{i,n}\coloneq(S^n)_{i,0}\). With unscaled weights
\(\binom d{k+1}\) for a jump of size \(k\), let \(W(t)\) be the generating
series for first passage from zero to \(-1\). A first jump of size
\(k\in\{-1,\ldots,r\}\) is followed by \(k+1\) successive first descents
of one level. Hence \(W=t(1+W)^d\) and \(W(0)=0\).
Appending one downward step, of weight one, identifies the paths counted
by \(\lambda_+^n E_{i,n}\) with first passages from \(i\) to \(-1\)
of length \(n+1\). Their generating series is \(W^{i+1}\).
Lagrange inversion gives
\begin{equation}\label{eq:binomial-path-moments}
 E_{i,n}=\frac{i+1}{(n+1)\lambda_+^n}\binom{d(n+1)}{n-i},
 \qquad \frac{E_{i,n}}{E_{0,n}}=
 \frac{(i+1)n^{\underline i}}{(rn+r+2)_i},
\end{equation}
where \(n^{\underline i}\) denotes the falling factorial. Thus \(E\) is
upper triangular with \(E_{i,i}=\lambda_+^{-i}\).

Take first \(\alpha_1=0\) and set \(m_j(n)\coloneq\int_0^1 x^n w_j(x)\,\mathrm{d}x\).
The Mellin formula \eqref{eq:Jacobi-like-weight-Mellin} gives
\(m_j(n)/m_1(n)=(rn+r+1)/(rn+r+j)\). The Gamma multiplication
formula applied to \eqref{eq:binomial-path-moments} at \(i=0\) yields
\begin{equation}\label{eq:binomial-origin}
 E_{0,n}=\frac{m_1(n)}{m_1(0)}
 =\frac{(1+1/d)_n}{(2+1/r)_n}
       \prod_{k=2}^r\frac{(1+k/d)_n}{(1+k/r)_n}.
\end{equation}
These normalized scalar moments are those of Lima
\cite[Theorem~8.5(c), (8.28) with \(k=0\)]{Lima2023Hypergeometric}.
For each \(s\in\{0,\ldots,r-1\}\), the functions \(m_j(n)/m_1(n)\)
for \(j\in\{1,\ldots,s+1\}\) and the functions \(E_{i,n}/E_{0,n}\)
for \(i\in\{0,\ldots,s\}\) span the same space of rational functions
of \(n\). Each list starts with the constant one. At step \(s\ge1\)
both new functions are bounded at infinity, have only simple poles among
the zeros of \((rn+r+2)_s\), and have nonzero residue at the new pole
\(rn+r+s+1=0\). For the second list this follows since all zeros of
\(n^{\underline s}\) are nonnegative. By partial fractions both lists
are bases of the constants and those \(s\) simple fractions. In particular
\(m_{s+1}(n)=\sum_{i=0}^s c_{s,i}E_{i,n}\) with \(c_{s,s}\ne0\).

The Jacobi moment matrix has row \(\mathscr M_{ru+s,n}=m_{s+1}(n+u)\).
Since \(E_{i,n+u}=\sum_j(S^u)_{i,j}E_{j,n}\), this row is a combination of
rows \(0,\ldots,ru+s\) of \(E\). The coefficient of the last row is
\(c_{s,s}\lambda_+^{-u}\), from the unique path of \(u\) jumps of size
\(r\) starting at \(s\). Consequently \(\mathscr M=\Theta E\) with
\(\Theta\) lower triangular and invertible. With
\(D_\Theta\coloneq\diag(\Theta_{i,i})_{i\in\Nzero}\), the Gauss--Borel factors
are \(\mathcal L=\Theta D_\Theta^{-1}\) and \(\mathcal U=D_\Theta E\).
Row \(i+r\) of \(\mathscr M\) is row \(i\) shifted by one moment, while
\(E_{i,n+1}=(SE)_{i,n}\). Thus \((\Lambda_r\Theta)E=\Theta SE\).
Each row on the left of \(E\) in either product has finite support, so
upper triangularity and the nonzero diagonal of \(E\) give
\(\Lambda_r\Theta=\Theta S\). Equation~\eqref{eq:Jacobi-like-recurrence}
now gives \(T=\mathcal L^{-1}\Lambda_r\mathcal L=D_\Theta S D_\Theta^{-1}\).

For \(p=1\), the leading coefficient of \(A_n^{(1)}\) is
\(\mathcal U_{n,n}^{-1}\) by \eqref{eq:Jacobi-like-explicit-components}.
Put \(Q_n\coloneq\mathcal U_{n,n}A_n^{(1)}\), so that \(Q_n\) is monic
and \(Q_0=1\). The dual recurrence acts by \(T^{\mathsf T}\), and
\(\mathcal U_{n,n}=\Theta_{n,n}\lambda_+^{-n}\). Thus the coefficient
of \(Q_j\) in \(xQ_n\) is
\((\mathcal U_{n,n}/\mathcal U_{j,j})T_{j,n}=\lambda_+^{j-n}S_{j,n}\).
The superdiagonal of this Hessenberg recurrence is one, and
\[
 xQ_n=Q_{n+1}+\sum_{k=0}^{\min(n,r)}
       \binom{d}{k+1}\lambda_+^{-(k+1)}Q_{n-k}.
\]
Lima's recurrence \cite[Theorem~8.5(a), (8.25)]{Lima2023Hypergeometric}
has the same coefficients and initial value. Induction on \(n\) gives
\(Q_n=\Pi_n\), proving~\textnormal{(i)}.

For \textnormal{(ii)}, the Mellin formula gives for each fixed \(i\)
\(\mathscr M_{i,n}/m_1(n)\to1\) as \(n\to\infty\).
The endpoint vector \eqref{eq:Jacobi-like-h-vector} is
\(h=\mathcal L^{-1}\one\), and each row of \(\mathcal L^{-1}\) is finite. Thus
\[
 h_i=\lim_{n\to\infty}\frac{\mathcal U_{i,n}}{m_1(n)}
     =\frac{\Theta_{i,i}}{\Theta_{0,0}}
       \lim_{n\to\infty}\frac{E_{i,n}}{E_{0,n}}
     =\frac{\Theta_{i,i}}{\Theta_{0,0}}(i+1)r^{-i},
\]
since \(\Theta_{0,0}=m_1(0)\). Proposition~\ref{prop:Jacobi-like-positive-h}
gives \(h>0\), as \(a_r<b_1+1\). Substitution into \(P_{i,j}=T_{i,j}h_j/h_i\)
gives \eqref{eq:common-binomial}. On the Toeplitz side the centered tilt
is \(z_+=r\) by \eqref{eq:centered-binomial}, and the only position at
absorption is \(-1\). Hence \eqref{eq:overshoot-harmonic} gives
\(\mathfrak h_i=i+1\), and \eqref{eq:conservative-transform} gives the same
entry for all \(i,j\), including \(i=0\). On paths from zero back to zero
the diagonal factors cancel, so \((P^n)_{0,0}=E_{0,n}\). The first formula
in \eqref{eq:binomial-path-moments} gives the shifted Fuss--Catalan number.
The admissible parameter shift leaves the step-line moments
\eqref{eq:Jacobi-like-step-line-moment} unchanged, so the same Gauss--Borel
factors give the polynomial coefficients and the endpoint normalization
for every stated shift.
\end{proof}

\begin{corollary}[Bidiagonal factors of the common chain]
\label{cor:binomial-factors}
For an integer \(r\ge1\), let \(p=1\), \(q=r\), \(\alpha_1=-c\),
\(a_k=k/(r+1)+c\), and \(b_k=k/r+c\) for \(k\in\{1,\ldots,r\}\),
where \(c>-1-1/(r+1)\). The endpoint-normalized Jacobi transition
matrix \(P\) has the stochastic bidiagonal factorization \(P=VU^r\). The upper factor has
\(U_{i,i+1}=1/(r+1)\), the lower factor has
\(V_{i,i-1}=ri/((r+1)(i+1))\) for \(i\ge1\), and each remaining row mass
is assigned to the diagonal. The Jacobi recurrence is bounded and BTP.
Its prescribed Christoffel factorization is positive if and only if
\(r\in\{1,2\}\).
\end{corollary}
\begin{proof}
After the lower step, the number of upward moves in the \(r\) upper steps
is binomial with parameters \(r\) and \(1/(r+1)\). Conditioning on the
lower step and applying Pascal's identity gives \eqref{eq:common-binomial},
also at zero where the lower step stays. For \(r\ge2\) the cyclic
\(b\)-spacings are \(1/r\), and \(a_r<b_1+1\). Theorems
\ref{thm:Jacobi-ordinary-boundedness} and~\ref{thm:Jacobi-like-BTP-region}
give boundedness and BTP. Since \(r\) and \(r+1\) are coprime the two
lists are disjoint, and the prescribed condition in
Theorem~\ref{thm:Jacobi-like-PBF-region} becomes
\(a_{r-1}=(r-1)/(r+1)<b_1=1/r\), which holds only for \(r=2\)
among these indices. For \(r=1\) the scalar shifted Chebyshev recurrence
has constant diagonals. Its single lower and upper Christoffel factors
are positive by uniqueness of the triangular factorization applied to the
positive factors \(V,U\) after undoing the endpoint normalization.
\end{proof}

\smallskip
\noindent\emph{Remark (the Jacobi--Pi\~neiro orientation).}
Let \(r\ge1\) and put \(c_r\coloneq r^r/(r+1)^{r+1}\). In bandwidth
\((r,1)\), the rescaled binomial Toeplitz matrix gives Lima's monic
polynomials in every degree \cite[Example~4.58, (4.145)]{ManasBTPChebyshev2026}.
In the same bandwidth, take the weights \(x^{\widehat\alpha_i}(1-x)^\gamma\)
with \(\widehat\alpha_i,\gamma>-1\) and
\(\widehat\alpha_i-\widehat\alpha_j\notin\mathbb Z\) for \(i\ne j\).
The Jacobi system gives the monic step-line Jacobi--Pi\~neiro polynomials of
\eqref{eq:JP-step-recurrence}.
Their recurrence coefficients satisfy
\(b_n^{(k)}\to\binom{r+1}{k+1}c_r^{k+1}\) as \(n\to\infty\) for
\(k\in\{0,\ldots,r\}\). These limits are the constant coefficients
of the binomial recurrence \cite[(8.17), (8.25) and Section~8.4]{Lima2023Hypergeometric}.

For \(r>1\) the two monic sequences are distinct for every admissible
choice of Jacobi--Pi\~neiro parameters. For a monic step-line sequence \((Q_n)_{n\ge0}\), its
normalized first functional is determined on this basis by
\(\ell(Q_0)=1\) and \(\ell(Q_n)=0\) for \(n\ge1\). With the
Jacobi--Pi\~neiro weight \(x^{\widehat\alpha_1}(1-x)^\gamma\) its
moments \(m_n\coloneq\ell(x^n)\) satisfy
\(m_{n+1}/m_n=(n+\widehat\alpha_1+1)/(n+\widehat\alpha_1+\gamma+2)\).
For the binomial polynomials the corresponding ratio from
\eqref{eq:binomial-origin} has reduced degree \(r\) in both numerator
and denominator, since \(r\) and \(r+1\) are coprime. Whenever the
Jacobi--Pi\~neiro recurrence gives a Markov chain, its origin returns
are the normalized beta moments. The centered binomial chain has the
origin returns in \eqref{eq:binomial-origin} in either orientation,
since transposition preserves the centered spectral scale and the powers
at zero, and diagonal factors cancel on return paths. The exact Jacobi identification in
Theorem~\ref{thm:common-binomial} uses the orientation \((1,r)\).
At \(r=1\) the two orientations agree, and
\(\widehat\alpha_1=\gamma=1/2\) gives the common monic sequence
\(4^{-n}U_n(2x-1)\).

Within the ordered pairwise domain of bandwidth \((1,r)\), the origin
law determines the parameters in Theorem~\ref{thm:common-binomial} up to
the stated shift. Indeed the reduced moment ratio in
\eqref{eq:binomial-origin} and \eqref{eq:Jacobi-origin-return-exact}
determine the ordered list \(\alpha_1+a_j=j/(r+1)\) and the unordered
list consisting of \(\alpha_1+b_1+1\) and \(\alpha_1+b_j\) for
\(j\in\{2,\ldots,r\}\). Its only member greater than one is \(1+1/r\).
Since \(\alpha_1+b_1\ge\alpha_1+a_1>0\), this identifies the first
row, and the ordering identifies the others.

Penson and {\.{Z}}yczkowski \cite{PensonZyczkowski2011} gave Meijer
\(G\)-densities for the Fuss--Catalan moments. Here the shift by one is
visible already at the origin. For \(r=1\) the orthogonality weight \(x^{\alpha_1}w_1(x)\) is proportional to
\(x^{1/2}(1-x)^{1/2}\), the normalized polynomials are
\(U_i(2x-1)/(i+1)\), and \(E_{0,n}=(3/2)_n/(3)_n\).
The centered increments \(-1,0,1\) then have weights \(1,2,1\) divided by four.
Reflecting an initial path segment through its first visit to \(-1\)
identifies the paths that leave \(\Nzero\) with all paths from \(-i-2\)
to \(j\), preserving these weights. The unrestricted path count from
\(i\) to \(j\) is \(\binom{2n}{n+j-i}\). Thus for \(i,j,n\in\Nzero\),
\begin{equation}\label{eq:common-scalar-reflection}
 (P^n)_{i,j}=\frac{j+1}{i+1}\,4^{-n}
 \left[\binom{2n}{n+j-i}-\binom{2n}{n+j+i+2}\right].
\end{equation}

For chains with a spectral PBF representation, Ma\~nas~\cite[Theorem~4.9
and Corollary~4.10]{ManasMarkov2026} obtained limits for transitions
between fixed states and the critical first-return tail. In the mixed
Pi\~neiro specialization the coefficient at the arrival state is
\(h_jA_j(1)\)~\cite[Proposition~8.4]{ManasMarkov2026}. The Jacobi
endpoint formula gives this coefficient on the wider weight domain
of Proposition~\ref{prop:Jacobi-origin-returns}.

\begin{proposition}[Transitions between fixed states]
\label{prop:Jacobi-fixed-state-asymptotics}
Suppose that the Jacobi mixed moments exist, every leading moment determinant
is nonzero, and \(T\) is entrywise nonnegative. For \(q\ge2\), assume
\(a_h\le b_h\) for every \(h\) and that \(h_N=\sum_{j=1}^q B_N^{(j)}(1)\)
is strictly positive and satisfies \(Th=h\). For \(q=1\), take
\(\alpha_i+a_1>-1\) for every \(i\), \(b_1-a_1>-1\), and
\(\alpha_i-\alpha_j\notin\mathbb Z\) for \(i\ne j\), and put \(h_N=P_N(1)\)
for the monic Jacobi--Pi\~neiro step-line polynomial \(P_N\).
Let \(P=\diag(h)^{-1}T\diag(h)\). Put \(\delta=\sum_{h=1}^q(b_h-a_h)\) and suppose that
\(P\) is irreducible. For fixed \(i,j\in\Nzero\), the
scalar dual form \(A_j\) satisfies \(A_j(1)>0\), and
\begin{equation}\label{eq:Jacobi-fixed-state-asymptotics}
 (P^n)_{i,j}\sim h_j A_j(1)n^{-1-\delta},\qquad n\to\infty .
\end{equation}
\end{proposition}
\begin{proof}
The form \(A_j\) is a finite sum of polynomials times column powers,
hence is continuous at one. By \eqref{eq:Jacobi-like-h-vector},
\[
 \lim_{x\uparrow1}\frac{h_jB_i(x)A_j(x)}{h_i(1-x)^\delta}
 =\frac{h_j A_j(1)}{\Gamma(1+\delta)}.
\]
For the one-row extension the same limit follows from the beta weight
and the evaluation of the monic polynomial at one.
In \eqref{eq:Jacobi-like-discrete-KM} the integral up to any fixed
\(r<1\) is exponentially small by absolute integrability.
Since \(\int_0^1x^n(1-x)^\delta\dd x\sim
\Gamma(1+\delta)n^{-1-\delta}\) as \(n\to\infty\), it follows that
\(n^{1+\delta}(P^n)_{i,j}\to h_jA_j(1)\).
Choose \(k\in\Nzero\) with \((P^k)_{0,j}>0\). The Markov property gives
\((P^{n+k})_{0,j}\ge (P^n)_{0,0}(P^k)_{0,j}\).
Together with \eqref{eq:Jacobi-origin-return-asymptotic}, this yields
\(h_jA_j(1)\ge (P^k)_{0,j}/\mu_0>0\).
\end{proof}

For birth and death chains, Dette~\cite[Theorem~1.1]{Dette2001FirstReturn}
expressed first returns to the origin as moments of the first associated
orthogonality measure. For the mixed Jacobi chains the scalar return
measure at zero likewise determines the first-return law.

\begin{proposition}[First returns to the origin]
\label{prop:Jacobi-first-return-asymptotics}
Suppose that the Jacobi mixed moments exist, every leading moment determinant
is nonzero, and \(T\) is entrywise nonnegative. For \(q\ge2\), assume
\(a_h\le b_h\) for every \(h\) and that \(h_N=\sum_{j=1}^q B_N^{(j)}(1)\)
is strictly positive and satisfies \(Th=h\). For \(q=1\), take
\(\alpha_i+a_1>-1\) for every \(i\), \(b_1-a_1>-1\), and
\(\alpha_i-\alpha_j\notin\mathbb Z\) for \(i\ne j\), and put \(h_N=P_N(1)\)
for the monic Jacobi--Pi\~neiro step-line polynomial \(P_N\).
Let \(P=\diag(h)^{-1}T\diag(h)\). Put \(\delta=\sum_{h=1}^q(b_h-a_h)\),
\(\mu_0=\int_0^1 x^{\alpha_1}w_1(x)\,\dd x\), and
\(G_0(1)=\sum_{n\ge0}(P^n)_{0,0}\).
The probabilities \(f_n\coloneq\mathbb P_0[\tau_0^+=n]\) of a first
positive return to zero satisfy
\begin{equation}\label{eq:Jacobi-first-return-asymptotics}
 f_n\sim
 \begin{cases}
 \dfrac{n^{-1-\delta}}{\mu_0G_0(1)^2},& \delta>0,\\[6pt]
 \dfrac{\mu_0}{n(\log n)^2},& \delta=0,\\[6pt]
 \dfrac{\mu_0\delta\sin(\pi\delta)}{\pi}\,n^{\delta-1},
       &-1<\delta<0,
 \end{cases}
 \qquad n\to\infty .
\end{equation}
The third case occurs in the one-row Jacobi--Pi\~neiro extension.
\end{proposition}
\begin{proof}
Write \(\dd\nu(x)=\rho(x)\dd x\) for the probability measure with density
\(\rho(x)=x^{\alpha_1}w_1(x)/\mu_0\). In \(L^2(\nu)\) let \(X\)
denote multiplication by \(x\) and \(Q\) the orthogonal projection onto
the complement of the constant function \(\one\). Define \(m(w)\coloneq\int_0^1(w-x)^{-1}\dd\nu(x)\),
\(a\coloneq\int_0^1 x\dd\nu(x)\) and \(v\coloneq QX\one\).
The compression \(J\) of \(X\) to \(QL^2(\nu)\) satisfies \(0\le J\le I\).
Let \(\sigma\) be its spectral measure at \(v\).
Taking the Schur complement of \(w-J\) gives
\[
 m_\sigma(w)\coloneq\int_0^1\frac{\dd\sigma(x)}{w-x}
 =w-a-\frac1{m(w)},\qquad w\in\mathbb C\setminus[0,1].
\]
Substitution of \(w=1/z\) in \(G_0(z)=m(1/z)/z\) and
\(F_0(z)=1-1/G_0(z)\) gives \(f_1=a\) and \(f_n=\int_0^1 x^{n-2}\dd\sigma(x)\) for \(n\ge2\).

Put \(K\coloneq1/(\mu_0\Gamma(1+\delta))\). Near \(t=0\),
\(\rho(1-t)=Kt^\delta g(t)\), where \(g\) is real analytic and
\(g(0)=1\). This follows directly from the beta weight for one row.
For several rows, the substitution \(x=\mathrm e^{-y}\) turns each
beta factor of positive gap \(d\) into \(y^{d-1}/\Gamma(d)\) times
an analytic function of value one at zero. In the first row the
first gap is increased by one and the factors of zero gap are omitted.
Scaling the convolution variables by \(y\) leaves an integral of
analytic factors over a fixed simplex with an integrable Dirichlet
weight. Their Taylor series converge uniformly there for \(y\) small.
The sum of the gaps is \(1+\delta\), and \(y=-\log(1-t)\) gives the
asserted form.

Write \(m_+(x)\coloneq \lim_{\epsilon\downarrow0}m(x+\mathrm i\epsilon)\).
On compact subintervals of \((1-\eta,1)\), for \(\eta>0\) small,
subtracting the value of the density at the pole gives the locally uniform limit
\[
 m_+(1-t)=\operatorname{PV}\int_0^1\frac{\rho(1-y)}{y-t}\dd y
              -\mathrm i\pi\rho(1-t).
\]
Its imaginary part is strictly negative there. Stieltjes inversion in
the formula for \(m_\sigma\) therefore gives
\(\dd\sigma(x)=\rho(x)|m_+(x)|^{-2}\dd x\) on this interval.
Moreover \(m(w)\to G_0(1)\in(0,\infty]\) as \(w\downarrow1\), so
\(m_\sigma(w)\) remains bounded and \(\sigma(\{1\})=0\).

For the principal value over \(0<y<\eta\), write
\(g(y)=g(t)+(g(y)-g(t))\). The divided difference of \(g\) is
bounded, so the second term contributes a finite limit as
\(t\downarrow0\). The first term involves
\(I_\delta(t)\coloneq\operatorname{PV}\int_0^\eta y^\delta/(y-t)\dd y\).
For \(\delta>0\), \(I_\delta(t)\to I_\delta(0)\).
Indeed, in the difference the interval \(0<y<2t\) contributes
\(\mathrm O(t^\delta)\) by scaling, and the remainder is bounded by
\(2t\int_{2t}^{\eta}y^{\delta-2}\dd y\to0\) as \(t\downarrow0\).
For \(\delta=0\) the integral is \(\log(\eta-t)-\log t\).
For \(-1<\delta<0\), scaling \(y=tu\) gives
\[
 \lim_{t\downarrow0}t^{-\delta}I_\delta(t)
 =\operatorname{PV}\int_0^\infty \frac{u^\delta}{u-1}\dd u
 =-\pi\cot(\pi\delta)
\]
by Euler's reflection formula. Substitution into
\(\rho_\sigma(1-t)=\rho(1-t)/|m_+(1-t)|^2\) yields, as \(t\downarrow0\),
\[
 \rho_\sigma(1-t)\sim
 \begin{cases}
 Kt^\delta/G_0(1)^2, &\delta>0,\\
 1/\bigl(K\log^2(1/t)\bigr), &\delta=0,\\
 \sin^2(\pi\delta)t^{-\delta}/(K\pi^2), &-1<\delta<0 .
 \end{cases}
\]
The contribution to \(f_n\) away from one decreases exponentially.
For either power the remaining moment is evaluated by the beta
integral. In the logarithmic case set \(t=u/n\). For
\(0<u\le\sqrt n\) the ratio
\(\log^2 n/\log^2(n/u)\) is at most four, and
\((1-u/n)^{n-2}\le\mathrm e^{-u/2}\) for \(n\ge4\).
For \(t>n^{-1/2}\) the moment factor is exponentially small in
\(\sqrt n\). Dominated convergence gives the middle equivalent in
\eqref{eq:Jacobi-first-return-asymptotics}. In the last case
\(\Gamma(1-\delta)\Gamma(1+\delta)=\pi\delta/\sin(\pi\delta)\)
gives the stated constant.
\end{proof}

\subsection{Stochastic bidiagonal factors}
\label{subsec:Jacobi-stochastic-factors}

In the cyclic BTP region normalization turns the Newton factors into
stochastic bidiagonal steps, and the same construction applies to the
prescribed Christoffel factors wherever they are positive. Positive
diagonal scaling preserves the signs of the band-compatible minors.

\begin{remark}[BTP under stochastic normalization]
Assume that \(h>0\), \(Th=h\), and \(T\) is banded totally positive.
Then its Markov normalization \(P=\diag(h)^{-1}T\diag(h)\) is also banded
totally positive, because
\[
\det P[I,J]
=\left(\prod_{i\in I}h_i^{-1}\right)
 \left(\prod_{j\in J}h_j\right)\det T[I,J].
\]
Thus the Markov kernel carries the same positive band-compatible minors.
\end{remark}

For the cyclic Jacobi BTP region, Theorem~\ref{thm:Jacobi-Newton-PBF}
supplies full positive factors. The next result first describes the
prescribed Christoffel factors; the following corollary applies the same
normalization to the alternative Newton factors.

\begin{corollary}[Stochastic resolution in the prescribed PBF region]
Let \(p,q\ge1\), \(\alpha_1<\cdots<\alpha_p<\alpha_1+1\),
\(a_1<\cdots<a_q\), \(b_1<\cdots<b_q\), \(a_h\le b_h\) for each \(h\),
\(a_1>-1\), \(\alpha_1+a_1>-1\), and \(a_q<b_1+1\).
Delete from the two ordered lists the longest initial sequence
\(b_1,\ldots,b_r\) whose members all occur in the \(a\)-list. If
\(m=q-r\ge2\), assume that the penultimate remaining \(a\) is smaller
than \(b_{r+1}\). Then \(h_N=\sum_{j=1}^q B_N^{(j)}(1)\) is positive
for every \(N\) and satisfies
\(Th=h\). The Markov kernel \(P=\diag(h)^{-1}T\diag(h)\) has the full
factorization
\begin{equation}
\label{eq:Jacobi-like-PBF-stochastic-factorization}
P=\widehat L_1\cdots\widehat L_p
\widehat U_q\cdots\widehat U_1,
\end{equation}
where every \(\widehat L_i\) is a down-or-stay transition matrix and every
\(\widehat U_j\) is an up-or-stay transition matrix. Thus one transition
of \(P\) is the prescribed ordered composition of exactly \(p+q\)
elementary random moves selected by the cyclic Christoffel chain.

Write \((\mathcal S_1,\ldots,\mathcal S_{p+q})=
(\widehat L_1,\ldots,\widehat L_p,\widehat U_q,\ldots,\widehat U_1)\).
If \(\Omega_{N,M}\) is the set of compatible intermediate-state paths
\(n_0=N,n_1,\ldots,n_{p+q}=M\), then
\begin{equation}
\label{eq:Jacobi-like-PBF-path-sum}
P_{N,M}
=\sum_{(n_r)\in\Omega_{N,M}}
\prod_{r=1}^{p+q}(\mathcal S_r)_{n_{r-1},n_r}.
\end{equation}
\end{corollary}

\begin{proof}
Theorem~\ref{thm:Jacobi-like-PBF-region} gives normality and a
nonnegative recurrence matrix. Proposition~\ref{prop:Jacobi-like-positive-h}
then gives \(h>0\) and \(Th=h\).

For the factors in \eqref{eq:Jacobi-like-PBF}, start with \(h^{[0]}=h\)
and define
\(h^{[j]}=U_jh^{[j-1]}\) for \(j\in\{1,\ldots,q\}\), followed by
\(h^{[q+k]}=L_{p+1-k}h^{[q+k-1]}\) for \(k\in\{1,\ldots,p\}\).
Every vector is strictly positive and \(h^{[p+q]}=h\). Put
\(H^{[r]}=\diag(h^{[r]})\) and set
\(\widehat U_j=(H^{[j]})^{-1}U_jH^{[j-1]}\) for \(j\in\{1,\ldots,q\}\)
and \(\widehat L_i=(H^{[p+q+1-i]})^{-1}L_iH^{[p+q-i]}\)
for \(i\in\{1,\ldots,p\}\).
These are the intermediate vectors of
Lemma~\ref{lem:common-stochastic-factors}, in the present factor order.
That lemma proves \eqref{eq:Jacobi-like-PBF-stochastic-factorization}.  Formula
\eqref{eq:Jacobi-like-PBF-path-sum} is ordinary matrix multiplication.
The vectors \(h^{[r]}\) are constructed in the reverse order because the
factors act on a column vector; a row distribution is simulated in the
displayed order
\(\widehat L_1,\ldots,\widehat L_p,\widehat U_q,\ldots,\widehat U_1\).
\end{proof}

\begin{corollary}[Stochastic resolution throughout the cyclic BTP region]
Let \(p\ge1\), \(q\ge2\), \(\alpha_1<\cdots<\alpha_p<\alpha_1+1\),
\(a_1<\cdots<a_q\), \(b_1<\cdots<b_q\), \(a_h\le b_h\) for every \(h\),
\(a_1>-1\), \(\alpha_1+a_1>-1\), and \(a_q<b_1+1\). Then
\(h_N=\sum_{j=1}^q B_N^{(j)}(1)\) gives a Markov normalization
\(P=\diag(h)^{-1}T\diag(h)\) with a full stochastic bidiagonal factorization
with \(p\) down-or-stay stages followed by \(q\) up-or-stay stages.
It is obtained by replacing \(U_s\) with \(\widetilde U_s\) in the
intermediate-vector normalization above. Its path sums give the
transition probabilities in the Jacobi integral formula~\eqref{eq:Jacobi-like-discrete-KM}.
\end{corollary}
\begin{proof}
Since \(a_q<b_1+1\), Proposition~\ref{prop:Jacobi-like-positive-h},
case~\textnormal{(i)},
therefore gives a strictly positive fixed vector.
All factors in Theorem~\ref{thm:Jacobi-Newton-PBF} are positive on their
active bands, so their successive applications to this vector are
positive. The same telescoping diagonal normalization makes every
factor stochastic, and matrix multiplication gives the path sums.
\end{proof}

Either factorization simulates one transition by sampling the stages in
their displayed order. A rational stage with move probability \(a/(a+b)\)
can be sampled from an urn containing \(a\) balls marked move and
\(b\) marked stay.

\subsection{A rational example}
\label{subsec:Jacobi-rational-example}

For this rational \((3,2)\) Jacobi system,
Ma\~nas~\cite[\href{https://arxiv.org/pdf/2608.00788v2\#page=74}{v2, Section~9.4, pp.~74--76}]{ManasMarkov2026} computed
the first five rows of the transition matrix and the first three
probabilities of a first return to zero. The stochastic bidiagonal factors give a path decomposition of the transition
\(P_{2,0}=1/132\).

Take
\begin{equation}
\boldsymbol\alpha=
\begin{bNiceMatrix}-\frac13&0&\frac13\end{bNiceMatrix},
\qquad
\boldsymbol a=
\begin{bNiceMatrix}0&\frac13\end{bNiceMatrix},
\qquad
\boldsymbol b=
\begin{bNiceMatrix}1&\frac43\end{bNiceMatrix}.
\end{equation}
There is no Gamma cancellation, and
\(a_1<b_1\), \(a_2<b_1+1\), so
Theorem~\ref{thm:Jacobi-like-PBF-region} applies.  Its cyclic
\(b\)-spacings are \(1/3\) and \(2/3\), so
Theorem~\ref{thm:Jacobi-ordinary-boundedness} gives an unbounded
canonical recurrence \(T\) at these strictly Christoffel-positive parameters.  If
\(N=2u+j-1\), \(M=3v+i-1\), and
\(s=u+v+\alpha_i+1\), then
\begin{equation}
\mathscr M_{N,M}
=
\begin{cases}
\frac{1}{s(s+1)(s+\frac13)},&j=1,\\[2mm]
\frac{1}{s(s+\frac13)(s+\frac43)},&j=2.
\end{cases}
\end{equation}
Exact Gauss--Borel elimination gives the first three polynomial vectors
\begin{equation}
\label{eq:Jacobi-like-32-forms}
\begin{aligned}
\begin{bNiceMatrix}
B_0^{(1)}&B_0^{(2)}\\
B_1^{(1)}&B_1^{(2)}\\
B_2^{(1)}&B_2^{(2)}
\end{bNiceMatrix}
&=
\begin{bNiceMatrix}[cell-space-limits=2pt]
1&0\\
-\frac56&1\\
x+\frac{13}{6}&-\frac{11}{4}
\end{bNiceMatrix},
\\[2mm]
\begin{bNiceMatrix}[cell-space-limits=2pt]
A_0^{(1)}&A_0^{(2)}&A_0^{(3)}\\
A_1^{(1)}&A_1^{(2)}&A_1^{(3)}\\
A_2^{(1)}&A_2^{(2)}&A_2^{(3)}
\end{bNiceMatrix}
&=
\begin{bNiceMatrix}[cell-space-limits=2pt]
\frac{10}{9}&0&0\\
-\frac{140}{3}&112&0\\
80&-448&\frac{4480}{9}
\end{bNiceMatrix}.
\end{aligned}
\end{equation}
Thus
\(B_N=\sum_{j=1}^2
B_N^{(j)}w_j\) and
\(A_N=\sum_{i=1}^3
A_N^{(i)}x^{\alpha_i}\).

The factors are obtained from the pivot formulas
\eqref{eq:Jacobi-like-upper-factor-minor-cross-ratio} and
\eqref{eq:Jacobi-like-lower-factor-explicit}; all their active entries
are positive by Theorem~\ref{thm:Jacobi-like-PBF-region}.

Here \(\delta=2\), and
\eqref{eq:Jacobi-like-h-vector} begins with
\begin{equation}
\label{eq:Jacobi-like-32-h}
\begin{bNiceMatrix}
h_0&h_1&h_2&h_3&
h_4&h_5
\end{bNiceMatrix}
=
\begin{bNiceMatrix}
1&\frac16&\frac5{12}&\frac7{165}&\frac{90}{1001}&\frac3{416}
\end{bNiceMatrix}.
\end{equation}
The following boundary block of the stochastic kernel
\eqref{eq:Jacobi-like-Markov-kernel} contains the five complete rows
\(0,\ldots,4\); rows \(3\) and \(4\) are the first with all six band
positions active:
\begin{equation}
\label{eq:Jacobi-like-32-Markov-kernel}
\left[P\right]_{\{0,1,2,3,4\},\{0,\ldots,6\}}
=
\begin{bNiceMatrix}[cell-space-limits=2pt]
\frac18&\frac{11}{24}&\frac5{12}&0&0&0&0\\
\frac1{24}&\frac{29}{120}&\frac{61}{132}&\frac{14}{55}&0&0&0\\
\frac1{132}&\frac{53}{660}&\frac{251}{858}&\frac{2021}{5005}&
\frac{216}{1001}&0&0\\
\frac1{1584}&\frac{1657}{102960}&\frac{909}{8008}&
\frac{4622}{15015}&\frac{12555}{32032}&\frac{495}{2912}&0\\
0&\frac4{2925}&\frac{2143}{90090}&\frac{54666}{425425}&
\frac{24067}{74256}&\frac{149347}{414960}&\frac{1573}{9690}
\end{bNiceMatrix}.
\end{equation}
The full kernel \(P\) is banded and row-stochastic; the
displayed rows sum to one. Because it has fixed bandwidth and entries in
\([0,1]\), \(P\) is bounded on \(\ell^\sigma\) for every
\(1\le\sigma\le\infty\).

For the stochastic factors in
\eqref{eq:Jacobi-like-PBF-stochastic-factorization}, the intermediate-vector
normalization gives the following move probabilities at states \(0,1,2\).
In each row the probability of staying at \(n\) is one minus the listed
probability; in particular, a lower factor stays at state \(0\) with
probability one.
\[
\begin{array}{c|c|ccc}
\text{factor}&\text{move}&n=0&n=1&n=2\\
\hline\noalign{\vskip 3pt}
\widehat L_1&n\mapsto n-1&0&\frac{1}{7}&\frac{1}{5}\\[1mm]
\widehat L_2&n\mapsto n-1&0&\frac{1}{8}&\frac{2}{11}\\[1mm]
\widehat L_3&n\mapsto n-1&0&\frac{1}{9}&\frac{1}{6}\\[1mm]
\widehat U_2&n\mapsto n+1&\frac{17}{20}&\frac{48}{65}&\frac{157}{221}\\[1mm]
\widehat U_1&n\mapsto n+1&\frac{1}{6}&\frac{25}{51}&\frac{91}{176}
\end{array}
\]

\paragraph{Paths from state two to zero.}
To reach zero from state two, the chain moves down in two of the three
lower stages and stays at zero in both upper stages. The three path
probabilities in \eqref{eq:Jacobi-like-PBF-path-sum} give
\begin{equation}
	P_{2,0}
	=\left(
	\frac45\cdot\frac2{11}\cdot\frac19
	+\frac15\cdot\frac78\cdot\frac19
	+\frac15\cdot\frac18
	\right)\frac3{20}\cdot\frac56
	=\frac1{132}.
	\label{eq:Jacobi-like-32-PBF-path-evaluation}
\end{equation}
This recovers the entry in \eqref{eq:Jacobi-like-32-Markov-kernel}.

\paragraph{Return check.}
Direct multiplication gives \((P^2)_{0,0}=5/132\) and
\((P^3)_{0,0}=5/308\). Together with \(P_{0,0}=1/8\), the renewal
identity \eqref{eq:Jacobi-like-general-first-return} gives
\[
 F_0(z)=\frac18z+\frac{47}{2112}z^2
       +\frac{1031}{118272}z^3+\mathrm O(z^4),\qquad z\to0.
\]
These coefficients are the first three probabilities of a first return
to state zero.

\section{Conclusions}

A walk that is killed on leaving the nonnegative integers and a chain
defined by Jacobi orthogonality give exactly the same transition
probabilities after normalization in the binomial family of bandwidth
\((1,r)\). On the Toeplitz side the walk is centered and conditioned
to remain nonnegative. On the Jacobi side the recurrence is normalized
at \(x=1\). Theorem~\ref{thm:common-binomial} identifies the monic dual
polynomials with Lima's and gives the common kernel, including its row
at zero. Transposition accounts for the orientation of the polynomial
identity. In bandwidth \((r,1)\) the Jacobi--Pi\~neiro coefficients tend
to the binomial coefficients of the scaled recurrence. For \(r>1\) the
beta moment ratio at zero rules out equality of the two monic families.

The common chain can be sampled by one down-or-stay move followed by
\(r\) up-or-stay moves. For \(r\ge3\) these transitions remain positive
although the Christoffel factors prescribed by the ordered Jacobi
weights lose positivity. This distinction also explains the role of the
general classification. Entrywise nonnegativity and the positive
endpoint vector suffice to define the Jacobi chain. A full positive
bidiagonal factorization supplies elementary stochastic moves, and the
finite matrix of Newton coefficients determines whether the prescribed
Christoffel factors supply them in the given order.

The two normalizations also explain the origin returns. The harmonic
ratios in a Toeplitz path cancel when it returns to zero, including on
its first positive return. The endpoint exponent of the common Jacobi
measure is \(\delta=\sum_{k=1}^r(k/r-k/(r+1))=1/2\), giving the same
\(n^{-3/2}\) decay as the centered Toeplitz walk. For general
irreducible Jacobi chains in the weight domains of
Proposition~\ref{prop:Jacobi-origin-returns}, the summability of the
return probabilities gives transience for \(\delta>0\) and null
recurrence for \(-1<\delta\le0\). At \(\delta=0\) the first-return
probability is asymptotic to \(\mu_0/(n(\log n)^2)\).
Determining entrywise positivity beyond the pairwise Jacobi domain and
identifying the recurrence operators for confluent moment systems remain
open.

\section*{Declarations}

\noindent\textbf{Funding.}
The author was supported by the research project PID2024-155133NB-I00,
\emph{Ortogonalidad, aproximaci\'on e integrabilidad: aplicaciones en procesos
estoc\'asticos cl\'asicos y cu\'anticos}.

\medskip
\noindent\textbf{Competing interests.}
The author declares no competing interests.

\medskip
\noindent\textbf{Data and code availability.}
The \href{https://github.com/ManuelManas/mixed-chebyshev-jacobi-markov-verification/releases/download/v23/Verificacion_Jacobi_Mixed_PBF_2026-12-01_v23.zip}{verification package for v23}
contains the \certpdf{1}{polynomial certificates} for
Theorem~\ref{thm:JP-p3-entrywise-classification} and Proposition~\ref{prop:JP-p4-exterior-point}.
From the extracted directory, the first command regenerates the three-weight
coefficient tables. The next two check the four-weight identities by exact
evaluation and polynomial cross multiplication, respectively. The last checks
that the verifier rejects altered certificate data, including a change of sign.
\begin{flushleft}\small\ttfamily
python3 research/check\_certificate\_tables.py certificates/appendix\_v23.tex\\
python3 research/positividad\_verificar.py certificates/appendix\_v23.tex\\
python3 research/check\_four\_weight\_polynomials.py certificates/appendix\_v23.tex\\
python3 research/check\_certificate\_mutations.py certificates/appendix\_v23.tex
\end{flushleft}
The PDF also includes the standalone three-weight verifier and the
bibliography as attachments.

\medskip
\noindent\textbf{Author contributions.}
The author is responsible for the mathematical content and for the
preparation, revision, and final approval of the manuscript.

\medskip
\noindent\textbf{Declaration of AI use.}
ChatGPT and Codex (OpenAI) assisted with mathematical exploration,
exposition, computational checks, and the review of notation and
references. ChatGPT (OpenAI) and Claude (Anthropic) also assisted in
the preparation of the earlier work on which the Chebyshev section
is based.

\printbibliography

\end{document}